\documentclass[10pt]{amsart}
\usepackage[hmargin=1.3in,vmargin=1in]{geometry}

\usepackage[T1]{fontenc}
\usepackage[utf8]{inputenc}
\usepackage{amssymb}
\usepackage{mathtools}
\usepackage{newpxtext}
\usepackage{newpxmath}
\usepackage{microtype}

\usepackage{enumitem}
\usepackage{needspace}

\usepackage{xcolor}
\usepackage{hyperref}
\hypersetup{
  colorlinks = true,
  allcolors  = {blue!50!black},
  pdftitle   = {On Zhu's Algebra and the Rationality of Vertex Operator Algebras},
  pdfauthor  = {Angela Gibney and Daniel Krashen},
}

\theoremstyle{plain}
\newtheorem{theorem}{Theorem}[section]
\newtheorem{proposition}[theorem]{Proposition}
\newtheorem{lemma}[theorem]{Lemma}
\newtheorem{corollary}[theorem]{Corollary}
\newtheorem*{conjecture}{Conjecture}

\theoremstyle{definition}

\newtheorem{remark}[theorem]{Remark}
\newtheorem*{unnumberedremark}{Remark}
\newtheorem{example}[theorem]{Example}
\newtheorem{question}[theorem]{Question}

\DeclareMathOperator{\Hom}{Hom}
\DeclareMathOperator{\End}{End}

\DeclareMathOperator{\rad}{rad}
\DeclareMathOperator{\soc}{soc}
\DeclareMathOperator{\topop}{top}
\DeclareMathOperator{\wt}{wt}
\DeclareMathOperator{\im}{im}
\DeclareMathOperator{\Res}{Res}
\DeclareMathOperator{\tr}{tr}
\newcommand{\Id}{\mathop{}\!\mathrm{Id}}

\DeclareMathOperator{\spanop}{span}
\DeclareMathOperator{\SL}{SL}
\DeclareMathOperator{\GL}{GL}
\DeclareMathOperator{\VecCat}{Vec}
\DeclareMathOperator{\op}{op}

\allowdisplaybreaks[2]

\title{On Zhu's Algebra and the Rationality of~Vertex~Operator~Algebras}
\author{Angela Gibney}
\address{Department of Mathematics, University of Pennsylvania,
  Philadelphia, PA 19104, USA}
\email{agibney@math.upenn.edu}
\author{Daniel Krashen}
\address{Department of Mathematics, University of Pennsylvania,
  Philadelphia, PA 19104, USA}
\email{dkrashen@math.upenn.edu}

\begin{document}

\begin{abstract}
A long-standing conjecture says that a simple vertex operator algebra
$V$ is rational if and only if its Zhu algebra $A(V)$ is
finite-dimensional and semisimple. We prove this conjecture for finitely strongly generated vertex operator
algebras of CFT type whose irreducible admissible modules are
$C_1$-cofinite. For such $V$, rationality is equivalent to regularity. It is also
equivalent to rationality together with $C_2$-cofiniteness. Here regularity means that every
weak $V$-module is a direct sum of irreducible ordinary modules.
We do not assume that $V$ is self-contragredient, and we allow negative
lowest conformal weights. Under these equivalent conditions, the
grading-restricted generalized $V$-modules form a semisimple rigid
braided fusion category, which is modular if $V$ is self-contragredient.
 \end{abstract}

\maketitle
\vspace{-2\baselineskip} 

\section{Introduction}
\label{sec:intro}

This paper concerns a long-standing conjecture relating the rationality
of a vertex operator algebra (a VOA) $V$ to the structure of its associated Zhu
algebra $A(V)$.  Here, we refer to the lowest-degree part of an admissible $V$-module
as its \emph{bottom level}. The Zhu algebra $A(V)$ acts on this space. Taking bottom levels induces a bijection between the isomorphism classes of
irreducible admissible $V$-modules and those of simple
$A(V)$-modules~\cite[Thm.\ 7.2]{DLM98t}. Thus $A(V)$ classifies the
irreducible admissible $V$-modules. The conjecture says that it also
determines whether \(V\) is rational, that is, whether every admissible $V$-module is completely reducible.

\begin{conjecture}
A simple VOA is rational if and only if its Zhu algebra  is
finite-dimensional and semisimple.
\end{conjecture}

One direction is known. If $V$ is rational, then $A(V)$ is
finite-dimensional and semisimple, as shown by Zhu~\cite[Thm.\
2.2.3]{Zhu96} and Dong, Li and Mason~\cite[Thm.\ 8.1]{DLM98t}.
Dong, Li and Mason~\cite[p.~89]{DLM98} described the converse as a
common belief. They proved that $V$ is rational if all its higher Zhu
algebras $A_n(V)$ are finite-dimensional and semisimple~\cite[Thm.\
4.11]{DLM98}. Dong and Jiang stated the conjecture
in~\cite[Conj.\ 6.6]{DJ07}.

Our main result is to prove the conjecture for simple, finitely strongly generated
VOAs of CFT type whose irreducible admissible modules are $C_1$-cofinite
(Theorem~\ref{thm:main}). For such vertex operator algebras $V$, if $A(V)$ is finite-dimensional and semisimple, then we show that $V$
is rational, $C_2$-cofinite and regular. That is, every weak
$V$-module is a direct sum of irreducible ordinary modules. We also show that in this situation the grading-restricted generalized $V$-modules form a semisimple rigid braided fusion category, modular if $V$ is self-contragradient.

The relationship between rationality and $C_2$-cofiniteness plays an
important role in this problem. For a simple, $\mathbb{N}$-graded,
self-contragredient VOA $V$, McRae~\cite[Main Thm.~3]{McR21} proved
that if $V$ is $C_2$-cofinite and $A(V)$ is semisimple, then $V$ is
rational. In the other direction, Liu~\cite[Thm.~A]{Liu26} proved
that a rational, finitely strongly generated VOA of CFT type is
$C_2$-cofinite provided that every irreducible admissible module
is $C_1$-cofinite. Thus, in the setting of our theorem, the
difficulty is to establish either rationality or $C_2$-cofiniteness
without assuming the other.

We first prove rationality. We construct projective covers in the
category of grading-restricted generalized $V$-modules without assuming
$C_2$-cofiniteness.

Every simple object is a quotient of its projective cover. Does it also
occur as a submodule? We show that $V$ is rational if and only if every
simple object embeds in its projective cover. The tensor product allows us to reduce this question to a single
case. Does the vacuum module $V$ embed in its own projective cover?
We use modular invariance to show that it does.

\subsection{Main results}
\label{subsec:main-results}

All VOAs are over $\mathbb{C}$. We say that
$V = \bigoplus_{n \in \mathbb{Z}} V_n$ is of CFT type if
$V_n = 0$ for $n < 0$ and $V_0 = \mathbb{C}\mathbf{1}$.
Write $\mathcal{C}_{\mathrm{gr}}(V)$ for the category of
grading-restricted generalized $V$-modules and
$\mathcal{C}^1_{\mathrm{gr}}(V)$ for its full subcategory of
$C_1$-cofinite objects.

We say that $V$ is \emph{rational} if every admissible $V$-module
is completely reducible, and \emph{regular} if every weak $V$-module
is a direct sum of irreducible ordinary modules. For $V$ of CFT type, finite strong generation is also called
\emph{$C_1$-cofiniteness of $V$}~\cite{KL99}. We use \emph{finite strong
generation} for the VOA and reserve \emph{$C_1$-cofinite} for modules.
Section~\ref{sec:prelim} recalls the definitions and preliminary
results.

\begin{theorem}[Main Theorem]
\label{thm:main}
Let $V = \bigoplus_{n \ge 0} V_n$ be a complex vertex operator algebra
satisfying the following hypotheses.
\begin{enumerate}[label=\textup{(H\arabic*)}, leftmargin=2.8em]
  \item $V$ is simple and of CFT type.
  \item $V$ is finitely strongly generated.
  \item The ordinary Zhu algebra $A(V)$ is finite-dimensional and
        semisimple.
  \item Every irreducible admissible $V$-module is $C_1$-cofinite.
\end{enumerate}
Then the following hold.
\begin{enumerate}[label=\textup{(\alph*)}, leftmargin=2.4em]
  \item \label{main:rationality}
        $V$ is \emph{rational}, \emph{$C_2$-cofinite} and \emph{regular}.
  \item \label{main:category}
        Every grading-restricted generalized $V$-module is
        $C_1$-cofinite, that is, $\mathcal{C}^1_{\mathrm{gr}}(V) =
        \mathcal{C}_{\mathrm{gr}}(V)$. This category is a semisimple
        rigid braided fusion category.
  \item \label{main:duals}
        The dualizing object $K = V'$ is invertible. The categorical dual of each object $W$ of
$\mathcal{C}_{\mathrm{gr}}(V)$ is given by
        \[
          W^* \cong K^{-1} \boxtimes W'.
        \]
        If $W$ is simple, then $W^* \cong W^\#$, where $W^\#$ is the
        shifted dual of Proposition~\ref{prop:shifted-dual}.
  \item \label{main:modularity}
        If $V$ is also self-contragredient, then
        $\mathcal{C}_{\mathrm{gr}}(V)$ is a semisimple modular tensor
        category.
\end{enumerate}
\end{theorem}

\begin{unnumberedremark}
Hypotheses~\textup{(H2)} and~\textup{(H4)} are both $C_1$-cofiniteness
conditions. The first concerns $V$ as a VOA and the second its
irreducible admissible modules. Even for a simple VOA of CFT type,
\textup{(H2)} does not imply~\textup{(H4)}. For generic $c$ and $h$, the universal Virasoro VOA
$V^c(\mathrm{Vir})$ is simple and finitely strongly generated, and the Verma
module $M(c,h)$ is an irreducible $V^c(\mathrm{Vir})$-module. Let $v_h$ be a highest weight vector of $M(c,h)$. With the notation of
Section~\ref{sec:prelim}, the images of $L(-1)^k v_h$ for $k\ge 0$ form
a basis of $M(c,h)/C_1(M(c,h))$. Thus $M(c,h)$ is not $C_1$-cofinite. In this example $A(V)$ is infinite-dimensional, so \textup{(H3)} fails.
We do not know whether \textup{(H1)}--\textup{(H3)} together
imply~\textup{(H4)} (Question~\ref{q:drop-c1}).
\end{unnumberedremark}

In Section~\ref{subsec:overview} we explain how our proof uses recent
results of Huang~\cite{Hua25}, McRae~\cite{McR26} and Liu~\cite{Liu26}.

\Needspace{15\baselineskip}
Dong, Li and Mason introduced the notion of regularity and conjectured
that every rational VOA is regular~\cite[Conj.\ 3.17]{DLM97}.
For VOAs of CFT type, Abe, Buhl and Dong~\cite[Thm.\ 4.5]{ABD04}
proved that regularity is equivalent to rationality together with
$C_2$-cofiniteness. Thus Liu's Theorem~A~\cite{Liu26} establishes the regularity conjecture
under the hypotheses of the following corollary.
Combining these results with Theorem~\ref{thm:main}\ref{main:rationality}
and~\cite[Thm.\ 8.1]{DLM98t}, we obtain the following equivalences.

\begin{corollary}[Characterizations of rationality]
\label{cor:four-way}
Let $V$ be a simple, finitely strongly generated VOA of CFT type
whose irreducible admissible modules are $C_1$-cofinite.
Then the following conditions are equivalent.
\begin{enumerate}[label=\textup{(\roman*)}, leftmargin=2.4em]
  \item The ordinary Zhu algebra $A(V)$ is finite-dimensional and semisimple.
  \item $V$ is rational.
  \item $V$ is rational and $C_2$-cofinite.
  \item $V$ is regular.
\end{enumerate}
\end{corollary}

The construction of projective covers in
Section~\ref{sec:projective-covers} requires only that $V$ be
finitely strongly generated and of CFT type, with $A(V)$
finite-dimensional. In particular, $V$ need not be simple.

Huang~\cite[Thms.\ 3.23, 3.24]{Hua09} constructed projective covers
assuming finite dimensionality of the higher level Zhu algebra
$A_n(V)$ for $n$ sufficiently large.
In Proposition~\ref{prop:higher-zhu-finite} we show that if $A(V)$ is
finite-dimensional, then so are all higher Zhu algebras $A_n(V)$ and all
Zhu bimodules $A_{k,m}(V)$. In
Theorem~\ref{thm:proj-covers} we construct the projective cover
$\mathcal P_X$ of each simple object $X$ in $\mathcal C_{\mathrm{gr}}(V)$
and show that this category is finite abelian.

For the rationality criterion we assume in addition that $A(V)$ is
semisimple. Theorem~\ref{thm:socle-embedding} then gives
\[
  V\text{ is rational}
  \quad\Longleftrightarrow\quad
  X\text{ embeds in }\mathcal P_X
  \text{ for every simple }X\text{ in }\mathcal C_{\mathrm{gr}}(V).
\]
Neither the construction nor the criterion requires
$C_1$-cofiniteness of the irreducible admissible modules.

\Needspace{10\baselineskip}
\subsection{Idea of the proof of Theorem~\ref{thm:main}}
\label{subsec:overview}

We return to the hypotheses of Thm~\ref{thm:main}.
Why does it suffice to check the embedding criterion for the
vacuum module $V$ alone?

By Theorem~\ref{thm:rigidity-non-selfdual},
$\mathcal C_{\mathrm{gr}}(V)$ is a finite tensor category.
In particular, the projective cover $\mathcal P_X$ of a simple
object $X$ has a unique simple submodule, its socle.

The key observation is that the socle of $\mathcal P_V$ determines
the socle of every $\mathcal P_X$. Indeed, by
Proposition~\ref{prop:transparency},
\[
   \soc(\mathcal P_X)\cong \soc(\mathcal P_V)\boxtimes X.
\]
If $V$ embeds in $\mathcal P_V$, its image is the socle.
Since $V$ is the tensor unit, the right hand side is then
isomorphic to $X$. Thus every simple object embeds in its
projective cover, and Theorem~\ref{thm:socle-embedding} gives
rationality.

To establish the formula for the socles, we need to prove rigidity
before we know that the category is semisimple. The $C_1$-cofiniteness
hypothesis allows us to apply Huang's theorem~\cite[Thm.\ 1.2]{Hua25}
to obtain a vertex tensor category structure on
$\mathcal C_{\mathrm{gr}}(V)$.

How are we to construct duals? The difficulty is already apparent
for the vacuum module. As the tensor unit, $V$ is its own categorical
dual. Its contragredient $V'$, however, need not be isomorphic to $V$.

In Section~\ref{sec:rigidity-non-selfdual} we adapt Liu's construction
of shifted duals~\cite[\S\S6.1--6.3]{Liu26} to show that $K=V'$ is
invertible. Following ideas of Wang and Yang~\mbox{\cite[\S3.1, \S5.1]{WY26}},
we replace the contragredient $W'$ of a module $W$ by
$K^{-1}\boxtimes W'$. For the vacuum module this gives
$K^{-1}\boxtimes K\cong V$, as required.

We then apply McRae's rigidity theorem~\cite[Thm.\ 3.7]{McR26} to
show that $K^{-1}\boxtimes W'$ is a categorical dual of $W$.
This argument does not require a ribbon structure.

We now return to the projective cover of the vacuum.
Let $J=\soc(\mathcal P_V)$. Since $J$ is the unique simple
submodule of $\mathcal P_V$, the vacuum module embeds in its
projective cover precisely when $J\cong V$.

In Section~\ref{sec:transparency} we show that $J$ is invertible
and has trivial twist. Its double braiding with every simple object
is also trivial. Must every object with these three properties be
isomorphic to $V$?

Suppose that $\mathcal L$ has these three properties and that
$\mathcal L\not\cong V$. Using the work of Creutzig, Kanade and
McRae~\cite{CKM17}, we construct a simple current extension of $V$
from the tensor powers of $\mathcal L$. To obtain a contradiction,
we study two-point functions with one insertion from $\mathcal L$
and the other from its tensor inverse $\mathcal L^*$.

Some tensor powers of $\mathcal L$ may have negative lowest conformal
weights. To deal with these weights we introduce a shifted degree in
Section~\ref{subsec:vosa-extension}. We use it in
Section~\ref{sec:analytic} to obtain the estimates needed for analytic
continuation.

Why are these two-point functions useful? The products of vectors
in $\mathcal L^*$ with vectors in $\mathcal L$ lie in $V$.
Consequently, the Laurent coefficients of our two-point functions
are one-point functions with insertions from $V$. We can therefore
apply Liu's modular transformation law to each coefficient.

In the proof of Proposition~\ref{prop:trivial-twist-centre} we
combine this transformation law with periodicity and cyclicity of
the trace to relate the two-point functions on $V$ and $\mathcal L$.
Comparing Laurent coefficients, we find that the one-point functions
of $V$ and $\mathcal L$ must agree up to a sign. This contradicts
their linear independence.

Applying Proposition~\ref{prop:trivial-twist-centre} to $J$, we
conclude that $J\cong V$. Thus the vacuum module embeds in its
projective cover. By the formula for the socles, so does every
simple object. Theorem~\ref{thm:socle-embedding} therefore gives
rationality. Liu's Theorem~A now gives $C_2$-cofiniteness, and
regularity follows from Abe, Buhl and Dong~\mbox{\cite[Thm.\ 4.5]{ABD04}}.

\Needspace{6\baselineskip}
\subsection{Comparison with prior work}
\label{subsec:comparison}

Recently, Dong, Ren, Xu and Zhu~\cite[Thm.\ 1]{DRXZ26} proved that for a
simple unitary VOA $V$, rationality, finite-dimensionality of $A(V)$,
$C_2$-cofiniteness and regularity are equivalent.

McRae~\cite[Main Thm.~3]{McR21} proved that if $V$ is a simple, $\mathbb
N$-graded, self-contragredient, $C_2$-cofinite VOA and $A(V)$ is
semisimple, then $V$ is rational. Moreover, the category of
grading-restricted generalized $V$-modules is a semisimple modular
tensor category.

Our proof of rationality draws on a key idea of McRae's. Both proofs
rely on showing that every simple module embeds in its projective cover.
McRae assumes $C_2$-cofiniteness from the outset. We deduce it only
after establishing rationality.

For a VOA $V$ of CFT type, $C_2$-cofiniteness ensures that every higher
level Zhu algebra $A_N(V)$ is finite-dimensional~\cite[Cor.\
2.15]{Hua09}. Huang's construction of projective covers therefore
applies. Moreover, $C_2$-cofiniteness gives the category of
grading-restricted generalized $V$-modules a braided tensor
structure~\cite[\S2.3]{McR21}.

Two-point functions play different roles in the two proofs.
In McRae's setting, $C_2$-cofiniteness ensures that the series
defining these functions satisfy a system of differential equations.
These equations give convergence and analytic continuation~\cite[\S4.2]{McR21}.
McRae uses the modular properties of the resulting functions to
prove rigidity and factorizability. From factorizability he deduces
that each simple module embeds in its projective
cover~\mbox{\cite[Prop.\ 5.14]{McR21}}.

We establish rigidity before introducing two-point functions.
In Section~\ref{sec:analytic} we prove convergence and analytic
continuation directly for the particular two-point functions we need.
We use their modular properties to show that $\soc(\mathcal P_V)\cong V$.
The formula for the socles then gives all the embeddings without
an appeal to factorizability.

McRae also assumes that $V$ is self-contragredient.
Can this hypothesis be dropped?
Dong and Jiang~\cite[Thm.\ 5.3]{DJ06} treat the conjecture for simple
VOAs whose irreducible admissible modules are ordinary. This includes
the $C_2$-cofinite case~\cite[Cor.\ 5.5]{DJ06}. Our proof takes a
different route, through tensor categories and modular invariance.

For VOAs of CFT type, the assumption of self-contragredience in
McRae's rationality theorem can be dropped. This follows by
combining Wang and Yang's rationality criterion with Liu's
modular invariance theorem.

Let $V$ be a simple $C_2$-cofinite VOA of CFT type with $A(V)$
semisimple. By Wang and Yang's criterion~\cite[Thm.\ 1.2]{WY26},
it suffices to show that the $S$-transform of the one-point function
of $V$ is a linear combination of the one-point functions of its
irreducible modules. Since $V$ is $C_2$-cofinite, it is finitely
strongly generated~\mbox{\cite[\S1.1]{Liu26}}. Liu's theorem~\cite[Thm.\ A.1]{Liu26}
therefore gives precisely the required transformation law. We
compare the conventions for one-point functions in
Section~\ref{subsec:one-point}.\looseness=-1

We use Liu's modular invariance theorem in the proof of
Proposition~\ref{prop:trivial-twist-centre}. At that point we have yet
to establish the $C_2$-cofiniteness needed for Wang and Yang's
rationality criterion. We do draw on their ideas in our proof of
rigidity in Section~\ref{sec:rigidity-non-selfdual}.

In Section~\ref{sec:scope} we examine the hypotheses of
Theorem~\ref{thm:main}. Example~\ref{ex:shifted-lattice} describes
a shifted lattice VOA which satisfies all of them without being
self-contragredient.
 
\section{Preliminaries}
\label{sec:prelim}

This section fixes conventions and recalls the results on Zhu algebras and
one-point functions that we use most often. Other results are cited where
they are used.

\subsection{Conventions and module categories}
\label{subsec:conventions}

All vector spaces and algebras are over $\mathbb{C}$. Let $(V,Y,\mathbf{1},\omega)$ be a vertex operator algebra (VOA).
We write $V = \bigoplus_{n \in \mathbb{Z}} V_n$, where
$V_n = \ker(L(0) - n)$ is finite-dimensional and $V_n = 0$ for $n \ll 0$.
Our mode conventions are $Y(v,z) = \sum_{n \in \mathbb{Z}}v_{(n)}z^{-n-1}$
and $Y(\omega,z) = \sum_{n \in \mathbb{Z}} L(n)z^{-n-2}$.
The operators $L(n)$ give a Virasoro representation of central charge
$c \in \mathbb{C}$, and $T := L(-1)$ is the translation operator. For homogeneous $v\in V_n$, we set $\wt(v):=n$ and define the
\emph{degree} of $v_{(m)}$ by $\deg(v_{(m)}):=\wt(v)-m-1$. We define the
zero mode by $o(v):=v_{(\wt(v)-1)}$ and extend $o$ linearly to $V$. We abbreviate ``vertex operator superalgebra'' to
VOSA, and write VO(S)A for ``VOA or VOSA''.

A VOA $V$ is of \emph{CFT type} if $V_n = 0$ for $n < 0$ and
$V_0 = \mathbb{C}\mathbf{1}$; set $V_+ := \bigoplus_{n \ge 1} V_n$. A
CFT-type VOA $V$ is \emph{finitely strongly generated} if there is a
finite set $S_V = \{u^1, \dots, u^p\} \subset V_+$ of homogeneous
elements such that $V$ is spanned by monomials
$u^{a_1}_{(-n_1)} \cdots u^{a_k}_{(-n_k)} \mathbf{1}$ with $k \ge 0$
and $n_1, \dots, n_k \ge 1$. Equivalently, the span of the elements
$u_{(-1)} v$ and $L(-1) u$ with $u, v \in V_+$ has finite codimension in
$V$~\cite[Props.\ 3.4, 3.5]{KL99}. This condition is also called
$C_1$-cofiniteness of $V$. It differs from $C_1$-cofiniteness of $V$ as a
module over itself, defined below, which holds for every $V$ of CFT type
because $u = u_{(-1)} \mathbf{1}$ for $u \in V_+$.

Let $\mathcal{W}$ denote the abelian category of all weak $V$-modules.
A weak $V$-module $W$ is:
\begin{itemize}[leftmargin=1.6em]
  \item \emph{admissible} if it admits a $\mathbb{Z}_{\ge 0}$-grading
        $W = \bigoplus_{d \ge 0} W(d)$ satisfying
        $v_{(m)} W(d) \subseteq W(d + \deg(v_{(m)}))$ for all
        homogeneous $v \in V$ and $m \in \mathbb{Z}$ (with $W(d) = 0$
        for $d < 0$);
  \item \emph{grading-restricted generalized} if $W$ decomposes as
        $W = \bigoplus_{\lambda \in \mathbb{C}} W_{[\lambda]}$, where
        $W_{[\lambda]} = \bigcup_{k \ge 1} \ker(L(0) - \lambda)^k$ is
        finite-dimensional for all $\lambda \in \mathbb{C}$ and
        $W_{[\lambda]} = 0$ for $\operatorname{Re}(\lambda) \ll 0$;
  \item \emph{ordinary} if it is grading-restricted generalized and
        $L(0)$ acts semisimply on $W$;
  \item \emph{$C_1$-cofinite} if $\dim_{\mathbb{C}} W / C_1(W) < \infty$,
        where
        $C_1(W) := \spanop_{\mathbb{C}}\{v_{(-1)} w : v \in V_+,\,
        w \in W\}$.
\end{itemize}
Denote by $\mathcal{C}_{\mathrm{gr}}(V) \subset \mathcal{W}$ the full
subcategory of grading-restricted generalized $V$-modules, and by
$\mathcal{C}^1_{\mathrm{gr}}(V) \subset \mathcal{C}_{\mathrm{gr}}(V)$ the
full subcategory of $C_1$-cofinite objects. For a simple $W \in \mathcal{C}_{\mathrm{gr}}(V)$, $h_W$
denotes its lowest conformal weight, that is, the $\lambda$ of minimal
real part with $W_{[\lambda]} \ne 0$. For grading-restricted
generalized $V$-modules $X, Y, Z$,
$I\binom{Z}{X\, Y}$ denotes the space of logarithmic intertwining
operators of type $\binom{Z}{X\, Y}$~\cite{HLZ2}, which contains all
ordinary intertwining operators $X \otimes Y \to Z\{z\}$. A VOA $V$ is
\emph{rational} if every admissible $V$-module is completely reducible,
\emph{regular} if every weak $V$-module is a direct sum of irreducible
ordinary $V$-modules, and \emph{$C_2$-cofinite} if
$\dim_{\mathbb{C}} V / C_2(V) < \infty$, where
$C_2(V) := \spanop_{\mathbb{C}}\{u_{(-2)} v : u, v \in V\}$.

\subsection{Zhu algebras, higher Zhu bimodules, and weak modules}
\label{subsec:zhu-inputs}

The following classical results hold for an arbitrary complex VOA $V$:

\begin{enumerate}[label=\textup{(Z\arabic*)}, leftmargin=2.8em]
  \item \label{inp:Z1}
        \textup{(\cite{Zhu96}, \cite[Thms.\ 2.4 and
        5.3]{DLM98t})} For any $W \in \mathcal{W}$, the
        vacuum-like subspace
        \[
          \Omega(W) := \{w \in W : v_{(m)} w = 0
          \text{ for all homogeneous } v \in V \text{ and } m \ge \wt(v)\}
        \]
        is a left module over the ordinary Zhu algebra $A(V)$ via
        $[v] \cdot w = o(v) w$, with central conformal element
        $[\omega] \in Z(A(V))$.
  \item \label{inp:Z2}
        \textup{(\cite{Zhu96}, \cite[Thms.\ 6.2, 6.3 and
        7.2]{DLM98t})} For every
        left $A(V)$-module $E$, there is a universal
        $\mathbb{Z}_{\ge 0}$-graded weak $V$-module
        $P = \Phi(E) = \bigoplus_{d \ge 0} \Phi(E)(d)$ generated by
        $\Phi(E)(0) = E$ with the natural adjunction
        \[
          \Hom_{\mathcal{W}}(\Phi(E), W)
          \cong \Hom_{A(V)}(E, \Omega(W))
          \qquad (W \in \mathcal{W}).
        \]
        If $E$ is a finite-dimensional simple
        $A(V)$-module with $[\omega]|_E = h \in \mathbb{C}$, then
        $L(0)$ acts as $h + d$ on $\Phi(E)(d)$, $\Phi(E)$ has a unique
        maximal proper weak submodule $R_E \subseteq
        \bigoplus_{d \ge 1} \Phi(E)(d)$, and $M_E := \Phi(E) / R_E$ is simple as a \emph{weak} $V$-module.
        Its quotient grading makes it admissible, with $M_E(0) = E$ and
        $L(0)|_{M_E(d)} = h + d$. If $\dim_{\mathbb{C}}
        A(V) < \infty$, every irreducible admissible $V$-module arises in
        this way up to isomorphism.
  \item \label{inp:Z3}
        \textup{(\cite[\S5.2--\S5.3]{FHL93}, \cite[Thm.\ 2.34]{HLZ1})}
        Contragredient duality
        $W \mapsto W' := \bigoplus_{\lambda \in \mathbb{C}}
        W_{[\lambda]}^*$ is an exact contravariant autoequivalence of
        the category of grading-restricted generalized $V$-modules with
        canonical bidual isomorphism $W \xrightarrow{\sim} W''$
        preserving generalized $L(0)$-eigenvalues.
\end{enumerate}

Two further structural inputs come from weak-module generation and
higher Zhu theory:

\begin{itemize}[leftmargin=1.6em]
  \item \textbf{Single-mode spanning~\cite[Prop.\ 4.5.6]{LL04}:}
        For any weak $V$-module $W$ and subset $S \subseteq W$, the
        weak submodule $\langle S \rangle_V$ generated by $S$ equals
        $\spanop_{\mathbb{C}}\{v_{(m)} s : v \in V \text{ homogeneous},\,
        m \in \mathbb{Z},\, s \in S\}$. In particular, if
        $W = \bigoplus_{k \ge 0} W(k)$ is generated by
        $W_0 \subseteq W(m)$, then $W(k) = \spanop_{\mathbb{C}}
        \{v_{(q)} w_0 : v \in V \text{ homogeneous},\,
        w_0 \in W_0,\, \deg(v_{(q)}) = k - m\}$.
  \item \textbf{Higher Zhu algebras and bimodules~\cite{DLM98,
        DJ08}:} For $n\ge 0$, write $A_n(V)=V/O_n(V)$ for the $n$-th higher Zhu algebra.
We have $A_0(V)=A(V)$ and canonical surjections
$A_n(V)\twoheadrightarrow A_{n-1}(V)$ for $n\ge 1$. The class $[\omega]$
is central in $A_n(V)$. We also use the $A_n(V)$--$A_m(V)$-bimodules
$A_{n,m}(V)$ for $n,m\ge 0$. We recall the properties we need.
        \begin{enumerate}[label=\textup{(\roman*)}, leftmargin=2.2em]
          \item \emph{Level-$0$ bimodules:} One has
                $\Phi(A(V)) \cong \bigoplus_{n \ge 0} A_{n,0}(V)$ as
                $\mathbb{Z}_{\ge 0}$-graded weak $V$-modules~\cite[Thm.\
                4.13 and Rem.\ 4.15]{DJ08}, and there is a linear
                isomorphism $A_{n,0}(V) \cong A_{0,n}(V)$ for every
                $n \ge 0$~\cite[Prop.\ 3.2]{DJ08}. We write
                $I_n := \ker(A_n(V) \twoheadrightarrow A_{n-1}(V))$ for
                $n \ge 1$.
          \item \emph{Level-$m$ action~\cite[Lem.\ 2.1(i), Prop.\
                3.4(i)]{DLM98} and~\cite[Lem.\ 4.1, Thms.\
                4.3--4.4]{DJ08}:} For any $W \in \mathcal{W}$,
                $\Omega_m(W) := \{w \in W : v_{(\wt(v) - 1 + q)} w = 0
                \text{ for all homogeneous } v \in V,\, q > m\}$ is a left
                $A_m(V)$-module via $[v] \cdot w = o(v) w$. For any
                admissible $W = \bigoplus_{k \ge 0} W(k)$, each $W(k)$
                ($0 \le k \le m$) is an $A_m(V)$-submodule of
                $\Omega_m(W)$, and if $W$ is irreducible with
                $W(0) \ne 0$, each nonzero $W(k)$ ($0 \le k \le m$) is
                a simple $A_m(V)$-module. For homogeneous $u, v \in V$
                and $d \ge 1$, the element
                \[
                  a_{u,v}^{(d)} := \Res_z
                  \frac{(1+z)^{\wt(u) + d}}{z^{2d + 1}} Y(u, z) v
                \]
                lies in $O_{d-1}(V) \subseteq O_0(V)$~\cite[Lem.\
                2.1(i)]{DLM98}, and $o(a_{u,v}^{(d)})$ acts on $M(d)$
                as $u_{(\wt(u) - d - 1)} v_{(\wt(v) + d - 1)}$ for
                every admissible $V$-module $M$~\cite[Lem.\ 4.1]{DJ08}.
          \item \emph{Universal level-$m$ induction~\cite[Prop.\ 4.6,
                Thm.\ 4.13, Rem.\ 4.15]{DJ08}:} One has
                $A_{m,m}(V) = A_m(V)$. For every left $A_m(V)$-module
                $U$, the direct sum
                $M(U) := \bigoplus_{k \ge 0} A_{k,m}(V)
                \otimes_{A_m(V)} U$ is a $\mathbb{Z}_{\ge 0}$-graded
                admissible $V$-module generated by
                $M(U)(m) = A_{m,m}(V) \otimes_{A_m(V)} U \cong U$, with
                universal property
                $\Hom_{\mathcal{W}}(M(U), W) \cong
                \Hom_{A_m(V)}(U, \Omega_m(W))$ for all
                $W \in \mathcal{W}$. By~\cite[Rem.\ 4.15, p.~821]{DJ08}, $M(A_m(V))=\bigoplus_{k\ge
0}A_{k,m}(V)$ is admissible for every $m\ge 0$, with
$M(A_m(V))(m)=A_m(V)$. For $m>0$ this does not require $I_m\ne 0$. We
show below that $\Hom_{\mathcal W}(M(A_m(V)),W)\cong\Omega_m(W)$ for
every $m$. Tensor--Hom adjunction for $M(U)=M(A_m(V))\otimes_{A_m(V)}U$
then gives the assertion for every left $A_m(V)$-module $U$, including
those factoring through $A_{m-1}(V)$ when $m>0$.

                For $m = 0$ or $I_m \ne 0$, the formula for
                $\Hom_{\mathcal{W}}(M(A_m(V)), W)$ follows
                from~\cite[Thm.\ 4.13]{DJ08}. The same proof works for
                arbitrary $m$, as we now show. Let $w \in
                \Omega_m(W)$. On $W[t, t^{-1}]$ let $v_{(q)}$ act as
                $v_{(q)} t^{\deg(v_{(q)})}$; this is a weak $V$-module,
                graded by the powers of $t$. By single-mode spanning, its
                submodule $W^\circ$ generated by $w t^m$ is spanned by the
                vectors $v_{(q)} w\, t^{m + \deg(v_{(q)})}$, and these
                vanish when $m + \deg(v_{(q)}) < 0$ because $w \in
                \Omega_m(W)$. So $W^\circ$ is admissible, with $w t^m \in
                W^\circ(m)$. For homogeneous $v$ and $k \ge 0$ put
                \[
                  F_w([v]) := v_{(\wt(v) - 1 + m - k)}\, w t^m \in W^\circ(k)
                  \qquad ([v] \in A_{k,m}(V)).
                \]
                This is well defined on $A_{k,m}(V)$
                by~\cite[Prop.\ 4.5]{DJ08}, commutes with the modes of $V$
                by~\cite[Lem.\ 4.1]{DJ08}, and satisfies $F_w([v] \cdot a)
                = F_{o(a) w}([v])$ for $a \in A_m(V)$
                by~\cite[Cor.\ 4.2]{DJ08}. None of these three assertions involves $I_m$. Section~4 of~\cite{DJ08}
assumes that the degree-zero space is nonzero. If $W^\circ(0)=0$, apply
the three assertions to $W^\circ\oplus V$, with $V$ graded from its
lowest weight. Setting $t = 1$ gives a
                $V$-module map $M(A_m(V)) \to W$ with $[\mathbf{1}]
                \mapsto w$. It is the only one, because $[\mathbf{1}] \in
                A_m(V)$ generates $M(A_m(V))$. Conversely, $[\mathbf{1}]$
                lies in degree $m$ of a $\mathbb{Z}_{\ge 0}$-graded
                module, hence in $\Omega_m(M(A_m(V)))$, so every map sends
                it into $\Omega_m(W)$. This is the isomorphism
                $\Hom_{\mathcal{W}}(M(A_m(V)), W) \cong \Omega_m(W)$, and
                by the formula for $F_w([v] \cdot a)$ it is
                $A_m(V)$-linear, as the adjunction requires.
        \end{enumerate}
\end{itemize}

\subsection{One-point functions}
\label{subsec:one-point}

We recall Liu's results on one-point functions~\cite{Liu26}. Let
\[
  R(\phi)^{-1} = \cdots e^{b_3 L(3)} e^{-\frac{1}{12} L(2)}
  e^{\frac{1}{2} L(1)}
\]
be the operator associated with the change of coordinate $\phi(u) = e^u -
1$~\cite[App.\ B.1]{Liu26}, \cite[(6.3.2)--(6.3.3)]{FBZ04}. The product
is finite on each vector of a lower-truncated module, because the operators
$L(j)$ with $j > 0$ lower weights. If $V$ is of CFT type, then
$R(\phi)^{-1} a = a + \frac{1}{2} L(1) a$ for $a \in V_1$.

Let $V$ be a finitely strongly generated VOA of CFT type with
finite-dimensional semisimple $A(V)$, and let $M_0, \dots, M_r$ represent
the isomorphism classes of irreducible admissible $V$-modules. For $v \in V$
and $\tau \in \mathbb{H}$, the \emph{one-point function} of $M_i$ is
\[
  Z_{M_i}(v, \tau) := \tr_{M_i}\!\left(
  o_{M_i}\bigl(R(\phi)^{-1} v\bigr)\,
  q^{L(0) - c/24}\right)
  \qquad (q = e^{2\pi i \tau}).
\]
Liu~\cite[Thm.\ A.1 and App.\ F]{Liu26} proves the following two
statements without assuming rationality or self-contragredience of $V$.
\begin{enumerate}[label=\textup{(\arabic*)}, leftmargin=2.2em]
  \item The traces converge locally uniformly on $\mathbb{H}$, and the
        functions $Z_{M_0}, \dots, Z_{M_r}$ are linearly independent.
  \item There is a representation $\Lambda : \SL(2, \mathbb{Z}) \to
        \GL_{r+1}(\mathbb{C})$ such that, for all $L(0)$-homogeneous
        $v \in V$ and $\gamma = \bigl(\begin{smallmatrix} a & b \\ c & d
        \end{smallmatrix}\bigr) \in \SL(2, \mathbb{Z})$,
        \[
          Z_{M_i}(v, \gamma\tau)
          = (c\tau + d)^{\wt(v)}
          \sum_{j=0}^r \Lambda(\gamma)_{ij}\, Z_{M_j}(v, \tau).
        \]
        For $\gamma = \bigl(\begin{smallmatrix} 0 & -1 \\ 1 & 0
        \end{smallmatrix}\bigr)$, that is, for $\tau \mapsto -1/\tau$, we
        denote the coefficients in the last sum by $S_{ij}$.
\end{enumerate}

Write $F_W$ for Wang and Yang's one-point function and $Z_W$ for Liu's.
For homogeneous $v\in V$ they are related by
\[
  F_W(v,\tau)=(2\pi i)^{\wt(v)} Z_W(v,\tau).
\]
Indeed, the operator $\mathcal U(1)$ of~\cite[Def.\ 2.24]{WY26}
equals $R(\phi)^{-1}(2\pi i)^{L(0)}$. Both correspond to the
coordinate change $x\mapsto e^{2\pi i x}-1$, as one sees by
comparing~\cite[(2.7)]{WY26} with~\cite[(B.1)]{Liu26}.
The action
\[
  (SF)(v,\tau)=F((-\tau^{-1})^{L(0)}v,-\tau^{-1})
\]
of~\cite[Def.\ 2.28]{WY26} corresponds to the matrix
$\bigl(\begin{smallmatrix}0&1\\-1&0\end{smallmatrix}\bigr)$
in the notation of~(2). This is the negative of the matrix used to define $S_{ij}$. Both matrices send $\tau$ to $-1/\tau$, but their automorphy factors differ by $(-1)^{\wt(v)}$.
 \section[Higher Zhu Finiteness and Projective Covers]{Higher Zhu Finiteness, Projective Covers, and the Socle-Embedding Criterion}
\label{sec:projective-covers}

In this section, $V = \bigoplus_{n \ge 0} V_n$ is a \emph{CFT-type,
finitely strongly generated} complex VOA with finite homogeneous strong
generating set $S_V = \{u^1, \dots, u^p\} \subset V_+$. Starting in
Proposition~\ref{prop:higher-zhu-finite}, we also assume
$\dim_{\mathbb{C}} A(V) < \infty$. We do not require $V$ to be simple, self-contragredient, or
$C_2$-cofinite. We also impose no $C_1$-cofiniteness condition on
its irreducible admissible modules. Theorem~\ref{thm:proj-covers}(4) and
Theorem~\ref{thm:socle-embedding} also assume that $A(V)$ is
semisimple.

\subsection{Level-0 PBW spanning and finite-dimensional higher Zhu algebras}
\label{subsec:higher-zhu-finite}

\begin{lemma}[Level-$0$ PBW spanning]
\label{lem:pbw-spanning}
Let $W = \bigoplus_{d \ge 0} W(d)$ be any $\mathbb{Z}_{\ge 0}$-graded
weak $V$-module generated by $W(0)$. Then for every $d \ge 0$,
\begin{multline*}
  W(d) = U(d) := \spanop_{\mathbb{C}}\bigl\{
    u^{a_1}_{(q_1)} \cdots u^{a_\ell}_{(q_\ell)} w_0 :
    \ell \ge 0,\; w_0 \in W(0),\\
    \deg\bigl(u^{a_t}_{(q_t)}\bigr) \ge 1,\;
    \sum_{t=1}^\ell \deg\bigl(u^{a_t}_{(q_t)}\bigr) = d
  \bigr\}.
\end{multline*}
In particular, if $\dim_{\mathbb{C}} W(0) < \infty$, then
$\dim_{\mathbb{C}} W(d) < \infty$ for every $d \ge 0$.
\end{lemma}

\begin{proof}
Set $U(d) = 0$ for $d < 0$, in keeping with the convention for $W(d)$.
We induct on $d \ge 0$. For $d = 0$, only the empty product occurs. Fix $d \ge 1$
and assume $W(d') = U(d')$ for all $0 \le d' < d$. By single-mode
spanning~\cite[Prop.\ 4.5.6]{LL04}, $W(d)$ is spanned by $v_{(q)} w_0$
with $w_0 \in W(0)$, $v \in V$ homogeneous, and $\deg(v_{(q)}) = d$. We
prove $v_{(q)} w_0 \in U(d)$ by inner induction on $\wt(v) \ge 0$.

If $\wt(v) = 0$, then $v \in \mathbb{C}\mathbf{1}$, so $v_{(q)} w_0 = 0$
because $\deg(\mathbf{1}_{(q)}) = -q - 1 = d \ge 1$. If $\wt(v) > 0$,
by strong generation we can write $v$ as a linear combination of elements
$a_{(-n)} b$ with $a \in S_V$ ($\wt(a) \ge 1$), $n \ge 1$, and
homogeneous $b \in V$ of weight
$\wt(b) = \wt(v) - \wt(a) - n + 1 < \wt(v)$. If $b = \mathbf{1}$ and
$n = 1$, then $a_{(-n)} b = a \in S_V$ and $a_{(q)} w_0 \in U(d)$
directly.
Otherwise, Borcherds' iterate formula gives
\begin{align*}
  (a_{(-n)} b)_{(q)} w_0
  &= \sum_{j \ge 0} (-1)^j \binom{-n}{j}
     a_{(-n-j)}\bigl(b_{(q+j)} w_0\bigr) \\
  &\quad - \sum_{j \ge 0} (-1)^{j-n} \binom{-n}{j}
     b_{(q-n-j)}\bigl(a_{(j)} w_0\bigr).
\end{align*}
In the first sum, $\deg(a_{(-n-j)}) = \wt(a) + n + j - 1 \ge 1$, so
$b_{(q+j)} w_0 \in W(d')$ with $d' = d - \deg(a_{(-n-j)}) < d$; by
outer induction $b_{(q+j)} w_0 \in U(d')$, whence
$a_{(-n-j)}(b_{(q+j)} w_0) \in U(d)$.

In the second sum, $w_0 \in W(0)$ implies $a_{(j)} w_0 = 0$ unless
$0 \le j \le \wt(a) - 1$.
\begin{itemize}[leftmargin=1.6em]
  \item If $j = \wt(a) - 1$, then $a_{(j)} w_0$ lies in $W(0)$ and
        $\wt(b) < \wt(v)$, so $b_{(q-n-j)}(a_{(j)} w_0) \in U(d)$ by
        inner induction on $\wt(v)$.
  \item If $0 \le j \le \wt(a) - 2$, then
        $\deg(a_{(j)}) = \wt(a) - j - 1 \ge 1$. Commuting $a_{(j)}$ to
        the left yields
        \begin{align*}
          b_{(q-n-j)} a_{(j)} w_0
          &= a_{(j)}\bigl(b_{(q-n-j)} w_0\bigr) \\
          &\quad + \sum_{s \ge 0} \binom{q-n-j}{s}
            (b_{(s)} a)_{(q-n-s)} w_0.
        \end{align*}
        Here $b_{(q-n-j)} w_0 \in W(d - \deg(a_{(j)})) =
        U(d - \deg(a_{(j)}))$ by outer induction, so
        $a_{(j)}(b_{(q-n-j)} w_0) \in U(d)$. Each commutator term
        $b_{(s)} a$ ($s \ge 0$) satisfies
        $\wt(b_{(s)} a) = \wt(b) + \wt(a) - s - 1 < \wt(b) + \wt(a) + n
        - 1 = \wt(v)$, hence $(b_{(s)} a)_{(q-n-s)} w_0 \in U(d)$ by
        inner induction.
\end{itemize}
For fixed $d \ge 0$, only finitely many modes $u^a_{(q)}$ ($u^a \in
S_V$) satisfy $1 \le \deg(u^a_{(q)}) \le d$. Thus
$\dim_{\mathbb{C}} W(0) < \infty$ implies
$\dim_{\mathbb{C}} U(d) < \infty$.
\end{proof}

\begin{proposition}[Finite-dimensionality of $A_n(V)$ and $A_{k,m}(V)$]
\label{prop:higher-zhu-finite}
Assume that $V$ is of CFT type and finitely strongly generated, and
that $\dim_{\mathbb{C}} A(V) < \infty$. Then:
\begin{enumerate}[label=\textup{(\arabic*)}, leftmargin=2.2em]
  \item $\dim_{\mathbb{C}} A_n(V) < \infty$ for every $n \ge 0$;
  \item for every $m \ge 0$ and every finite-dimensional left
        $A_m(V)$-module $U$, the universal level-$m$ module
        $M(U) = \bigoplus_{k \ge 0} A_{k,m}(V) \otimes_{A_m(V)} U$
        satisfies $\dim_{\mathbb{C}} M(U)(k) < \infty$ for every
        $k \ge 0$. In particular, $\dim_{\mathbb{C}} A_{k,m}(V) <
        \infty$ for all $k, m \ge 0$;
  \item every grading-restricted generalized $V$-module $W$ has finite
        length, at most $\sum_{h} \dim_{\mathbb{C}} W_{[h]}$, where $h$
        runs through the finitely many eigenvalues of $[\omega]$ on
        simple $A(V)$-modules.
\end{enumerate}
\end{proposition}

\begin{proof}
(1) Applying Lemma~\ref{lem:pbw-spanning} to the universal module
$\Phi(A(V))$, which decomposes as $\bigoplus_{n \ge 0} A_{n,0}(V)$
by~\cite[Thm.\ 4.13, Rem.\ 4.15]{DJ08}, gives
$\dim_{\mathbb{C}} A_{n,0}(V) < \infty$ for all $n \ge 0$. By~\cite[Prop.\ 3.2]{DJ08},
$\dim_{\mathbb{C}} A_{0,n}(V) = \dim_{\mathbb{C}} A_{n,0}(V) < \infty$.
We show that $\dim_{\mathbb{C}} I_n < \infty$ for every $n \ge 1$. We
include the argument, which is that of~\cite[Lem.\ 5.1]{DJ06}, to be more
self-contained. Let $W := M(A_n(V)) =
\bigoplus_{k \ge 0} A_{k,n}(V)$, and let $N \subseteq W$ be the submodule
generated by $W(0) = A_{0,n}(V)$. The degree-$0$ part of $W/N$ is zero, so
$(W/N)(n) \subseteq \Omega_{n-1}(W/N)$, and $A_n(V)$ acts on $(W/N)(n)$
through $A_{n-1}(V)$. Hence $I_n$ annihilates $W(n)/N(n)$. Since $W(n) =
A_n(V)$ contains $[\mathbf{1}]$, this gives $I_n \subseteq N(n)$, and
$\dim_{\mathbb{C}} N(n) < \infty$ by Lemma~\ref{lem:pbw-spanning}, because
$N$ is generated by the finite-dimensional space $N(0) = A_{0,n}(V)$. Since
$A_n(V) / I_n \cong A_{n-1}(V)$ and $\dim_{\mathbb{C}} A_0(V) < \infty$,
induction on $n$ yields $\dim_{\mathbb{C}} A_n(V) < \infty$ for all
$n \ge 0$.

(2) We prove by induction on $m \ge 0$ that any
$\mathbb{Z}_{\ge 0}$-graded weak $V$-module
$W = \bigoplus_{k \ge 0} W(k)$ generated by a finite-dimensional
$A_m(V)$-submodule $W_0 \subseteq W(m)$ has
$\dim_{\mathbb{C}} W(k) < \infty$ for all $k \ge 0$. For $m = 0$ one has
$W(0) = W_0$, and the claim is Lemma~\ref{lem:pbw-spanning}.

Fix $m \ge 1$. For each $0 \le m' < m$, the subspace
\[
  S_{m'} := \spanop_{\mathbb{C}}\bigl\{u^a_{(j)} w_0 :
  u^a \in S_V,\ w_0 \in W_0,\ \deg(u^a_{(j)}) = m' - m\bigr\}
  \subseteq W(m')
\]
is finite-dimensional. Since $W(m')$ is an $A_{m'}(V)$-submodule of
$\Omega_{m'}(W)$~\cite[Prop.\ 3.4(i)]{DLM98}, the submodule
$T_{m'} := A_{m'}(V) \cdot S_{m'} \subseteq W(m')$ is
finite-dimensional by (1). Set
$W^{<m} := \sum_{m'=0}^{m-1} \langle T_{m'} \rangle_V \subseteq W$. By the
induction hypothesis applied to each $m' < m$,
$\dim_{\mathbb{C}} W^{<m}(k) < \infty$ for all $k \ge 0$. Set $U_m(k) = 0$ for $k < 0$ and $U_m(k) := W^{<m}(k)$ for
$0 \le k < m$. For $k \ge m$, set
\begin{multline*}
  U_m(k) := W^{<m}(k) + \spanop_{\mathbb{C}}\bigl\{
    u^{a_1}_{(q_1)} \cdots u^{a_\ell}_{(q_\ell)} w_0 :
    \ell \ge 0,\ w_0 \in W_0,\\
    \deg\bigl(u^{a_t}_{(q_t)}\bigr) \ge 1,\;
    \sum_{t=1}^\ell \deg\bigl(u^{a_t}_{(q_t)}\bigr) = k - m
  \bigr\}.
\end{multline*}
Then $\dim_{\mathbb{C}} U_m(k) < \infty$ for every $k \ge 0$. By
single-mode spanning~\cite[Prop.\ 4.5.6]{LL04}, $W(k)$ is spanned by
$v_{(q)} w_0$ with homogeneous $v \in V$, $w_0 \in W_0$, and
$\deg(v_{(q)}) = k - m$. We show $v_{(q)} w_0 \in U_m(k)$ by outer
induction on $k \ge 0$ and inner induction on $\wt(v) \ge 0$.

If $\wt(v) = 0$, then $v \in \mathbb{C}\mathbf{1}$, so
$v_{(q)} w_0 = 0$ unless $q = -1$; in that case $k = m$ and
$v_{(q)} w_0 \in W_0 \subseteq U_m(m)$. If $\wt(v) > 0$, write
$v$ as a sum of $a_{(-n)} b$ with $a \in S_V$, $n \ge 1$, and
$\wt(b) < \wt(v)$. If $b = \mathbf{1}$ and $n = 1$, then
$a_{(-n)} b = a \in S_V$:
for $k < m$ we have $a_{(q)} w_0 \in S_k \subseteq W^{<m}(k) = U_m(k)$; for
$k = m$ we have $a_{(q)} w_0 = o(a) w_0 \in W_0 \subseteq U_m(m)$; for
$k > m$ we have $\deg(a_{(q)}) = k - m \ge 1$, so
$a_{(q)} w_0 \in U_m(k)$. Otherwise, Borcherds' iterate formula expands
$(a_{(-n)} b)_{(q)} w_0$ into two sums:
\begin{itemize}[leftmargin=1.6em]
  \item \emph{First sum:} $a_{(-n-j)}(b_{(q+j)} w_0)$ has
        $\deg(a_{(-n-j)}) \ge 1$, so $b_{(q+j)} w_0 \in W(k')$ with
        $k' < k$ and thus lies in $U_m(k')$ by outer induction. Because
        $W^{<m}$ is a $V$-submodule and $\deg(a_{(-n-j)}) \ge 1$, the mode
        $a_{(-n-j)}$ maps $U_m(k')$ into $U_m(k)$.
  \item \emph{Second sum:} $b_{(q-n-j)}(a_{(j)} w_0)$ splits by the
        sign of $\deg(a_{(j)})$:
        if $\deg(a_{(j)}) < 0$, then
        $a_{(j)} w_0 \in S_{m + \deg(a_{(j)})} \subseteq W^{<m}$
        (or $a_{(j)} w_0 = 0$, if $m + \deg(a_{(j)}) < 0$, because $W$ has
        no negative degrees) and hence
        $b_{(q-n-j)}(a_{(j)} w_0) \in W^{<m}(k) \subseteq U_m(k)$;
        if $\deg(a_{(j)}) = 0$, then $a_{(j)} w_0 = o(a) w_0 \in W_0$
        and inner induction on $\wt(b) < \wt(v)$ applies;
        if $\deg(a_{(j)}) \ge 1$, commuting $a_{(j)}$ to the left
        produces $a_{(j)}(b_{(q-n-j)} w_0)$ (handled by outer induction
        on $k - \deg(a_{(j)}) < k$) plus commutator terms
        $(b_{(s)} a)_{(q-n-s)} w_0$ with $\wt(b_{(s)} a) < \wt(v)$
        (handled by inner induction).
\end{itemize}
Taking $W = M(U)$ and $W_0 = M(U)(m) \cong U$ gives the first assertion
of~(2). The second is the case $U = A_m(V)$, which is finite-dimensional
by~(1).

(3) Let $S$ be a nonzero weak subquotient of $W$. It is the direct sum of
its generalized $L(0)$-eigenspaces, whose eigenvalues have real parts
bounded below, so there is $\lambda$ with $S_{[\lambda]} \ne 0$ and
$S_{[\lambda - k]} = 0$ for all $k \ge 1$. Then $S_{[\lambda]} \subseteq
\Omega(S)$ is a nonzero finite-dimensional $A(V)$-module and contains a
simple submodule, on which $[\omega]$ acts by a scalar $h$. Since $[\omega]$
acts as $L(0)$, $\lambda = h$. Thus $S_{[h]} \ne 0$ for one of the finitely
many $h$ in the statement. As $W \mapsto W_{[h]}$ is exact, every strict
filtration of $W$ has at most $\sum_h \dim_{\mathbb{C}} W_{[h]}$ steps.
\end{proof}

Huang~\cite[Cor.\ 3.11]{Hua09} proved the first assertion of~(2). He
also proved that every object of $\mathcal{C}_{\mathrm{gr}}(V)$ has
finite length~\cite[Cor.\ 3.16]{Hua09}. Part~(3) gives an explicit bound
on the length.

\subsection{Projective covers in
  \texorpdfstring{$\mathcal{C}_{\mathrm{gr}}(V)$}{C\_gr(V)} without
  \texorpdfstring{$C_2$}{C2}-cofiniteness}
\label{subsec:proj-covers}

Assume the hypotheses of Proposition~\ref{prop:higher-zhu-finite}, and
let $\{E_0, \dots, E_r\}$ be a complete irredundant set of simple left
$A(V)$-modules with conformal weights $h_0, \dots, h_r \in \mathbb{C}$.
Write $P_i := \Phi(E_i)$, and let $M_i$ be the simple quotient of $P_i$
as in~\ref{inp:Z2}. Each $M_i$ is ordinary by
Lemma~\ref{lem:pbw-spanning}. The $M_i$ represent the isomorphism
classes of simple objects of $\mathcal C_{\mathrm{gr}}(V)$, and
$M_i(0)=E_i$ is the lowest conformal weight space of $M_i$.
For each $i \in \{0, \dots, r\}$, set
\begin{gather*}
  h_{\min}(i) := \min\bigl\{h_k : 0 \le k \le r,\;
  h_k - h_i \in \mathbb{Z}\bigr\}, \\
  N_i := h_i - h_{\min}(i) \in \mathbb{Z}_{\ge 0},
\end{gather*}
and let $Q_i$ be the projective cover of the simple module $E_i$ over
the finite-dimensional algebra $A_{N_i}(V)$ (viewing $E_i$ as an
$A_{N_i}(V)$-module via $A_{N_i}(V) \twoheadrightarrow A(V)$).

Huang~\cite[Thms.\ 3.23 and 3.24]{Hua09} constructs projective covers
by inducing projective $A_N(V)$-modules and proves that the category is
finite abelian. He assumes that $V$ is $C_1$-cofinite in Li's sense and
that $A_N(V)$ is finite-dimensional for an integer $N$ bounding
the differences between the real parts of the lowest conformal weights.
For $V$ of CFT type, finite strong generation gives the first condition.
Proposition~\ref{prop:higher-zhu-finite}(1) gives the second under the
additional assumption that $\dim_{\mathbb{C}} A(V) < \infty$. (For $V$ simple
with $A(V)$ semisimple and all irreducible admissible modules ordinary,
finiteness of $A_n(V)$ also appears in the proof
of~\cite[Thm.\ 5.3]{DJ06}.) Here we choose the level $N_i$ separately for each $M_i$ and
describe $\Hom(\mathcal{P}_i, -)$ in part~(2).

\begin{theorem}[Projective covers in $\mathcal{C}_{\mathrm{gr}}(V)$]
\label{thm:proj-covers}
Let $V$ be a CFT-type, finitely strongly generated VOA with
$\dim_{\mathbb{C}} A(V) < \infty$. For every $i \in \{0, \dots, r\}$:
\begin{enumerate}[label=\textup{(\arabic*)}, leftmargin=2.2em]
  \item The universal level-$N_i$ module
        $\mathcal{P}_i := M(Q_i) = \bigoplus_{k \ge 0} A_{k, N_i}(V)
        \otimes_{A_{N_i}(V)} Q_i$ belongs to
        $\mathcal{C}_{\mathrm{gr}}(V)$, has $h_{\min}(i) + k$ as its
        only possible generalized $L(0)$-eigenvalue in degree $k$, and
        satisfies $(\mathcal{P}_i)_{[h_i]} = \mathcal{P}_i(N_i) \cong
        Q_i$.
  \item For every $W \in \mathcal{C}_{\mathrm{gr}}(V)$, there is a
        natural isomorphism
        \[
          \Hom_{\mathcal{C}_{\mathrm{gr}}(V)}(\mathcal{P}_i, W)
          \cong \Hom_{A_{N_i}(V)}(Q_i, W_{[h_i]}).
        \]
  \item $\mathcal{P}_i$ is the indecomposable projective cover of $M_i$
        in $\mathcal{C}_{\mathrm{gr}}(V)$. In particular,
        $\mathcal{C}_{\mathrm{gr}}(V)$ is a finite $\mathbb{C}$-linear
        abelian category.
  \item If $A(V)$ is semisimple and $h_i = h_{\min}(i)$
        \textup{(}so $N_i = 0$\textup{)}, then $Q_i = E_i$ and
        $\mathcal{P}_i = \Phi(E_i) = P_i$.
\end{enumerate}
\end{theorem}

\begin{proof}
(1) Because $Q_i$ is an indecomposable finite-dimensional
$A_{N_i}(V)$-module with simple top $E_i$, the central element
$[\omega] \in Z(A_{N_i}(V))$ acts on $Q_i$ with $h_i$ as its only
generalized eigenvalue. By Proposition~\ref{prop:higher-zhu-finite}(2),
$\dim_{\mathbb{C}} \mathcal{P}_i(k) < \infty$ for all $k \ge 0$. Since
$[L(0), v_{(q)}] = \deg(v_{(q)}) v_{(q)}$, the only possible generalized
$L(0)$-eigenvalue on $\mathcal{P}_i(k)$ is
$h_i + (k - N_i) = h_{\min}(i) + k$. Hence
$(\mathcal{P}_i)_{[h_i]} = \mathcal{P}_i(N_i) \cong Q_i$ by~\cite[Prop.\
4.6]{DJ08}. In particular $\mathcal{P}_i$ is grading-restricted, so
$\mathcal{P}_i \in \mathcal{C}_{\mathrm{gr}}(V)$ by
Proposition~\ref{prop:higher-zhu-finite}(3).

(2) Decompose $W = \bigoplus_{\bar{h} \in \mathbb{C}/\mathbb{Z}}
W_{\bar{h}}$ by $\mathbb{Z}$-cosets of generalized $L(0)$-eigenvalues.
By~\ref{inp:Z2} every simple object is one of $M_0, \dots, M_r$, and every
simple composition factor $M_k$ of $W_{\bar{h}_i}$ satisfies
$h_k \equiv h_i \pmod{\mathbb{Z}}$ and hence
$h_k - h_{\min}(i) \in \mathbb{Z}_{\ge 0}$. Therefore $W_{\bar{h}_i}$
has no generalized $L(0)$-eigenvalues in $h_{\min}(i) -
\mathbb{Z}_{>0}$, so every mode $v_{(\wt(v) - 1 + q)}$ with
$q > N_i = h_i - h_{\min}(i)$ annihilates
$W_{[h_i]} = (W_{\bar{h}_i})_{[h_i]}$. Thus
$W_{[h_i]} = \Omega_{N_i}(W)_{[h_i]}$. Since $h_i$ is the only generalized
eigenvalue of $[\omega]$ on $Q_i$, every $A_{N_i}(V)$-homomorphism
$Q_i \to \Omega_{N_i}(W)$ lands in $W_{[h_i]}$. By the adjunction proved in Section~\ref{subsec:zhu-inputs}(iii)
using~\cite[Thm.\ 4.13 and Rem.\ 4.15]{DJ08},
\[
  \Hom_{\mathcal{C}_{\mathrm{gr}}(V)}(\mathcal{P}_i, W)
  \cong \Hom_{A_{N_i}(V)}\bigl(Q_i, \Omega_{N_i}(W)\bigr)
  = \Hom_{A_{N_i}(V)}(Q_i, W_{[h_i]}).
\]

(3) Since $W \mapsto W_{[h_i]}$ is exact on
$\mathcal{C}_{\mathrm{gr}}(V)$ and $Q_i$ is projective over
$A_{N_i}(V)$, part~(2) shows that $\mathcal{P}_i$ is projective in
$\mathcal{C}_{\mathrm{gr}}(V)$. Setting $W = \mathcal{P}_i$ gives
$\End_{\mathcal{C}_{\mathrm{gr}}(V)}(\mathcal{P}_i) \cong
\End_{A_{N_i}(V)}(Q_i)$, a local finite-dimensional algebra, so
$\mathcal{P}_i$ is indecomposable. Setting $W = M_j$ yields
$\Hom_{\mathcal{C}_{\mathrm{gr}}(V)}(\mathcal{P}_i, M_j) \cong
\Hom_{A_{N_i}(V)}(Q_i, (M_j)_{[h_i]})$:
\begin{itemize}[leftmargin=1.6em]
  \item If $h_i - h_j \notin \mathbb{Z}_{\ge 0}$, then
        $(M_j)_{[h_i]} = 0$.
  \item If $h_j = h_i$, then $(M_j)_{[h_i]} = E_j$, giving
        $\Hom_{A_{N_i}(V)}(Q_i, E_j) \cong \delta_{ij} \mathbb{C}$.
  \item If $d := h_i - h_j \in \{1, \dots, N_i\}$, then
        $(M_j)_{[h_i]} = M_j(d)$ is either $0$ or a simple
        $A_{N_i}(V)$-module~\cite[Thm.\ 4.4]{DJ08}. Suppose
        $M_j(d) \ne 0$ and pick $0 \ne w \in M_j(d)$. By simplicity of
        $M_j$ and single-mode spanning~\cite[Prop.\ 4.5.6]{LL04}, there
        exist homogeneous $v, u \in V$ such that
        $w_0 := v_{(\wt(v) + d - 1)} w \in M_j(0)$ is nonzero and
        $u_{(\wt(u) - d - 1)} w_0 \in M_j(d)$ is nonzero. The element
        $a_{u,v}^{(d)}$ of Section~\ref{subsec:zhu-inputs}(ii) lies in
        $O_{d-1}(V) \subseteq O_0(V)$~\cite[Lem.\ 2.1(i)]{DLM98} and
        hence vanishes in $A(V)$, whereas
        $o(a_{u,v}^{(d)}) w = u_{(\wt(u) - d - 1)} v_{(\wt(v) + d - 1)}
        w \ne 0$~\cite[Lem.\ 4.1]{DJ08}. Thus the action of
        $A_{N_i}(V)$ on $M_j(d)$ does not factor through $A(V)$, so
        $M_j(d) \not\cong E_i$ as
        $A_{N_i}(V)$-modules and
        $\Hom_{A_{N_i}(V)}(Q_i, M_j(d)) = 0$.
\end{itemize}
Hence $\Hom_{\mathcal{C}_{\mathrm{gr}}(V)}(\mathcal{P}_i, M_j) \cong
\delta_{ij} \mathbb{C}$, so $\mathcal{P}_i$ is the projective cover of
$M_i$. Every object of $\mathcal{C}_{\mathrm{gr}}(V)$ has finite length. The
category has finite-dimensional $\Hom$-spaces, finitely many isomorphism
classes of simple objects and enough projectives. It is therefore a
finite $\mathbb{C}$-linear abelian category.

(4) If $A(V)$ is semisimple and $N_i = 0$, then $A_{N_i}(V) = A(V)$ is
semisimple, so $Q_i = E_i$ and $\mathcal{P}_i = \Phi(E_i) = P_i$.
\end{proof}

\subsection{A criterion for rationality in terms of socles}
\label{subsec:socle-embedding}

\begin{theorem}[Socle-Embedding Rationality Criterion]
\label{thm:socle-embedding}
Let $V$ be a CFT-type, finitely strongly generated complex VOA with
\emph{finite-dimensional semisimple} $A(V)$. The following conditions
are equivalent:
\begin{enumerate}[label=\textup{(\arabic*)}, leftmargin=2.2em]
  \item $V$ is rational;
  \item $\mathcal{C}_{\mathrm{gr}}(V)$ is semisimple;
  \item for every simple $M_i \in \mathcal{C}_{\mathrm{gr}}(V)$, with
        projective cover $\mathcal{P}_i$
        \textup{(}Theorem~\ref{thm:proj-covers}\textup{)},
        $\Hom_{\mathcal{C}_{\mathrm{gr}}(V)}(M_i, \mathcal{P}_i) \ne 0$.
\end{enumerate}
\end{theorem}

\begin{proof}
$(1) \Rightarrow (2)$: The generalized $L(0)$-weights of any
$W \in \mathcal{C}_{\mathrm{gr}}(V)$ lie in finitely many
$\mathbb{Z}$-cosets. In each such coset let $h$ be the lowest weight
that occurs and assign degree $n$ to $W_{[h+n]}$.
This gives $W$ an admissible grading, so rationality of $V$ implies
semisimplicity of $\mathcal{C}_{\mathrm{gr}}(V)$.
$(2) \Rightarrow (3)$ is immediate since semisimplicity gives
$\mathcal{P}_i \cong M_i$.

$(3) \Rightarrow (2)$: Fix a $\mathbb{Z}$-coset
$\bar{h} \in \mathbb{C}/\mathbb{Z}$ occurring among
$\{h_0, \dots, h_r\}$; the number $h_{\min}(i)$ is the same for all
$h_i \in \bar{h}$, and $N_i = h_i - h_{\min}(i)$. We prove by strong
induction on $s \ge 0$ that every simple $M_i$ in $\bar{h}$ with
$N_i = s$ satisfies $\mathcal{P}_i \cong M_i$.

Assume every simple $M_k$ in $\bar{h}$ with $N_k < s$ is projective in
$\mathcal{C}_{\mathrm{gr}}(V)$. By~\ref{inp:Z3}, contragredient duality
$W \mapsto W'$ is an exact contravariant autoequivalence of
$\mathcal{C}_{\mathrm{gr}}(V)$ preserving conformal weights. Let
$k^\vee$ be the index with $M_{k^\vee} \cong (M_k)'$, so that
$h_{k^\vee} = h_k$. For $h_k \in \bar h$ and $N_k < s$, the induction hypothesis applies
to both $M_k$ and $M_{k^\vee}$. Since the contragredient of a projective
is injective, $M_k \cong (M_{k^\vee})'$ is also injective.

Now let $M_i$ have $N_i = s$. Suppose that $\mathcal{P}_i$ had a
composition factor $M_k$ with $N_k < s$, and choose
$0 \subseteq F \subsetneq F' \subseteq \mathcal{P}_i$ with
$F' / F \cong M_k$. Since $M_k$ is projective, $F' \cong F \oplus M_k$, so
$M_k$ embeds in $\mathcal{P}_i$. Since $M_k$ is injective, its image is
a direct summand of $\mathcal{P}_i$. This contradicts the
indecomposability of $\mathcal{P}_i$, whose top is
$M_i \not\cong M_k$.

Hence every composition factor of $\mathcal{P}_i$ has conformal weight
in $h_i + \mathbb{Z}_{\ge 0}$, so $\mathcal{P}_i$ has no generalized
$L(0)$-eigenvalues in $h_i - \mathbb{Z}_{>0}$. Therefore
$(\mathcal{P}_i)_{[h_i]} \subseteq \Omega(\mathcal{P}_i)$ is a
finite-dimensional left $A(V)$-module, and the projective cover
surjection $p_i : \mathcal{P}_i \twoheadrightarrow M_i$ restricts to an
$A(V)$-surjection $(\mathcal{P}_i)_{[h_i]} \twoheadrightarrow E_i$. By
semisimplicity of $A(V)$, choose an $A(V)$-section
$s_i : E_i \hookrightarrow (\mathcal{P}_i)_{[h_i]} \subseteq
\Omega(\mathcal{P}_i)$, which extends by~\ref{inp:Z2} to
$\tilde{s}_i : P_i = \Phi(E_i) \to \mathcal{P}_i$ with
$p_i \circ \tilde{s}_i : P_i \twoheadrightarrow M_i$ surjective. Since
$\ker(p_i) = \rad(\mathcal{P}_i)$ is superfluous in $\mathcal{P}_i$,
$\im(\tilde{s}_i) + \rad(\mathcal{P}_i) = \mathcal{P}_i$ forces
$\tilde{s}_i : P_i \twoheadrightarrow \mathcal{P}_i$ to be surjective.

Thus $\dim_{\mathbb{C}} (\mathcal{P}_i)_{[h_i]} \le
\dim_{\mathbb{C}} P_i(0) = \dim_{\mathbb{C}} E_i$. By~(3), there is a
nonzero morphism (hence injection)
$\iota : M_i \hookrightarrow \mathcal{P}_i$, restricting to an
injection $E_i \hookrightarrow (\mathcal{P}_i)_{[h_i]}$. By dimension
count, $\iota|_{E_i} : E_i \xrightarrow{\sim} (\mathcal{P}_i)_{[h_i]}$
is an isomorphism. Hence $\im(\iota)$ contains
$(\mathcal{P}_i)_{[h_i]} \supseteq s_i(E_i) = \tilde{s}_i(P_i(0))$ and
therefore contains $\im(\tilde{s}_i) = \mathcal{P}_i$, proving
$\iota : M_i \xrightarrow{\sim} \mathcal{P}_i$. By induction every
simple in $\mathcal{C}_{\mathrm{gr}}(V)$ is projective, so
$\mathcal{C}_{\mathrm{gr}}(V)$ is semisimple.

$(2) \Rightarrow (1)$: Let $W = \bigoplus_{n \ge 0} W(n)$ be an admissible
$V$-module and $w \in W(n)$. By
Proposition~\ref{prop:higher-zhu-finite}(1), $U := A_n(V) \cdot w \subseteq
W(n) \subseteq \Omega_n(W)$ is finite-dimensional, and its inclusion extends
to a $V$-module map $f : M(U) \to W$ with $w \in f(M(U))$. Write $U =
\bigoplus_\lambda U_\lambda$ as the sum of the generalized eigenspaces of the
central element $[\omega] \in A_n(V)$. By Proposition~\ref{prop:higher-zhu-finite}(2), each
$M(U_\lambda)(k)$ is finite-dimensional. Its only possible generalized
$L(0)$-eigenvalue is $\lambda + k - n$. Hence $M(U) =
\bigoplus_\lambda M(U_\lambda)$ is grading-restricted and lies in
$\mathcal{C}_{\mathrm{gr}}(V)$ by
Proposition~\ref{prop:higher-zhu-finite}(3). By~(2) it is a finite direct
sum of simple modules, so $w$ lies in a sum of simple submodules of $W$. As
$W$ is spanned by such $w$, it is a sum of simple submodules, and therefore a
direct sum of simple submodules.
\end{proof}

The weight induction and the final comparison of lowest weight
spaces in the proof of $(3)\Rightarrow(2)$ follow McRae's proof
of~\cite[Thm.\ 5.18]{McR21}. Here contragredient duality supplies
the injectivity that rigidity supplies there. For $V$ of CFT type
with $A(V)$ semisimple, \cite[Thm.\ 4.0.10]{DGK24} gives a related
criterion. Namely, $V$ is rational if and only if $\Phi(E)$ is
simple and ordinary for every simple $A(V)$-module $E$.

\Needspace{9\baselineskip}  \section[Invertibility and Rigidity without Self-Contragredience]{Invertibility of the Dualizing Object and Rigidity without Self-Contragredience}
\label{sec:rigidity-non-selfdual}

This section establishes rigidity of the braided monoidal category
$\mathcal{C} := \mathcal{C}_{\mathrm{gr}}(V) = \mathcal{C}^1_{\mathrm{gr}}(V)$ under
hypotheses~\textup{(H1)}--\textup{(H4)} of Theorem~\ref{thm:main},
without assuming $V \cong V'$. We first give a criterion for the invertibility of a
Grothendieck--Verdier dualizing object $K$
(Lemma~\ref{lem:invertible-K}, adapting~\cite[\S3.1]{WY26}). To apply it
to $K=V'$, we need a nonzero morphism $K\boxtimes B\to V$. We obtain one
with $B=K^\#$ by adapting Liu's construction of the shifted dual and
pairing to our setting (Proposition~\ref{prop:shifted-dual},
cf.~\cite[\S6.1--\S6.3]{Liu26}). Once $K$ is invertible, we normalize
the duality and prove rigidity in
Theorem~\ref{thm:rigidity-non-selfdual}.

\subsection{Invertibility of a Grothendieck--Verdier dualizing object}
\label{subsec:invertible-K}

\begin{lemma}[Invertibility criterion for $K$; cf.~{\cite[\S3.1]{WY26}}]
\label{lem:invertible-K}
Let $\mathcal{C}$ be a $\mathbb{C}$-linear abelian braided
Grothendieck--Verdier category with simple tensor unit $\mathbf{1}$,
exact contravariant equivalence $D : \mathcal{C}^{\op}
\xrightarrow{\sim} \mathcal{C}$ satisfying $D^2 \cong
\Id_{\mathcal{C}}$, and dualizing object $K$ \textup{(}meaning
$\Hom_{\mathcal{C}}(X \boxtimes Y, K) \cong \Hom_{\mathcal{C}}(X,
D(Y))$ naturally in $X, Y \in \mathcal{C}$, whence $K \cong
D(\mathbf{1})$ canonically by Yoneda\textup{)}. Suppose there exist an
object $B \in \mathcal{C}$ and a nonzero morphism
$f : K \boxtimes B \to \mathbf{1}$. Then $K$ is invertible in
$\mathcal{C}$, with inverse
$K^{-1} \cong [K, \mathbf{1}] \cong D(K \boxtimes K)$, where
$[X, Z] := D(X \boxtimes D(Z))$ denotes the internal Hom.
\end{lemma}

\begin{proof}
By Mac Lane's coherence theorem, we may suppress associativity and unit
isomorphisms in the computations below. We identify $K$ with
$D(\mathbf{1})$ via the canonical isomorphism.

\emph{Step 1: Internal Homs and right exactness of $\boxtimes$.}
For all $W, X, Z \in \mathcal{C}$, the Grothendieck--Verdier adjunction
and $D^2 \cong \Id_{\mathcal{C}}$ give natural isomorphisms
\begin{align*}
  \Hom_{\mathcal{C}}\bigl(W,\, D(X \boxtimes D(Z))\bigr)
  &\cong \Hom_{\mathcal{C}}(W \boxtimes X \boxtimes D(Z),\, K) \\
  &\cong \Hom_{\mathcal{C}}(W \boxtimes X,\, D^2(Z)) \\
  &\cong \Hom_{\mathcal{C}}(W \boxtimes X,\, Z).
\end{align*}
Thus the functor $Z \mapsto [X, Z] = D(X \boxtimes D(Z))$ is
right adjoint to $- \boxtimes X$~\cite[Rem.\ 2.1(3)]{BD13}. As a left adjoint, $-\boxtimes X$ is right exact and in particular
preserves epimorphisms. The braiding $c_{X,-}:X\boxtimes
-\xrightarrow{\sim}-\boxtimes X$ then gives right exactness of
$X\boxtimes -$.

\emph{Step 2: Evaluating $[K, K]$ and $E := [K, \mathbf{1}]$.}
Because $\mathbf{1}$ is simple (hence nonzero) and $D$ is an
equivalence, $K \cong D(\mathbf{1})$ is simple and nonzero. Using $D(K) \cong D^2(\mathbf{1}) \cong \mathbf{1}$, we obtain
\[
  [K, K] = D(K \boxtimes D(K))
  \cong D(K \boxtimes \mathbf{1})
  \cong D(K) \cong \mathbf{1},
\]
so $[K, K]$ is simple. Let $a : [K, K] \boxtimes K \to K$ be the
evaluation morphism adjoint to $\Id_{[K, K]}$, and let
$u_K : \mathbf{1} \to [K, K]$ be the adjoint of
$\Id_K : \mathbf{1} \boxtimes K \to K$, so that
$a \circ (u_K \boxtimes \Id_K) = \Id_K$.

Set $E := [K, \mathbf{1}] = D(K \boxtimes D(\mathbf{1})) \cong
D(K \boxtimes K)$. Composing the given nonzero morphism
$f : K \boxtimes B \to \mathbf{1}$ with the braiding
$c_{B, K} : B \boxtimes K \xrightarrow{\sim} K \boxtimes B$ yields a
nonzero morphism $f \circ c_{B, K} : B \boxtimes K \to \mathbf{1}$,
whose adjoint is a nonzero morphism $B \to E$. Thus $E \ne 0$, so
$\Id_E \ne 0$, and its adjoint---the evaluation morphism
$e : E \boxtimes K \to \mathbf{1}$---is nonzero. Since $\mathbf{1}$ is
simple, $e : E \boxtimes K \to \mathbf{1}$ is an epimorphism.

\emph{Step 3: The morphism $\phi_K : K \boxtimes E \to [K, K]$ is an
isomorphism.}
Since $K \boxtimes -$ is right exact and $e$ is epic,
$\Id_K \boxtimes e : (K \boxtimes E) \boxtimes K \to K \boxtimes
\mathbf{1} = K$ is epic, hence nonzero (as $K \ne 0$). Let
$\phi_K : K \boxtimes E \to [K, K]$ be the adjoint of
$\Id_K \boxtimes e$, characterized by
\[
  a \circ (\phi_K \boxtimes \Id_K) = \Id_K \boxtimes e.
\]
Then $\phi_K \ne 0$, so simplicity of $[K, K] \cong \mathbf{1}$ implies
that $\phi_K : K \boxtimes E \twoheadrightarrow [K, K]$ is an
epimorphism.

Let $k : N \hookrightarrow K \boxtimes E$ be $\ker(\phi_K)$ (so
$\phi_K \circ k = 0$), and define $\psi : E \boxtimes [K, K] \to E$ as
the adjoint of
$e \circ (\Id_E \boxtimes a) : (E \boxtimes [K, K]) \boxtimes K \to
\mathbf{1}$, characterized by
\[
  e \circ (\psi \boxtimes \Id_K) = e \circ (\Id_E \boxtimes a).
\]
Applying the adjunction bijection $g \mapsto e \circ (g \boxtimes
\Id_K)$ from $\Hom_{\mathcal{C}}(E \boxtimes K \boxtimes E, E)$ to
$\Hom_{\mathcal{C}}(E \boxtimes K \boxtimes E \boxtimes K, \mathbf{1})$
gives
\begin{align*}
  e \circ \bigl((\psi \circ (\Id_E \boxtimes \phi_K)) \boxtimes \Id_K\bigr)
  &= e \circ (\psi \boxtimes \Id_K) \circ
     (\Id_E \boxtimes \phi_K \boxtimes \Id_K) \\
  &= e \circ (\Id_E \boxtimes a) \circ
     (\Id_E \boxtimes \phi_K \boxtimes \Id_K) \\
  &= e \circ (\Id_{E \boxtimes K} \boxtimes e)
   = e \boxtimes e \\
  &= e \circ (e \boxtimes \Id_{E \boxtimes K})
   = e \circ \bigl((e \boxtimes \Id_E) \boxtimes \Id_K\bigr),
\end{align*}
where the fourth and fifth equalities follow from functoriality of
$\boxtimes$ and the unitor coherence identity
$\ell_{\mathbf{1}} = \mathfrak{r}_{\mathbf{1}} :
\mathbf{1} \boxtimes \mathbf{1} \xrightarrow{\sim} \mathbf{1}$. By
adjunction, $\psi \circ (\Id_E \boxtimes \phi_K) = e \boxtimes \Id_E$.

Set $L := a \boxtimes \Id_E : [K, K] \boxtimes (K \boxtimes E) \to
K \boxtimes E$, $R := \Id_K \boxtimes \psi : (K \boxtimes E) \boxtimes
[K, K] \to K \boxtimes E$, and
$m := \Id_K \boxtimes e \boxtimes \Id_E : (K \boxtimes E) \boxtimes
(K \boxtimes E) \to K \boxtimes E$. Then
\begin{align*}
  L \circ (\phi_K \boxtimes \Id_{K \boxtimes E})
  &= \bigl(a \circ (\phi_K \boxtimes \Id_K)\bigr) \boxtimes \Id_E
   = m \\
  &= \Id_K \boxtimes \bigl(\psi \circ (\Id_E \boxtimes \phi_K)\bigr)
   = R \circ (\Id_{K \boxtimes E} \boxtimes \phi_K).
\end{align*}
Set $F := L \circ (\Id_{[K, K]} \boxtimes k) : [K, K] \boxtimes N
\to K \boxtimes E$. By functoriality of $\boxtimes$ and the identity
$\phi_K \circ k = 0$, we obtain
\begin{align*}
  F \circ (\phi_K \boxtimes \Id_N)
  &= L \circ (\phi_K \boxtimes \Id_{K \boxtimes E}) \circ
     (\Id_{K \boxtimes E} \boxtimes k) \\
  &= m \circ (\Id_{K \boxtimes E} \boxtimes k) \\
  &= R \circ (\Id_{K \boxtimes E} \boxtimes \phi_K) \circ
     (\Id_{K \boxtimes E} \boxtimes k) \\
  &= R \circ \bigl(\Id_{K \boxtimes E} \boxtimes (\phi_K \circ k)\bigr)
   = 0.
\end{align*}
Because $\phi_K$ is epic and $- \boxtimes N$ is right exact,
$\phi_K \boxtimes \Id_N$ is epic, forcing $F = 0$. On the other hand,
$a \circ (u_K \boxtimes \Id_K) = \Id_K$ gives
$L \circ (u_K \boxtimes \Id_{K \boxtimes E}) = \Id_{K \boxtimes E}$,
whence
\begin{align*}
  k &= L \circ (u_K \boxtimes \Id_{K \boxtimes E}) \circ
       (\Id_{\mathbf{1}} \boxtimes k) \\
    &= L \circ (\Id_{[K, K]} \boxtimes k) \circ (u_K \boxtimes \Id_N)
     = F \circ (u_K \boxtimes \Id_N) = 0.
\end{align*}
Thus $\ker(\phi_K) = 0$. Since $\mathcal{C}$ is abelian and $\phi_K$
is both epic and monic, $\phi_K : K \boxtimes E \xrightarrow{\sim}
[K, K] \cong \mathbf{1}$ is an isomorphism. Composing with the braiding
$c_{E, K}$ gives $E \boxtimes K \cong \mathbf{1}$ as well, so $K$ is
invertible with inverse $K^{-1} \cong E = [K, \mathbf{1}]$.
\end{proof}

\subsection{Construction of the shifted dual $M^\#$ without assuming rationality}
\label{subsec:shifted-dual}

In~\cite[\S6.1--\S6.3]{Liu26}, Liu constructs a shifted dual $M^\#$ and
a nonzero intertwining operator $I_M \in I\binom{V}{M\, M^\#}$ under
the standing hypothesis that $V$ is rational.
Proposition~\ref{prop:shifted-dual} carries out this construction under
hypotheses~\textup{(H1)}--\textup{(H4)} of Theorem~\ref{thm:main}, which
do not include rationality. At the end of the proof of~\cite[Lem.\ 6.6]{Liu26}, Liu
uses~\cite[Thm.\ 8.1]{DLM98t} to prove that $M^\#$ is ordinary.
We use Lemma~\ref{lem:pbw-spanning} instead and give the full argument
under our hypotheses. For $C_2$-cofinite $V$, Wang and Yang~\cite[Props.\ 6.6 and~6.18]{WY26}
also obtain both the vector $h$ (up to a factor of $2$) and the isomorphism
$V\cong V^\#$. They assume a condition on the one-point function of $V$
but do not assume rationality.

\begin{proposition}[Shifted dual $M^\#$ without rationality; cf.~{\cite[\S6.1--\S6.3]{Liu26}}]
\label{prop:shifted-dual}
Let $V = \bigoplus_{n \ge 0} V_n$ satisfy~\textup{(H1)}--\textup{(H4)}
of Theorem~\ref{thm:main}, and let $M_0 = V, M_1, \dots, M_r$ be the
pairwise non-isomorphic irreducible ordinary $V$-modules
\textup{(}exhausting all irreducible admissible $V$-modules
by~\ref{inp:Z2} and Lemma~\ref{lem:pbw-spanning}\textup{)}. Then:
\begin{enumerate}[label=\textup{(\arabic*)}, leftmargin=2.2em]
  \item There exists $h \in V_1$ such that the shifted conformal vector
        $\omega' := \omega + \frac{1}{2} T h$ \textup{(}with modes
        $L'(j) := (\omega')_{(j+1)} = L(j) - \frac{j+1}{2} h_{(j)}$\textup{)}
        satisfies $L'(1) V_1 = 0$, $h_{(0)}$ acts semisimply on $V$
        with integral eigenvalues $\gamma$ satisfying $\gamma \le d - 1$ on
        $V_d$ for $d > 0$, and $2 L'(0) = 2 L(0) - h_{(0)}$ acts on $V$
        with integral eigenvalues.
  \item For every $M \in \{M_0, \dots, M_r\}$, the vector space
        $M^\# := \bigoplus_{n \ge 0} M(n)^*$ equipped with the vertex
        operator
        \[
          \bigl\langle Y_{M^\#}(u, z) x,\, y \bigr\rangle
          := \bigl\langle x,\, Y_M\bigl(J_V(z) u, z^{-1}\bigr) y
             \bigr\rangle,
        \]
        where
        $J_P(z) := e^{z L'_P(1)} e^{\pi i L'_P(0)} z^{-2 L'_P(0)}$
        \textup{(}$P = V, M$, with $L'_P(j) := (\omega')_{(j+1)}$ acting
        on $P$\textup{)}, is an \emph{irreducible
        ordinary} $V$-module \textup{(}hence $M^\# \in
        \mathcal{C}_{\mathrm{gr}}(V)$\textup{)}, and there exists a
        nonzero ordinary intertwining operator
        $I_M \in I\binom{V}{M\, M^\#}$ with respect to the
        \emph{original} conformal vector $\omega$.
\end{enumerate}
\end{proposition}

\begin{proof}
By~\textup{(H1)}--\textup{(H3)} and~\cite[Thm.\ A.1]{Liu26} (which
assumes neither rationality nor $V \cong V'$), $V$ satisfies the
one-point modular invariance property of
Section~\ref{subsec:one-point}(2).

\emph{Step 1: Existence of $h \in V_1$~\textup{(}cf.~\cite[Lem.\
6.1]{Liu26}\textup{)}.}
For $a, b \in V_1$, define $\kappa(a, b)\mathbf{1} := a_{(1)} b$ and
$\rho(a)\mathbf{1} := L(1) a$. We look for $h \in V_1$ with
$\rho = \kappa(h, -)$. Skew-symmetry and $T\mathbf{1} = 0$ imply that
$\kappa$ is symmetric, so such an $h$ exists if $\rho(a) = 0$ for every
$a \in \rad(\kappa)$. Fix $a \in \rad(\kappa)$, and let
$\epsilon \in V'$ be the vacuum projection
($\langle \epsilon, v \rangle \mathbf{1}$ is the component of $v$ in
$V_0 = \mathbb{C}\mathbf{1}$). By~\cite[\S5.2]{FHL93},
for any $v \in V$,
\[
  \langle a_{(-1)} \epsilon, v \rangle
  = \bigl\langle \epsilon,\, \bigl(-a_{(1)} - (L(1) a)_{(0)}\bigr) v
    \bigr\rangle
  = -\langle \epsilon, a_{(1)} v \rangle
\]
since $\mathbf{1}_{(0)} = 0$. The last pairing vanishes on $V_1$
because $a \in \rad(\kappa)$ and on every other $V_n$ by weight.
Thus $a_{(-1)} \epsilon = 0$.

We claim that $a_{(0)}$ is nilpotent on every $V_j$. Suppose not, and
choose $j$ minimal such that $a_{(0)} u = \lambda u$ for some
$0 \ne u \in V_j$ and $\lambda \ne 0$; then $j \ge 1$, since
$a_{(0)}\mathbf{1} = 0$. Skew-symmetry and
$a_{(1)} a = \kappa(a, a)\mathbf{1} = 0$ give
$a_{(0)} a = -a_{(0)} a + T(a_{(1)} a) = -a_{(0)} a$, so $a_{(0)} a = 0$
and $[a_{(0)}, a_{(s)}] = 0$ for all $s \in \mathbb{Z}$. For $s > 0$,
$a_{(s)} u \in V_{j - s}$ either vanishes or has $a_{(0)}$-eigenvalue
$\lambda$, forcing $a_{(s)} u = 0$ by minimality of $j$. By the
commutator formula and $a_{(-1)} \epsilon = 0$,
\begin{align*}
  a_{(-1)} Y_{V'}(u, z) \epsilon
  &= [a_{(-1)}, Y_{V'}(u, z)] \epsilon \\
  &= \sum_{s \ge 0} \binom{-1}{s} z^{-1 - s} Y_{V'}(a_{(s)} u, z)
     \epsilon
   = \lambda z^{-1} Y_{V'}(u, z) \epsilon.
\end{align*}
By weak associativity, $\ker(v \mapsto Y_{V'}(v, z)\epsilon)$ is a
$V$-submodule of $V$; since $Y_{V'}(\mathbf{1}, z)\epsilon = \epsilon
\ne 0$ and $V$ is simple, this kernel is $0$, so
$Y_{V'}(u, z)\epsilon \ne 0$. Because $a_{(-1)}$ cannot lower the order
in $z$, comparing lowest powers of $z$ gives a contradiction.

Nilpotency of $a_{(0)}$ on each $V_j$ gives $\tr_{V_j}(a_{(0)}) = 0$.
By~\cite[(6.3.2)--(6.3.3)]{FBZ04},
$R(\phi)^{-1} a = a + \frac{1}{2}\rho(a)\mathbf{1}$, so
$Z_V(a, \tau) = \frac{1}{2}\rho(a) Z_V(\mathbf{1}, \tau)$. Applying the
$S$-transformation $\tau \mapsto -1/\tau$ of~\cite[Thm.\ A.1]{Liu26}
yields
\[
  \tau f(\tau)
  = \frac{\rho(a)}{2} \sum_{i=0}^r S_{0i} Z_{M_i}(\mathbf{1}, \tau),
  \qquad f(\tau) := \sum_{i=0}^r S_{0i} Z_{M_i}(a, \tau).
\]
Set $W := \spanop_{\mathbb{C}}\{Z_{M_i}(a, \tau),\,
Z_{M_i}(\mathbf{1}, \tau) : 0 \le i \le r\}$. Since each $M_i$ is
irreducible ordinary, translation $\Delta : g(\tau) \mapsto g(\tau + 1)$
acts diagonally on each $Z_{M_i}(u, \tau)$ with eigenvalue
$e^{2\pi i(h_i - c/24)} \ne 0$, hence semisimply on $W$. Let
$P(x) := \prod_\mu (x - \mu)$ over the distinct eigenvalues $\mu \ne 0$
of $\Delta|_W$, and decompose $f = \sum_\mu f_\mu$ into
$\Delta$-eigenvectors. Because $(\Delta - \mu)(\tau f_\mu) = \mu f_\mu$ and
$\tau f \in W$, we have $0 = P(\Delta)(\tau f) = \sum_\mu \mu P'(\mu)
f_\mu$. Since $\mu P'(\mu) \ne 0$ for all $\mu$, $f = 0$, whence
$\frac{1}{2}\rho(a) Z_V(\mathbf{1}, -1/\tau) = 0$. Because
$Z_V(\mathbf{1}, \tau) = q^{-c/24}(1 + \sum_{n \ge 1} \dim_{\mathbb{C}} V_n\,
q^n) \not\equiv 0$, $\rho(a) = 0$. Thus $\rho = \kappa(h, -)$ for some
$h \in V_1$.

\emph{Step 2: Integrality and charge bound on $V$~\textup{(}cf.~\cite[Lem.\
6.2]{Liu26}\textup{)}.}
The \emph{charge} of an $h_{(0)}$-eigenvector is its
$h_{(0)}$-eigenvalue. Set $\omega' := \omega + \frac{1}{2} T h$. Since
$(T h)_{(j+1)} = -(j+1) h_{(j)}$, its modes are
$L'(j) := (\omega')_{(j+1)} = L(j) - \frac{j+1}{2} h_{(j)}$. Using
$[L(i), h_{(j)}] = -j h_{(i+j)} + \binom{i+1}{2}\rho(h)\delta_{i+j, 0}$
and $[h_{(i)}, h_{(j)}] = i\rho(h)\delta_{i+j, 0}$ (as
$\kappa(h, h) = \rho(h)$), direct computation gives
$[h_{(0)}, L'(i)] = 0$, the Virasoro relations for $L'(i)$,
$L'(-1) = T$, and
$L'(1) u = (\rho(u) - \kappa(h, u))\mathbf{1} = 0$ for all $u \in V_1$.

For homogeneous $a \in V_d$ ($d > 0$) and $b \in V_e$, write
$a_{(d + e - 1)} b = B_e(a, b)\mathbf{1}$. If $a \ne 0$, simplicity of
$V$~\cite[Prop.\ 4.5.6]{LL04} gives
$V = \spanop_{\mathbb{C}}\{u_{(j)} a : u \in V,\, j \in \mathbb{Z}\}$,
so skew-symmetry yields $B_e(a, -) \ne 0$ for some $e \ge 1$ (while
$B_0(a, -) = 0$ by the creation property). If $L'(1) a = 0$ and
$w := (h_{(0)} - \gamma) a$ with $\gamma \in \mathbb{C}$, then
$a_{(d + e - 2)} b \in V_1 \subseteq \ker L'(1)$, so applying
$[L'(1), a_{(d + e - 2)}]$ to $b \in V_e$ ($e \ge 1$) yields
\[
  (d - e - \gamma) B_e(a, b) - B_e(w, b)
  = -B_{e - 1}\bigl(a, L'(1) b\bigr).
\]
If $w = 0$, so that $a$ has charge $\gamma$, take
$e \ge 1$ minimal with $B_e(a, -) \ne 0$; the identity gives
$\gamma = d - e \in \mathbb{Z}$, so $\gamma \le d - 1$. Suppose now that
$h_{(0)}$ is not semisimple on $V_d \cap \ker L'(1)$, and choose $a$ in
this space such that $w \ne 0$ has charge $\gamma$. By the previous case,
the minimal $e_0$ with $B_{e_0}(w, -) \ne 0$ is $d - \gamma$. For
$e < e_0$ the identity reads
$(e_0 - e) B_e(a, b) = -B_{e - 1}(a, L'(1) b)$, so $B_e(a, -) = 0$ by
induction on $e$. For $e = e_0$ it then gives $B_{e_0}(w, -) = 0$, a
contradiction.

For $d = 0$, $h_{(0)}\mathbf{1} = 0$. For $d = 1$,
$V_1 = V_1 \cap \ker L'(1)$ (and $T V_0 = 0$), so $h_{(0)}$ already
acts semisimply on $V_1$ with integral eigenvalues
$\gamma \le 0 = 1 - 1$. For $a \in V_{d'} \cap \ker L'(1)$ ($d' \ge 1$) of charge
$\gamma \le d' - 1$ and $j > 0$, we have
$L'(1) T^j a = j(2d' - \gamma + j - 1) T^{j - 1} a$.
The coefficient satisfies $j(2d' - \gamma + j - 1) \ge j(d' + j) > 0$. For
$d \ge 2$ we argue by induction on $d$. Since $V_{d - 1}$ is spanned by
vectors $T^{j - 1} a$ with $a$ of this form and $j \ge 1$, the operator
$L'(1) T$ is invertible on
$V_{d - 1}$, whence $V_d = (V_d \cap \ker L'(1)) \oplus T V_{d - 1}$.
Because $[h_{(0)}, T] = 0$, this proves~(1).

\emph{Step 3: Charge bound on $M$~\textup{(}cf.~\cite[Lem.\
6.3]{Liu26}\textup{)}.}
Fix $M \in \{M_0, \dots, M_r\}$. Since $M(0)$ is finite-dimensional and $h_{(0)}$-invariant, we can
choose a nonzero $h_{(0)}$-eigenvector in $M(0)$ with eigenvalue
$\gamma_0 \in \mathbb{C}$. This vector generates $M$ by irreducibility. Because
$[h_{(0)}, u_{(i)}] = (h_{(0)} u)_{(i)}$ and $h_{(0)}$ acts semisimply
with integral eigenvalues on $V$, $h_{(0)}$ acts semisimply on $M$ with
eigenvalues in $\gamma_0 + \mathbb{Z}$. By~\textup{(H4)}, lift a finite
basis of $M / C_1(M)$ to homogeneous $h_{(0)}$-eigenvectors and choose
$C_M \in \mathbb{R}$ so that $\operatorname{Re}\gamma \le n + C_M$ on
these lifts and on $M(0)$. We show by induction on $n$ that the same
bound holds on $M(n)$. A spanning element
$u_{(-1)} y \in C_1(M) \cap M(n)$ with $u \in V_+$ of charge
$\alpha \le \wt(u) - 1$ and $y \in M(n - \wt(u))$ of charge $\gamma$
satisfies
$\operatorname{Re}(\alpha + \gamma) \le (\wt(u) - 1) +
(n - \wt(u) + C_M) < n + C_M$. Thus
$\operatorname{Re}\gamma \le n + C_M$ on all of $M(n)$.

\emph{Step 4: Irreducibility and ordinariness of $M^\#$~\textup{(}cf.~\cite[Lems.\
6.4, 6.6]{Liu26}\textup{)}.}
Because $L'_P(1)$ lowers $L(0)$-weight by $1$, $e^{z L'_P(1)}$
truncates on every vector; by Step~2, $2 L'_V(0)$ has integral
eigenvalues on $V$, so $J_V(z) u \in V[z, z^{-1}]$ for all $u \in V$.
Write $u^\#_{(m)}$ for the modes of $Y_{M^\#}(u, z)$, and $L^\#(j)$,
$L'^\#(j)$ and $T^\#$ for the operators on $M^\#$ given by $\omega$,
$\omega'$ and $L^\#(-1)$. For homogeneous $u \in V_d$ of charge $\alpha$, $u^\#_{(m)}$ maps
$(M_{[\lambda]})^*$ into $(M_{[\lambda + d - \alpha - m - 1]})^*$.
For fixed $\lambda$ the target vanishes for $m \gg 0$ since $M$ is
lower-bounded. Each $x \in M^\#$ has finite support, so
$Y_{M^\#}(u, z) x \in M^\#((z))$. Also,
$J_V(z)\mathbf{1} = \mathbf{1}$ gives
$Y_{M^\#}(\mathbf{1}, z) = \Id_{M^\#}$. It remains to prove the Jacobi identity for $Y_{M^\#}$.

\emph{The conjugation identity.} For $P = V, M$ and $u \in V$ we claim that
\[
  Y_P\bigl(J_V(s) u,\, s^{-1} - z^{-1}\bigr) J_P(z)
  = J_P(z) Y_P(u, s - z),
\]
where $s = z + (s - z)$ and both sides are expanded in powers of $r := s -
z$; in particular $s^{-1} - z^{-1} = -r z^{-2}(1 + r/z)^{-1}$. (On $M$ the
operator $z^{-2L'_M(0)}$ may involve non-integral powers of $z$; we fix a
branch of $\log z$.) Since $[L'_P(0), Y_P(u, r)] = Y_P(L'_V(0) u, r) + r
\partial_r Y_P(u, r)$, conjugation by $e^{\pi i L'_P(0)} z^{-2L'_P(0)}$ turns
$Y_P(u, r)$ into $Y_P(b, -z^{-2} r)$ with $b := e^{\pi i L'_V(0)}
z^{-2L'_V(0)} u$. Next, for $b \in V$,
\[
  e^{t L'_P(1)} Y_P(b, \xi) e^{-t L'_P(1)}
  = Y_P\Bigl(e^{t(1 - t\xi) L'_V(1)} (1 - t\xi)^{-2L'_V(0)} b,\;
    \frac{\xi}{1 - t\xi}\Bigr)
\]
as power series in $t$. Both sides equal $Y_P(b, \xi)$ at $t = 0$, and both
satisfy $\partial_t F = [L'_P(1), F]$: for the right-hand side this follows
from
\[
  [L'_P(1), Y_P(b, \xi)]
  = Y_P\bigl((L'_V(1) + 2\xi L'_V(0) + \xi^2 L'_V(-1)) b,\, \xi\bigr),
\]
the relation $[L'_V(1), L'_V(0)] = L'_V(1)$, and $L'_V(-1) = T$. Since $L'_P(1)$ is locally nilpotent, the coefficient of each power of
$\xi$ on a fixed vector is a polynomial in $t$. We may therefore make
the following substitutions. Put
$t = z$ and $\xi = -z^{-2} r$. Then $1 - t\xi = s/z$ and $\xi/(1 - t\xi) =
s^{-1} - z^{-1}$, and the vector on the right becomes $e^{s L'_V(1)}
(s/z)^{-2L'_V(0)} b = J_V(s) u$. This proves the claim.

\emph{The Jacobi identity.} Let $x \in M^\#$ and $y \in M$. Since $x$ is
supported on finitely many $M(n)^*$, the Jacobi identity on $M$ says that,
for $b, c \in V$, the series
\begin{gather*}
  \langle x, Y_M(b, \zeta_1) Y_M(c, \zeta_2) y \rangle, \qquad
  \langle x, Y_M(c, \zeta_2) Y_M(b, \zeta_1) y \rangle, \\
  \langle x, Y_M(Y(b, \zeta_1 - \zeta_2) c, \zeta_2) y \rangle
\end{gather*}
are the expansions of a single element of $\mathbb{C}[\zeta_1^{\pm 1},
\zeta_2^{\pm 1}, (\zeta_1 - \zeta_2)^{-1}]$ in the regions $|\zeta_1| >
|\zeta_2|$, $|\zeta_2| > |\zeta_1|$ and $|\zeta_2| > |\zeta_1 - \zeta_2|$;
conversely, this property gives the Jacobi identity on taking
residues (cf.~\cite[\S3.2--\S3.4]{LL04}). For $u, v \in V$, the definition of
$Y_{M^\#}$ and the conjugation identity with $P = V$ give
\begin{align*}
  \bigl\langle Y_{M^\#}(u, s) Y_{M^\#}(v, z) x,\, y \bigr\rangle
  &= \bigl\langle x,\, Y_M(J_V(z) v, z^{-1}) Y_M(J_V(s) u, s^{-1}) y
     \bigr\rangle, \\
  \bigl\langle Y_{M^\#}(v, z) Y_{M^\#}(u, s) x,\, y \bigr\rangle
  &= \bigl\langle x,\, Y_M(J_V(s) u, s^{-1}) Y_M(J_V(z) v, z^{-1}) y
     \bigr\rangle, \\
  \bigl\langle Y_{M^\#}(Y(u, s - z) v, z) x,\, y \bigr\rangle
  &= \bigl\langle x,\, Y_M\bigl(J_V(z) Y(u, s - z) v,\, z^{-1}\bigr) y
     \bigr\rangle \\
  &= \bigl\langle x,\, Y_M(b, z^{-1}) y \bigr\rangle, \\
  &\qquad b := Y(J_V(s) u, s^{-1} - z^{-1}) J_V(z) v.
\end{align*}
Here $J_V(s) u$ and $J_V(z) v$ are Laurent polynomials in $s$ and in $z$
with coefficients in $V$. Substitute $\zeta_1 = s^{-1}$ and $\zeta_2 =
z^{-1}$, so that $\zeta_1 - \zeta_2 = (z - s)/(sz)$. In the third series $s =
z + (s - z)$, and $(\zeta_1 - \zeta_2)/\zeta_2 = -(s - z)/s$ is a power series
in $(s - z)/z$ without constant term, so expanding in powers of $\zeta_1 -
\zeta_2$ and then of $s - z$ gives the expansion for $|z| > |s - z|$. The three
pairings are therefore the expansions of a single element of $\mathbb{C}[s^{\pm 1}, z^{\pm 1},
(s - z)^{-1}]$ in the regions $|s| > |z|$, $|z| > |s|$ and $|z| > |s - z|$,
respectively. Taking residues against $s^i (s - z)^j$ for $i, j \in
\mathbb{Z}$ gives the Jacobi identity for $Y_{M^\#}$, so $M^\#$ is a weak
$V$-module; the Virasoro relations and the $L(-1)$-derivative property on
$M^\#$ follow from this identity and $Y_{M^\#}(\mathbf{1}, z) =
\Id_{M^\#}$. Rationality of $V$ is not used.

Both $h$ and $\omega'$ are annihilated by $L'(1)$ and have
$L'(0)$-weights $1$ and $2$, respectively. Evaluating first at $u=h$ and
then at $u=\omega'$ gives $h^\#_{(0)}=-(h_{(0)})^t$ and
$L'^\#(j)=L'(-j)^t$. Hence $L^\#(0)=(L(0)-h_{(0)})^t$.

Consequently, the joint eigenspace of $(L^\#(0), h^\#_{(0)})$ with
eigenvalue $(\lambda - \gamma, -\gamma)$ is the dual of the joint
eigenspace of $(L(0), h_{(0)})$ on $M$ with eigenvalue
$(\lambda, \gamma)$, which is finite-dimensional because $M$ is
ordinary. Write $\lambda = h_M + n$ with $n \in \mathbb{Z}_{\ge 0}$ and
$\gamma = \gamma_0 + k$ with $k \in \mathbb{Z}$. By Step~3, the
$L^\#(0)$-eigenvalues
$\lambda - \gamma = (h_M - \gamma_0) + (n - k)$ on $M^\#$ lie in the
single coset $(h_M - \gamma_0) + \mathbb{Z}$ and satisfy
$\operatorname{Re}(\lambda - \gamma) = \operatorname{Re} h_M + n -
\operatorname{Re}\gamma \ge \operatorname{Re} h_M - C_M$. Hence there is
a unique $L^\#(0)$-eigenvalue
$h_{M^\#} \in (h_M - \gamma_0) + \mathbb{Z}$ of minimal real part, and
setting
$M^\#(m) := M^\#_{[h_{M^\#} + m]}$ ($m \ge 0$) equips $M^\#$ with an
admissible $\mathbb{Z}_{\ge 0}$-grading (distinct in general from the
vector-space decomposition $\bigoplus_{n \ge 0} M(n)^*$).

Any $V$-submodule $N \subseteq M^\#$ is invariant under the commuting
semisimple operators $L^\#(0)$ and $h^\#_{(0)}$, so $N$ is the direct
sum of its intersections with the finite-dimensional joint eigenspaces
of $(L^\#(0), h^\#_{(0)})$. If $0 \subsetneq N \subsetneq M^\#$, its
annihilator
$N^\perp := \{y \in M : \langle x, y \rangle = 0\ \forall x \in N\}$
satisfies $0 \subsetneq N^\perp \subsetneq M$. Applying the argument in
the proof of~\cite[Prop.\ 5.3.1]{FHL93} to $L'_V$ gives $J_V(z^{-1}) J_V(z) =
e^{2\pi i L'_V(0)}$, so for all $u \in V$, $x \in N$, and $y \in N^\perp$,
\[
  \bigl\langle x,\, Y_M\bigl(e^{2\pi i L'_V(0)} u, z\bigr) y
  \bigr\rangle
  = \bigl\langle Y_{M^\#}\bigl(J_V(z) u, z^{-1}\bigr) x,\, y
    \bigr\rangle = 0.
\]
Since $e^{2\pi i L'_V(0)}$ is invertible on $V$, $N^\perp$ is a proper
nonzero $V$-submodule of $M$, contradicting irreducibility of $M$. Thus
$M^\#$ is an \emph{irreducible admissible} $V$-module.

It remains to prove that $M^\#$ is ordinary. By~\ref{inp:Z2}, $M^\#(0)$
is a simple module over the finite-dimensional algebra $A(V)$, so
$\dim_{\mathbb{C}} M^\#(0) < \infty$. Lemma~\ref{lem:pbw-spanning},
which replaces~\cite[Thm.\ 8.1]{DLM98t} here and uses only
\textup{(H1)} and~\textup{(H2)}, then yields
$\dim_{\mathbb{C}} M^\#(m) < \infty$ for all $m \ge 0$. Because
$L^\#(0)|_{M^\#(m)} = (h_{M^\#} + m)\Id$, $M^\#$ is an irreducible
ordinary $V$-module, hence $M^\# \in \mathcal{C}_{\mathrm{gr}}(V)$.

\emph{Step 5: Nonzero intertwining operator
$I_M \in I\binom{V}{M\, M^\#}$~\textup{(}cf.~\cite[\S6.3, Lem.\
6.8]{Liu26}\textup{)}.}
Let $\epsilon \in V^\#$ be the vacuum projection. Since
$L'(1) V_1 = 0$ and $V_{<0} = 0$, we have
$T^\# \epsilon = L'^\#(-1)\epsilon = L'(1)^t \epsilon = 0$; lower
truncation and $[T^\#, u^\#_{(j+1)}] = -(j+1) u^\#_{(j)}$ force
$u^\#_{(j)} \epsilon = 0$ for all $u \in V$ and $j \ge 0$. Hence
$\iota : V \to V^\#$, $v \mapsto v^\#_{(-1)} \epsilon$, is a nonzero
$V$-module homomorphism (with $\iota(\mathbf{1}) = \epsilon \ne 0$),
thus an isomorphism since $V$ is simple and $V^\#$ is irreducible by
Step~4. Setting $B(v, u) := \langle \iota(v), u \rangle$ yields a
nondegenerate bilinear form on $V$ satisfying
$B(Y(a, z) v, u) = B(v, Y(J_V(z) a, z^{-1}) u)$ and pairing the
$(\lambda, \gamma)$ joint eigenspace nondegenerately with
$(\lambda - \gamma, -\gamma)$.

Define $I_M : M \otimes M^\# \to V\{z\}$ for $y \in M$, $x \in M^\#$,
and $u \in V$ by
\[
  B\bigl(I_M(y, z) x,\, u\bigr)
  := \bigl\langle x,\, e^{z^{-1} T_M} Y_M(u, -z^{-1}) J_M(z) y
     \bigr\rangle,
\]
where $T_M := L_M(-1)$. By linearity we may take $u$ to be a joint eigenvector of $L(0)$
and $h_{(0)}$. For $y \in M_{d, \alpha}$ (meaning $L(0) y = d y$ and
$h_{(0)} y = \alpha y$) and $x \in (M_{e, \beta})^*$ (so
$L^\#(0) x = (e - \beta) x$ and $h^\#_{(0)} x = -\beta x$), the
right-hand side vanishes unless $u$ has charge $\beta - \alpha$.
In that case only the power $z^{\wt(u) - d - e + \alpha}$ occurs. Since $B$
pairs the $(\lambda, \gamma)$ joint eigenspace with the
$(\lambda - \gamma, -\gamma)$ one, the corresponding coefficient lies in the
$(d_v, \alpha - \beta)$ joint eigenspace of $V$ with
$d_v = \wt(u) + \alpha - \beta \in \mathbb{Z}_{\ge 0}$ (since
$V_{<0} = 0$), so the exponent satisfies
\[
  \wt(u) - d - e + \alpha
  = d_v + \beta - d - e \in (\beta - d - e) + \mathbb{Z}_{\ge 0}
\]
independently of $u$ (giving lower truncation) and matches the
$L(0)$-grading with respect to $\omega$ (since
$d + (e - \beta) + (\wt(u) - d - e + \alpha) = d_v$). By the
$\mathfrak{sl}_2$-commutators of $L'(-1) = T, L'(0), L'(1)$,
$\partial_z J_M(z) - z^{-2} T_M J_M(z) = J_M(z) T_M$, which combined
with the $L(-1)$-derivative property of the skew-symmetric intertwiner
$I(y, r) u := e^{r T_M} Y_M(u, -r) y$ yields the $L(-1)$-derivative
property of $I_M$. The Jacobi identity for $I_M$ follows from
invariance of $B$, the Jacobi identity for $I$, and the conjugation
identity of Step~4 (cf.~\cite[Lem.\ 6.8]{Liu26}).

Explicitly, let $a, u \in V$, let $x \in M^\#$, and let $y \in M$ be
homogeneous with $L(0) y = d y$ and $h_{(0)} y = \alpha y$. By the
definition of $I$, $B(I_M(y, z) x, u) = \langle x, I(J_M(z) y, z^{-1}) u
\rangle$. Invariance of $B$ and the definition of $Y_{M^\#}$ give
\begin{align*}
  B\bigl(Y(a, s) I_M(y, z) x,\, u\bigr)
  &= \bigl\langle x,\, I(J_M(z) y, z^{-1})\,
     Y(J_V(s) a, s^{-1}) u \bigr\rangle, \\
  B\bigl(I_M(y, z) Y_{M^\#}(a, s) x,\, u\bigr)
  &= \bigl\langle x,\, Y_M(J_V(s) a, s^{-1})\,
     I(J_M(z) y, z^{-1}) u \bigr\rangle,
\end{align*}
and the conjugation identity of Step~4 gives
\begin{multline*}
  B\bigl(I_M(Y_M(a, s - z) y, z) x,\, u\bigr)
  = \bigl\langle x,\, I(J_M(z) Y_M(a, s - z) y, z^{-1}) u \bigr\rangle \\
  = \bigl\langle x,\, I\bigl(Y_M(J_V(s) a, s^{-1} - z^{-1}) J_M(z) y,\,
    z^{-1}\bigr) u \bigr\rangle.
\end{multline*}
Here $J_V(s) a \in V[s, s^{-1}]$ and $J_M(z) y \in z^{-2d + \alpha} M[z]$.
For $b \in V$ and $w \in M$ the ordinary intertwining operator $I$ of type
$\binom{M}{M\, V}$ has integral powers only, and $x$ is supported on
finitely many levels. The Jacobi identity for $I$ therefore says that the
series
\begin{gather*}
  \langle x, Y_M(b, \zeta_1) I(w, \zeta_2) u \rangle, \qquad
  \langle x, I(w, \zeta_2) Y(b, \zeta_1) u \rangle, \\
  \langle x, I(Y_M(b, \zeta_1 - \zeta_2) w, \zeta_2) u \rangle
\end{gather*}
are the expansions of a single element of $\mathbb{C}[\zeta_1^{\pm 1},
\zeta_2^{\pm 1}, (\zeta_1 - \zeta_2)^{-1}]$ in the regions $|\zeta_1| >
|\zeta_2|$, $|\zeta_2| > |\zeta_1|$ and $|\zeta_2| > |\zeta_1 - \zeta_2|$.
With $\zeta_1 = s^{-1}$ and $\zeta_2 = z^{-1}$, as in Step~4, the three
pairings above are $z^{-2d + \alpha}$ times the expansions of a single
element of $\mathbb{C}[s^{\pm 1}, z^{\pm 1}, (s - z)^{-1}]$ in the regions
$|s| > |z|$, $|z| > |s|$ and $|z| > |s - z|$. Since $B$ is nondegenerate and
$u \in V$ is arbitrary, taking residues against $s^i (s - z)^j$ gives the
Jacobi identity for $I_M$.

Finally, choosing a nonzero
$h_{(0)}$-eigenvector $y \in M(0)$ of charge $\alpha$ and
$x \in M(0)^*$ with $x(y) \ne 0$, one has $L'_M(1) y = 0$ and
$T_M^t x = 0$ on all of $M$ (since
$T_M(M) \subseteq \bigoplus_{n \ge 1} M(n) \subseteq \ker x$); taking
$u = \mathbf{1}$ yields
\[
  B\bigl(I_M(y, z) x,\, \mathbf{1}\bigr)
  = e^{\pi i(h_M - \alpha/2)} z^{-2 h_M + \alpha} x(y) \ne 0,
\]
so the coefficient of $z^{-2 h_M + \alpha}$ in $I_M(y, z) x$ is
nonzero. Hence $I_M \in I\binom{V}{M\, M^\#}$ is nonzero.
\end{proof}

\subsection{Normalized pivotal braided $r$-category and rigidity}
\label{subsec:rigidity-non-selfdual}

A braided \emph{$r$-category} is a braided Grothendieck--Verdier category whose
dualizing object is the tensor unit. On such a category, giving a pivotal structure~\cite[Def.\ 6.1]{BD13} is
equivalent to giving a twist $\theta$ satisfying the balancing
equation~\cite[Prop.\ 8.1 and Rem.\ 8.4]{BD13}. The ribbon condition
$\theta_{DX}=D(\theta_X)$ for the duality functor $D$ is not required.

\begin{theorem}[Rigidity of $\mathcal{C} = \mathcal{C}_{\mathrm{gr}}(V) = \mathcal{C}^1_{\mathrm{gr}}(V)$ without $V \cong V'$]
\label{thm:rigidity-non-selfdual}
Assume~\textup{(H1)}--\textup{(H4)} of Theorem~\ref{thm:main}. Then:
\begin{enumerate}[label=\textup{(\arabic*)}, leftmargin=2.2em]
  \item $\mathcal{C} := \mathcal{C}_{\mathrm{gr}}(V) = \mathcal{C}^1_{\mathrm{gr}}(V)$
        is a finite $\mathbb{C}$-linear abelian braided
        Grothendieck--Verdier category with simple tensor unit $V$,
        dualizing object $K := V'$, exact contravariant duality
        $D(W) = W'$ \textup{(}$D^2 \cong \Id_{\mathcal{C}}$\textup{)},
        and balancing twist $\theta_W = e^{2\pi i L(0)}$.
  \item The dualizing object $K = V'$ is \emph{invertible} in
        $\mathcal{C}$, with
        $K^{-1} \cong [K, V] = (V' \boxtimes V')'$.
  \item Defining $D_0 : \mathcal{C}^{\op} \xrightarrow{\sim} \mathcal{C}$
        by $D_0(X) := K^{-1} \boxtimes X'$, the triple
        $(\mathcal{C}, D_0, \theta)$ is a locally finite
        $\mathbb{C}$-linear abelian \emph{pivotal braided $r$-category}
        with simple unit $V$ and finitely many isomorphism classes of
        simple objects. Consequently, $\mathcal{C}$ is \emph{rigid},
        with two-sided duals
        $W^* \cong {}^* W \cong D_0(W) = K^{-1} \boxtimes W'$ and
        $W^{**} \cong W$. Moreover, for every simple
        $W \in \mathcal{C}$, $W^* \cong W^\#$, the shifted dual of
        Proposition~\ref{prop:shifted-dual}(2).
\end{enumerate}
\end{theorem}

\begin{proof}
(1) By Theorem~\ref{thm:proj-covers}, $\mathcal{C}_{\mathrm{gr}}(V)$ is
a finite $\mathbb{C}$-linear abelian category with simple objects
$M_0 = V, M_1, \dots, M_r$ (each ordinary). We show that every object of
$\mathcal{C}_{\mathrm{gr}}(V)$ is $C_1$-cofinite. Every simple $M_i$ is
$C_1$-cofinite by~\textup{(H4)}. For any short exact sequence $0 \to U \to
W \to Q \to 0$ in $\mathcal{C}_{\mathrm{gr}}(V)$, $C_1(U) \subseteq U \cap
C_1(W)$ and $C_1(W)$ surjects onto $C_1(Q)$, giving a right-exact sequence
$U / C_1(U) \to W / C_1(W) \to Q / C_1(Q) \to 0$. Every object of
$\mathcal{C}_{\mathrm{gr}}(V)$ has finite length by
Proposition~\ref{prop:higher-zhu-finite}(3), so induction on length proves
the claim.
Hence $\mathcal{C} = \mathcal{C}_{\mathrm{gr}}(V) = \mathcal{C}^1_{\mathrm{gr}}(V)$
is a finite $\mathbb{C}$-linear abelian category containing the simple
object $V$ and closed under contragredient modules $D(W) = W'$ with
canonical bidual isomorphism $W \xrightarrow{\sim} W''$~\ref{inp:Z3}.
By~\cite[Thm.\ 1.2]{Hua25}, $\mathcal{C} = \mathcal{C}^1_{\mathrm{gr}}(V)$ carries a
Huang--Lepowsky--Zhang (HLZ) vertex tensor category structure and in
particular a braided
monoidal structure $(\boxtimes, V, c)$ with twist
$\theta_W = e^{2\pi i L(0)}$ satisfying $\theta_V = \Id_V$ and the
balancing equation
$\theta_{X \boxtimes Y} = c_{Y, X} \circ c_{X, Y} \circ
(\theta_X \boxtimes \theta_Y)$~\cite[Prop.\ 2.10]{ALSW25}. Huang's theorem applies to every VOA $V$. It requires neither
self-contragredience of $V$ nor reality of the conformal weights.

Every $W \in \mathcal{C}$ is a grading-restricted generalized
$V$-module. Thus each $W_{[h]}$ is finite-dimensional and, for fixed
$h \in \mathbb{C}$, $W_{[h+k]} = 0$ for all sufficiently negative
integers $k$. Hence $W$ is strongly graded in the sense
of~\cite{HLZ1, HLZ2}.
Applying~\cite[Prop.\ 3.46]{HLZ2} (cf.~\cite[Thms.\ 2.9, 2.12]{ALSW25}),
the universal property of $\boxtimes$, $V'' \cong V$, and the right
unit isomorphism $X \boxtimes V \cong X$ yields natural isomorphisms
\begin{align*}
  \Hom_{\mathcal{C}}(X \boxtimes Y, V')
  &\cong I\binom{V'}{X\, Y}
   \cong I\binom{Y'}{X\, V''}
   \cong I\binom{Y'}{X\, V} \\
  &\cong \Hom_{\mathcal{C}}(X \boxtimes V, Y')
   \cong \Hom_{\mathcal{C}}(X, Y'),
\end{align*}
so $\mathcal{C}$ is a braided Grothendieck--Verdier category with
dualizing object $K = V'$ and exact contravariant duality $D(W) = W'$;
see~\cite[Thm.\ 2.12]{ALSW25}.

(2) Since $V$ is simple, $K = V' \in \mathcal{C}$ is an irreducible
ordinary $V$-module. Proposition~\ref{prop:shifted-dual}(2) applied to
$M = K$ produces an irreducible ordinary $V$-module
$B := K^\# \in \mathcal{C}$ and a nonzero intertwining operator
$I_K \in I\binom{V}{K\, B}$, hence a nonzero morphism
$f : K \boxtimes B \to V$ in $\mathcal{C}$ by the universal property of
$K \boxtimes B$. Lemma~\ref{lem:invertible-K} therefore implies that
$K = V'$ is invertible in $\mathcal{C}$, with inverse
$K^{-1} \cong [K, V] = (V' \boxtimes V')'$.

(3) Because $K$ is invertible with inverse $K^{-1}$, the functor
$K \boxtimes - : \mathcal{C} \to \mathcal{C}$ is an equivalence with
quasi-inverse $K^{-1} \boxtimes -$, giving natural isomorphisms
\[
  \Hom_{\mathcal{C}}(K \boxtimes X, Z)
  \cong \Hom_{\mathcal{C}}\bigl(K \boxtimes X,\,
        K \boxtimes (K^{-1} \boxtimes Z)\bigr)
  \cong \Hom_{\mathcal{C}}(X,\, K^{-1} \boxtimes Z)
\]
for all $X, Z \in \mathcal{C}$. As the composition of an exact
equivalence and an exact anti-equivalence, the functor
$D_0(Y) = K^{-1} \boxtimes D(Y) = K^{-1} \boxtimes Y'$ is an exact
anti-equivalence $\mathcal{C}^{\op} \xrightarrow{\sim} \mathcal{C}$. For all $X,
Y \in \mathcal{C}$ (cf.~\cite[Prop.\ 2.3]{BD13}, \cite[Lem.\ 5.2]{WY26}),
\begin{align*}
  \Hom_{\mathcal{C}}(X \boxtimes Y, V)
  &\cong \Hom_{\mathcal{C}}\bigl(K \boxtimes (X \boxtimes Y),\,
         K \boxtimes V\bigr) \\
  &\cong \Hom_{\mathcal{C}}\bigl((K \boxtimes X) \boxtimes Y,\, K\bigr) \\
  &\cong \Hom_{\mathcal{C}}\bigl(K \boxtimes X,\, D(Y)\bigr) \\
  &\cong \Hom_{\mathcal{C}}\bigl(X,\, K^{-1} \boxtimes D(Y)\bigr)
   = \Hom_{\mathcal{C}}\bigl(X,\, D_0(Y)\bigr).
\end{align*}
Thus $V = \mathbf{1}$ is a dualizing object of $\mathcal{C}$ with
duality functor $D_0$, making $(\mathcal{C}, D_0)$ a braided
$r$-category.

Since $\theta_W = e^{2\pi i L(0)}$ is a twist on $\mathcal{C}$
satisfying the balancing equation and $\theta_V = \Id_V$,
the bijection of~\cite[Prop.\ 8.1 and Rem.\ 8.4]{BD13}
(cf.~\cite[\S2, p.~8]{McR26}) associates to $\theta$ a
\emph{pivotal structure}
$\varpi : \Id_{\mathcal{C}} \xrightarrow{\sim} D_0^2$ on the braided
$r$-category $(\mathcal{C}, D_0)$---without requiring the ribbon
condition $\theta_{D_0 X} = D_0(\theta_X)$. Because $\mathcal{C}$ is a
finite (hence locally finite) $\mathbb{C}$-linear abelian pivotal
braided $r$-category with simple unit $V$ and finitely many simple
objects, \cite[Thm.\ 3.7]{McR26} implies that $\mathcal{C}$ is
\emph{rigid}, with left duals $W^* \cong D_0(W) = K^{-1} \boxtimes W'$;
no ribbon structure is needed (see~\cite[proof of Thm.\ 2.1,
p.~10]{McR26}).
Because $\mathcal{C}$ is braided and pivotal, every left dual $W^*$ is
also a right dual ${}^* W$ and $W^{**} \cong W$, so $\mathcal{C}$ is a
finite rigid braided tensor category in the sense of~\cite{EGNO15}.

Once left duals exist, the braiding alone gives a right dual
structure on $W^*$ and an isomorphism $W^{**} \cong W$ for each $W$. If $\mathrm{ev} :
W^* \boxtimes W \to V$ and $\mathrm{coev} : V \to W \boxtimes W^*$ exhibit
$W^*$ as a left dual, then $\mathrm{ev} \circ c_{W, W^*} : W \boxtimes W^*
\to V$ and $c_{W^*, W}^{-1} \circ \mathrm{coev} : V \to W^* \boxtimes W$
exhibit $W^*$ as a right dual: by naturality and the hexagon axioms,
\begin{align*}
  &\bigl((\mathrm{ev} \circ c_{W, W^*}) \boxtimes \Id_W\bigr) \circ
   \bigl(\Id_W \boxtimes (c_{W^*, W}^{-1} \circ \mathrm{coev})\bigr) \\
  &\quad = (\mathrm{ev} \boxtimes \Id_W) \circ c_{W^* \boxtimes W, W}^{-1}
     \circ (\mathrm{coev} \boxtimes \Id_W) \\
  &\quad = (\Id_W \boxtimes \mathrm{ev}) \circ (\mathrm{coev} \boxtimes \Id_W)
   = \Id_W,
\end{align*}
and the other zigzag identity follows in the same way. So $W$ is a left
dual of $W^*$, and $W^{**} \cong W$ by uniqueness of duals.

The ribbon condition does hold for the duality $D(W) = W'$: $L(0)$ acts on
$W'$ by the transpose of its action on $W$, so $\theta_{W'} =
D(\theta_W)$. It can be lost in passing to $D_0$. The balancing equation
gives, for $X \in \mathcal{C}$,
\[
  \theta_{D_0 X}
  = c_{X', K^{-1}} \circ c_{K^{-1}, X'} \circ
    \bigl(\theta_{K^{-1}} \boxtimes D(\theta_X)\bigr),
\]
while $D_0(\theta_X) = \Id_{K^{-1}} \boxtimes D(\theta_X)$. So
$\theta_{D_0 X} = D_0(\theta_X)$ if and only if $c_{X', K^{-1}} \circ
c_{K^{-1}, X'} \circ (\theta_{K^{-1}} \boxtimes \Id_{X'}) = \Id$. In
Example~\ref{ex:shifted-lattice}, with $X = M_1$, one has $\theta_{K^{-1}}
= \Id$ and the double braiding of $K^{-1}$ with $X'$ is $-\Id$.

Finally, for any simple $W \in \mathcal{C}$,
Proposition~\ref{prop:shifted-dual}(2) produces a nonzero intertwining
operator $I_W \in I\binom{V}{W\, W^\#}$, hence a nonzero morphism
$W \boxtimes W^\# \to V$ in $\mathcal{C}$. By rigidity adjunction and
the braiding $c_{W^\#, W}$,
\[
  \Hom_{\mathcal{C}}(W^\#, W^*)
  \cong \Hom_{\mathcal{C}}(W^\# \boxtimes W, V)
  \cong \Hom_{\mathcal{C}}(W \boxtimes W^\#, V) \ne 0.
\]
Since both $W^\#$ and $W^*$ are simple, $W^* \cong W^\#$.
\end{proof}
 \section[Simple-Object Transparency and Extension]{Simple-Object Transparency and Simple-Current Extension}
\label{sec:transparency}

Throughout Sections~\ref{sec:transparency} and~\ref{sec:analytic}, let
$V = \bigoplus_{n \ge 0} V_n$ be a complex VOA satisfying
hypotheses~\textup{(H1)}--\textup{(H4)} of Theorem~\ref{thm:main}. By Theorem~\ref{thm:rigidity-non-selfdual}, $\mathcal
C:=\mathcal{C}_{\mathrm{gr}}(V)=\mathcal{C}^1_{\mathrm{gr}}(V)$ is a
finite rigid braided tensor category over $\mathbb C$ with simple unit
$V$. For each object $W$ we have $W^*\cong {}^*W$ and $W^{**}\cong W$.
The balancing twist $\theta_W=e^{2\pi i L(0)}$ need not be ribbon when
$V\not\cong V'$. We write $R^2_{X, Y} := c_{Y, X} \circ c_{X, Y}$ for the
double braiding.

\subsection{Simple-object transparency of
  \texorpdfstring{$J = \soc(\mathcal{P}_V)$}{J = soc(P\_V)}}
\label{subsec:transparency}

By~\cite[Prop.\ 4.2.12, Prop.\ 6.1.3, Rem.\ 6.1.5, and
\S6.4 (Lem.\ 6.4.1, Def.\ 6.4.4)]{EGNO15} (none of which assumes a ribbon
structure), in the finite rigid braided tensor category $\mathcal{C}$
every projective object is injective, every indecomposable projective
has simple socle, and the socle
$J := \soc(\mathcal{P}_V)$ of the projective cover $\mathcal{P}_V$ of $V$,
the dual of the distinguished invertible
object of~\cite[Def.\ 6.4.4]{EGNO15}, is an \emph{invertible} simple
object of finite order.

\begin{proposition}[Simple-object transparency of $J$ without ribbon duality]
\label{prop:transparency}
For a simple object $X$ of
$\mathcal{C} = \mathcal{C}_{\mathrm{gr}}(V) = \mathcal{C}^1_{\mathrm{gr}}(V)$, let
$\mathcal{P}_X$ be its projective cover. Then:
\begin{enumerate}[label=\textup{(\arabic*)}, leftmargin=2.2em]
  \item For every simple $X \in \mathcal{C}$,
        $\soc(\mathcal{P}_X) \cong J \boxtimes X$.
  \item For every simple $X \in \mathcal{C}$ and every
        $k \in \mathbb{Z}_{\ge 0}$,
        $h_{J^{\boxtimes k} \boxtimes X} - h_X \in \mathbb{Z}$. In
        particular, $h_{J^{\boxtimes k}} \in \mathbb{Z}$ and
        $\theta_{J^{\boxtimes k}} = \Id_{J^{\boxtimes k}}$ for all
        $k \ge 0$.
  \item For every simple $X \in \mathcal{C}$ and every
        $k \in \mathbb{Z}_{\ge 0}$, the double braiding satisfies
        \[
          R^2_{J^{\boxtimes k}, X}
          = c_{X, J^{\boxtimes k}} \circ c_{J^{\boxtimes k}, X}
          = \Id_{J^{\boxtimes k} \boxtimes X}.
        \]
\end{enumerate}
\end{proposition}

\begin{proof}
(1) Because $\mathcal{P}_X$ is projective and $X^*$ is rigid,
$\mathcal{P}_X \boxtimes X^*$ is projective~\cite[Prop.\ 4.2.12]{EGNO15}.
Since $X^* \cong {}^* X$ (Theorem~\ref{thm:rigidity-non-selfdual}(3)),
rigidity adjunction gives
$\dim_{\mathbb{C}} \Hom_{\mathcal{C}}(\mathcal{P}_X \boxtimes X^*, V)
= \dim_{\mathbb{C}} \Hom_{\mathcal{C}}(\mathcal{P}_X, X) = 1$, so the
projective cover $\mathcal{P}_V$ of $V$ is a direct summand of
$\mathcal{P}_X \boxtimes X^*$. Using the left-dual adjunction again,
\[
  \Hom_{\mathcal{C}}(J \boxtimes X, \mathcal{P}_X)
  \cong \Hom_{\mathcal{C}}(J, \mathcal{P}_X \boxtimes X^*)
  \supseteq \Hom_{\mathcal{C}}(J, \mathcal{P}_V)
  \cong \mathbb{C} \ne 0.
\]
Since $J$ is invertible, $J \boxtimes X$ is simple. A nonzero map
$J \boxtimes X \to \mathcal{P}_X$ therefore embeds $J \boxtimes X$
in the simple socle of $\mathcal{P}_X$, giving
$\soc(\mathcal{P}_X) \cong J \boxtimes X$.

(2) Since $\mathcal{P}_X$ is indecomposable in
$\mathcal{C}_{\mathrm{gr}}(V)$, all its composition factors lie in the
same $\mathbb{Z}$-coset of conformal weights. Both
$X = \topop(\mathcal{P}_X)$ and $J \boxtimes X = \soc(\mathcal{P}_X)$
occur in $\mathcal{P}_X$ by~(1), forcing
$h_{J \boxtimes X} - h_X \in \mathbb{Z}$. Because $J$ is invertible,
$J^{\boxtimes k} \boxtimes X$ is simple for every $k \ge 0$, so
induction on $k$ gives
$h_{J^{\boxtimes k} \boxtimes X} - h_X \in \mathbb{Z}$. Setting
$X = V$ ($h_V = 0$) yields $h_{J^{\boxtimes k}} \in \mathbb{Z}$, whence
$\theta_{J^{\boxtimes k}} = e^{2\pi i h_{J^{\boxtimes k}}}
\Id_{J^{\boxtimes k}} = \Id_{J^{\boxtimes k}}$.

(3) For any simple $X \in \mathcal{C}$ and $k \ge 0$,
$J^{\boxtimes k} \boxtimes X$ is simple with
$h_{J^{\boxtimes k} \boxtimes X} \equiv h_X \pmod{\mathbb{Z}}$, so
$\theta_{J^{\boxtimes k} \boxtimes X} = e^{2\pi i h_X}
\Id_{J^{\boxtimes k} \boxtimes X} = \theta_{J^{\boxtimes k}} \boxtimes
\theta_X$. Substituting into the balancing equation
$\theta_{J^{\boxtimes k} \boxtimes X} = R^2_{J^{\boxtimes k}, X} \circ
(\theta_{J^{\boxtimes k}} \boxtimes \theta_X)$ and canceling the
invertible scalar operator $e^{2\pi i h_X} \Id$ yields
$R^2_{J^{\boxtimes k}, X} = \Id_{J^{\boxtimes k} \boxtimes X}$.
\end{proof}

\begin{remark}
Proposition~\ref{prop:transparency} uses neither the ribbon condition
$\theta_{W^*}=(\theta_W)^*$ nor~\cite[Lem.\ 5.15]{McR21}.
In fact, the distinguished invertible object and hence its dual $J$
are transparent on all objects in any finite braided tensor
category~\cite[Cor.\ 8.10.8]{EGNO15}. The direct argument above also
gives the integrality in~(2). For what follows, it suffices to know
that $J$ has trivial twist and trivial double braiding with every
simple object.
\end{remark}

\subsection{Simple-current VO(S)A extension and shifted degree
  \texorpdfstring{$\delta$}{delta}}
\label{subsec:vosa-extension}

Is every invertible object with trivial twist and trivial double
braiding with every simple object isomorphic to $V$?
Proposition~\ref{prop:trivial-twist-centre} gives an affirmative answer.
To prepare for its proof, we construct the simple-current extension
associated to a putative counterexample.

In this subsection and in Section~\ref{sec:analytic}, suppose that
$\mathcal{L}\not\cong V$ is an invertible object of $\mathcal C$ with
$\theta_{\mathcal{L}}=\Id_{\mathcal{L}}$ and
$R^2_{\mathcal{L},X}=\Id_{\mathcal{L}\boxtimes X}$ for every simple
object $X$. Tensoring with $\mathcal{L}$ permutes the finitely many
isomorphism classes of simple objects of $\mathcal C$. The orbit
of $V$ is therefore finite, so $\mathcal{L}$ has finite order
$m\ge 2$.

For every simple $X$, the balancing equation gives
$\theta_{\mathcal{L}\boxtimes X}=\Id_{\mathcal{L}}\boxtimes\theta_X$.
Since $\mathcal{L}\boxtimes X$ is again simple, we may iterate this
identity. Taking $X=V$ gives $\theta_{\mathcal{L}^{\boxtimes k}}=\Id$
for every $k\ge 0$. Since $\theta_X=e^{2\pi i h_X}\Id_X$, another
application of the balancing equation gives
\begin{equation}\label{eq:power-transparency}
  h_{\mathcal{L}^{\boxtimes k}\boxtimes X}-h_X\in\mathbb Z,
  \qquad
  R^2_{\mathcal{L}^{\boxtimes k},X}
  =\Id_{\mathcal{L}^{\boxtimes k}\boxtimes X}.
\end{equation}
In particular, the powers of $\mathcal{L}$ have integral conformal
weights. Since $\mathcal{L}\boxtimes\mathcal{L}$ is simple and
$c_{\mathcal{L},\mathcal{L}}^2=\Id$, we have
$c_{\mathcal{L},\mathcal{L}}=\varepsilon\Id_{\mathcal{L}\boxtimes\mathcal{L}}$
with $\varepsilon\in\{+1,-1\}$.

\begin{proposition}[Simple-current VO(S)A extension and shifted degree]
\label{prop:vosa-extension}
Assume~\textup{(H1)}--\textup{(H4)} and let $\mathcal{L}$, $m$ and
$\varepsilon$ be as above.
\begin{enumerate}[label=\textup{(\arabic*)}, leftmargin=2.2em]
  \item $A := \bigoplus_{k=0}^{m-1} \mathcal{L}^{\boxtimes k}$ admits the
        structure of a simple lower-truncated $\mathbb{Z}$-graded
        VO(S)A extending $V$ \textup{(}an ordinary VOA if
        $\varepsilon = +1$; a $\mathbb{Z}$-graded VOSA of parity
        $|\mathcal{L}^{\boxtimes k}| = k \bmod 2$ with $m$ even if
        $\varepsilon = -1$\textup{)}, with $G = \mathbb{Z}/m\mathbb{Z}$
        acting by automorphisms \textup{(}a fixed generator acts on
        $\mathcal{L}^{\boxtimes k}$ as $e^{2\pi i k / m}$\textup{)} such that
        $V = A^G$. Moreover, for every
        simple $X \in \mathcal{C}$, the induced object
        $\widetilde{X} := A \boxtimes X =
        \bigoplus_{k=0}^{m-1} (\mathcal{L}^{\boxtimes k} \boxtimes X)$ is an
        untwisted ordinary $A$-module with $G$-action in which the same
        generator acts on $\mathcal{L}^{\boxtimes k} \boxtimes X$ as
        $e^{2\pi i k / m}$.
  \item For each $1 \le k \le m - 1$, fix a finite homogeneous basis
        $B_k \subset \mathcal{L}^{\boxtimes k}$ of a graded complement $N_k$ of
        $C_1(\mathcal{L}^{\boxtimes k})$ in $\mathcal{L}^{\boxtimes k}$ \textup{(}finite by
        \textup{(H4)}\textup{)}, and set
        $S_A := S_V \cup \bigcup_{k=1}^{m-1} B_k$, where
        $S_V \subset V_+$ is a finite homogeneous strong generating set
        of $V$. Then every
        homogeneous $y \in \mathcal{L}^{\boxtimes k}$ \textup{(}$1 \le k \le m -
        1$\textup{)} is a linear combination of vectors
        $g^1_{(-n_1)} \cdots g^\ell_{(-n_\ell)} e$, called \emph{strong
        words}, with $\ell \ge 0$,
        $g^t \in S_V \subset V_+$, $n_t \ge 1$, and $e \in B_k$
        \textup{(}and similarly with $e = \mathbf{1}$ for $y \in
        V$\textup{)}.
  \item Set
        \[
          C_0 := 1 + \max\bigl(0,\;
          \max_{1 \le k \le m - 1}(-h_{\mathcal{L}^{\boxtimes k}})\bigr)
          \in \mathbb{Z}_{\ge 1},
        \]
        and define the \emph{shifted degree} of a
        $\mathbb{Z} \times (\mathbb{Z}/m\mathbb{Z})$-homogeneous element
        $a \in A$ by
        \[
          \delta(a) := \begin{cases}
            \wt(a), & a \in V = \mathcal{L}^{\boxtimes 0}, \\
            \wt(a) + C_0, & a \in \mathcal{L}^{\boxtimes k}\ (1 \le k \le m - 1).
          \end{cases}
        \]
        Then:
        \begin{enumerate}[label=\textup{(\alph*)}, leftmargin=2.0em]
          \item $\delta(\mathbf{1}) = 0$ and
                $\delta(g) \in \mathbb{Z}_{\ge 1}$ for all $g \in S_A$;
          \item for all homogeneous $a, b \in A$ and all $j \ge 0$,
                whenever $a_{(j)} b \ne 0$ one has
                $\delta(a_{(j)} b) \le \delta(a) + \delta(b) - j - 1
                < \delta(a) + \delta(b)$;
          \item for every strong word
                $y = g^1_{(-n_1)} \cdots g^\ell_{(-n_\ell)} e$ as
                in~\textup{(2)} \textup{(}with
                $e \in \{\mathbf{1}\} \cup \bigcup_{k=1}^{m-1}
                B_k$\textup{)},
                $\sum_{t=1}^\ell \delta(g^t) + \delta(e) \le \delta(y)$.
        \end{enumerate}
\end{enumerate}
\end{proposition}

\begin{proof}
(1) Let $\langle \mathcal{L} \rangle \subset \mathcal{C}$ be the full additive
subcategory generated by the pairwise non-isomorphic simple objects
$\mathcal{L}^{\boxtimes k}$ ($0 \le k \le m - 1$). Because these are closed under
$\boxtimes$ and rigid duals, $\langle \mathcal{L} \rangle$ is a semisimple
pointed braided fusion category with group $\mathbb{Z}/m\mathbb{Z}$.
By~\eqref{eq:power-transparency},
$\langle \mathcal{L} \rangle$ is symmetric with quadratic form
$q(k) := c_{\mathcal{L}^{\boxtimes k}, \mathcal{L}^{\boxtimes k}} = \varepsilon^{k^2} =
\varepsilon^k$ (in particular, if $\varepsilon = -1$, then
$1 = q(m) = (-1)^m$ forces $m$ to be even). By~\cite[Thm.\ 8.4.9, Exercise
8.4.11(ii), Thm.\ 8.4.12]{EGNO15}, $\langle \mathcal{L} \rangle$ is braided
monoidally equivalent to the skeletal category
$\VecCat_{\mathbb{Z}/m\mathbb{Z}}^{1, c}$ with trivial associator and
symmetric bicharacter $c(k, l) = \varepsilon^{kl}$. In the auxiliary
supercategory $\mathcal{S}(\VecCat_{\mathbb{Z}/m\mathbb{Z}}^{1, c})$, we
give the group algebra
$\mathbb{C}[\mathbb{Z}/m\mathbb{Z}] = \bigoplus_{k=0}^{m-1} \mathbb{C}
e_k$ the parity $|e_k| = 0$ if $\varepsilon = +1$, and
$|e_k| = k \bmod 2$ if $\varepsilon = -1$. Then $c(k, l) =
\varepsilon^{kl}$ equals the Koszul sign $(-1)^{|e_k||e_l|}$, so the two
signs cancel and the group algebra is a commutative associative algebra
with even structure morphisms. Here, for a braided tensor category
$\mathcal{D}$, the \emph{auxiliary supercategory}
$\mathcal{S}\mathcal{D} = \mathcal{S}(\mathcal{D})$ of~\cite{CKM17} has as
objects pairs of an even and an odd object of $\mathcal{D}$, and its
braiding includes the Koszul sign $(-1)^{|X||Y|}$.

Transporting this algebra along
$\VecCat_{\mathbb{Z}/m\mathbb{Z}}^{1, c} \xrightarrow{\sim}
\langle \mathcal{L} \rangle \hookrightarrow \mathcal{C}$ equips
$A = \bigoplus_{k=0}^{m-1} \mathcal{L}^{\boxtimes k}$ with a commutative
associative algebra structure in $\mathcal{S}\mathcal{C}$ with even
structure morphisms, injective unit $V \hookrightarrow A^{\bar{0}}$,
multiplication restricting to isomorphisms
$\mathcal{L}^{\boxtimes k} \boxtimes \mathcal{L}^{\boxtimes l} \xrightarrow{\sim}
\mathcal{L}^{\boxtimes(k + l \bmod m)}$, and trivial twist $\theta_A = \Id_A$.
Commutative associative algebras in $\mathcal{S}\mathcal{C}$ with even
structure morphisms, injective unit $V \hookrightarrow A^{\bar 0}$ and trivial
twist are the same as $\mathbb{Z}$-graded VO(S)A extensions $V \subseteq
A^{\bar 0}$ in $\mathcal{C}$~\cite[Thms.\ 1.2 and 3.42, \S1.4 Case~1, \S3.1
Case~2]{CKM17}. In Section~3 of~\cite{CKM17}, Creutzig, Kanade and McRae assume real
conformal weights to apply the tensor category theory of Huang, Lepowsky
and Zhang~\cite[Rem.\ 3.10]{CKM17}. Here Huang's theorem~\cite[Thm.\
1.2]{Hua25} supplies that theory without the real-weight hypothesis. Hence $A$ is a lower-truncated
$\mathbb{Z}$-graded VO(S)A extending $V$ with $G = \mathbb{Z}/m\mathbb{Z}$
acting as stated and $V = A^G$.

To see that $A$ is simple, let $I \subseteq A$ be a nonzero $A$-ideal.
As a $V$-submodule of the semisimple $V$-module $A$, $I$ contains some
summand $\mathcal{L}^{\boxtimes k}$; multiplying by $\mathcal{L}^{\boxtimes(m - k)}$ yields
$V \subseteq I$, hence $\mathbf{1} \in I$ and $I = A$. For any simple
$X \in \mathcal{C}$ placed in even parity $(X, 0) \in
\mathcal{S}\mathcal{C}$, the Koszul sign with $A$ is $+1$, so
\eqref{eq:power-transparency} gives, for the double braiding
$M^{\mathcal{S}\mathcal{C}}_{A, (X, 0)}$ of $A$ with $(X, 0)$ in
$\mathcal{S}\mathcal{C}$,
$M^{\mathcal{S}\mathcal{C}}_{A, (X, 0)} =
\bigoplus_{k=0}^{m-1} R^2_{\mathcal{L}^{\boxtimes k}, X} = \Id_{A \boxtimes X}$.
Since this double braiding is trivial, the induction
criterion~\cite[Prop.\ 2.65 and Thm.\ 3.65]{CKM17} gives an ordinary
untwisted $A$-module $\widetilde X=A\boxtimes X$.

(2) Fix $1 \le k \le m - 1$ and let $\mathcal{S}_k$ be the linear span
of all $g^1_{(-n_1)} \cdots g^\ell_{(-n_\ell)} e$ ($g^t \in S_V$,
$n_t \ge 1$, $e \in B_k$). Outer induction on
$\wt(y) \in h_{\mathcal{L}^{\boxtimes k}} + \mathbb{Z}_{\ge 0}$ shows that every
homogeneous $y \in \mathcal{L}^{\boxtimes k}$ lies in $\mathcal{S}_k$. Decompose
$y = y_0 + \sum v_{(-1)} u$ with $y_0 \in N_k \subseteq \mathcal{S}_k$,
$v \in V_+$ homogeneous ($\wt(v) \ge 1$), and $u \in \mathcal{L}^{\boxtimes k}$
homogeneous with $\wt(u) = \wt(y) - \wt(v) < \wt(y)$. It suffices to
prove by inner induction on $\wt(v) \ge 1$ that
$v_{(-s)} u \in \mathcal{S}_k$ for all $s \ge 1$, homogeneous
$v \in V_+$, and homogeneous $u \in \mathcal{L}^{\boxtimes k}$ with
$\wt(v_{(-s)} u) = \wt(y)$. By strong generation and linearity, we may take $v = g_{(-n)} b$
with $g \in S_V$, $n \ge 1$, and $b \in V$ homogeneous of weight
$\wt(b) < \wt(v)$. If $b = \mathbf{1}$ and $n = 1$, then $v = g$.
Since $\wt(u) < \wt(y)$, the outer induction gives
$g_{(-s)} u \in \mathcal{S}_k$. Otherwise, Borcherds' iterate formula gives
\begin{align*}
  (g_{(-n)} b)_{(-s)} u
  &= \sum_{j \ge 0} (-1)^j \binom{-n}{j}
     g_{(-n-j)}\bigl(b_{(-s+j)} u\bigr) \\
  &\quad - \sum_{j \ge 0} (-1)^{j-n} \binom{-n}{j}
     b_{(-s-n-j)}\bigl(g_{(j)} u\bigr).
\end{align*}
In the first sum, $-n - j \le -1$ and
$\wt(b_{(-s+j)} u) = \wt(y) - \wt(g) - n - j + 1 < \wt(y)$, so outer
induction gives $g_{(-n-j)}(b_{(-s+j)} u) \in \mathcal{S}_k$. In the
second sum, $-s - n - j \le -2 \le -1$; if $b = \mathbf{1}$ then
$\mathbf{1}_{(-s-n-j)} = 0$, while if $\wt(b) > 0$ then
$\wt(b) < \wt(v)$, so inner induction gives
$b_{(-s-n-j)}(g_{(j)} u) \in \mathcal{S}_k$.

(3) For~(a), $g \in S_V \subset V_+$ has $\delta(g) = \wt(g) \ge 1$,
and $e \in B_k \subset \mathcal{L}^{\boxtimes k}$ ($k \ne 0$) has
$\delta(e) = \wt(e) + C_0 \ge h_{\mathcal{L}^{\boxtimes k}} + 1 -
h_{\mathcal{L}^{\boxtimes k}} = 1$. For~(b), let $\chi(0) := 0$ and
$\chi(k) := C_0$ for $k \not\equiv 0 \pmod{m}$. Since $C_0 \ge 1 > 0$,
$\chi$ is subadditive: $\chi(k + l) \le \chi(k) + \chi(l)$ for all
$k, l \in \mathbb{Z}/m\mathbb{Z}$. For homogeneous
$a \in \mathcal{L}^{\boxtimes k}$, $b \in \mathcal{L}^{\boxtimes l}$, and $j \ge 0$ with
$a_{(j)} b \ne 0$, one has $a_{(j)} b \in \mathcal{L}^{\boxtimes(k + l)}$ and
\begin{align*}
  \delta(a_{(j)} b)
  &= \wt(a) + \wt(b) - j - 1 + \chi(k + l) \\
  &\le \bigl(\wt(a) + \chi(k)\bigr) + \bigl(\wt(b) + \chi(l)\bigr)
     - j - 1
   = \delta(a) + \delta(b) - j - 1.
\end{align*}
For~(c), any strong word $y = g^1_{(-n_1)} \cdots g^\ell_{(-n_\ell)} e$
with $g^t \in S_V$ and $n_t \ge 1$ satisfies
$\wt(y) = \wt(e) + \sum_{t=1}^\ell (\wt(g^t) + n_t - 1) \ge \wt(e) +
\sum_{t=1}^\ell \wt(g^t)$; adding $\chi(k)$ to both sides yields
$\delta(y) \ge \delta(e) + \sum_{t=1}^\ell \delta(g^t)$.
\end{proof}
 \section{\texorpdfstring{$\delta$}{delta}-Filtered Operator Norms and Maximum
  Modulus Continuation}
\label{sec:analytic}

Retain the hypotheses and notation of
Proposition~\ref{prop:vosa-extension}. For each simple object $X$
of $\mathcal C$ we prove meromorphic continuation and a convergent
Laurent expansion for the two-point traces of $\mathcal{L}$ and its
rigid inverse $\mathcal{L}^*=\mathcal{L}^{\boxtimes(m-1)}$ on $X$.
We allow negative conformal weights on $A$ and assume neither
$C_2$-cofiniteness nor self-contragredience.

Fix a simple $X \in \mathcal{C}$, and write
$\widetilde{X} = A \boxtimes X = \bigoplus_{k=0}^{m-1} X_k$ with
$X_k := \mathcal{L}^{\boxtimes k} \boxtimes X$. By
\eqref{eq:power-transparency}, all $h_{X_k}$ lie in the same
$\mathbb{Z}$-coset. Set
\[
  h_{\min} := \min_{0 \le k < m} h_{X_k},
  \qquad
  D := \max_{0 \le k < m} (h_{X_k} - h_{\min}) \in \mathbb{Z}_{\ge 0}
\]
where we compare the finitely many $h_{X_k}$ by their real parts.
For $d \ge 0$, write
$\widetilde{X}(d) := \widetilde{X}_{[h_{\min} + d]}$ for \emph{level}
$d$ of $\widetilde{X}$. The space
$W_{\le D} := \bigoplus_{d=0}^D \widetilde{X}(d)$ is finite-dimensional,
is $G$-invariant and contains every $X_k(0)$.
For $n\in\mathbb Z$, put $X_k(n):=(X_k)_{[h_{X_k}+n]}$ and
$X(n):=X_0(n)$. We have $X_k(n)=0$ for $n<0$. The levels of $X_k$ start
at $h_{X_k}$, while those of $\widetilde X$ start at $h_{\min}$. Thus
for $n\ge 0$ we have $X_k(n)\subseteq\widetilde X(n+h_{X_k}-h_{\min})$,
where $0\le h_{X_k}-h_{\min}\le D$.

\subsection{\texorpdfstring{$\delta$}{delta}-filtered operator-norm bounds}
\label{subsec:delta-norms}

\begin{lemma}[$\delta$-filtered norm bounds on $\widetilde{X}$; cf.~{\cite[Lem.\ C.1]{Liu26}}]
\label{lem:delta-norms}
Fix a finite set $\mathcal{F} \subset A$ of
$\mathbb{Z} \times (\mathbb{Z}/m\mathbb{Z})$-homogeneous elements.
There exists a constant $C > 0$, depending only on
$(V, A, \widetilde{X}, \mathcal{F})$, such that:
\begin{enumerate}[label=\textup{(\arabic*)}, leftmargin=2.2em]
  \item For every $n \ge 0$,
        $\dim_{\mathbb{C}} X(n) \le \exp\bigl(C\sqrt{n + 1}\bigr)$.
  \item For every $M \ge 1$, there exist $G$-invariant norms
        $\|\cdot\|_d$ on $\widetilde{X}(d)$ \textup{(}$0 \le d \le
        M$\textup{)} such that for any $a^1, a^2 \in \mathcal{F}$, any
        $0 \le d \le M$, any $u \in \widetilde{X}(d)$, and any
        $q_1, q_2 \in \mathbb{Z}$ with
        $0 \le d + \deg(a^2_{(q_2)}) \le M$ and
        $0 \le d + \deg(a^2_{(q_2)}) + \deg(a^1_{(q_1)}) \le M$,
        \[
          \bigl\|a^1_{(q_1)} a^2_{(q_2)} u\bigr\|
          \le (2 + M)^C \|u\|,
        \]
        where $\|\cdot\|$ is the norm $\|\cdot\|_{d'}$ for vectors of
        level $d'$.
\end{enumerate}
\end{lemma}

\begin{proof}
(1) Fix a total order on the modes of $S_V$ in which every
positive-degree mode precedes every nonpositive-degree mode. By
Lemma~\ref{lem:pbw-spanning}, $X(n)$ is spanned by products
$g^1_{(q_1)} \cdots g^k_{(q_k)} u_0$ ($g^t \in S_V$, $u_0 \in X(0)$,
$\deg(g^t_{(q_t)}) \ge 1$, $\sum \deg = n$). For $g, g' \in S_V$, each
commutator term $(g_{(j)} g')_{(q + s - j)}$ ($j \ge 0$) has
$\wt(g_{(j)} g') < \wt(g) + \wt(g')$; expanding $g_{(j)} g'$ into
strong words of $V$ and applying normal ordering writes the commutator
as a linear combination of products of modes of $S_V$ with strictly
smaller total generator weight (the sum of the weights of the
generators). We induct on the total generator weight and the number of
inversions, moving the nonpositive-degree modes to the right, where
they map $X(0)$ into itself. This shows that $X(n)$ is
spanned by \emph{ordered} products of positive-degree
modes of $S_V$ applied to $X(0)$. Because each $g \in S_V$ has one mode
of each positive degree $k \ge 1$, for every $\alpha > 0$,
\begin{align*}
  e^{-n\alpha} \dim_{\mathbb{C}} X(n)
  &\le \sum_{j \ge 0} e^{-j\alpha} \dim_{\mathbb{C}} X(j)
   \le \dim_{\mathbb{C}} X(0)
       \prod_{k \ge 1} (1 - e^{-k\alpha})^{-|S_V|} \\
  &\le \dim_{\mathbb{C}} X(0)
       \exp\!\left(\frac{|S_V|\pi^2}{6\alpha}\right),
\end{align*}
using $-\sum_{k \ge 1} \log(1 - e^{-k\alpha}) =
\sum_{j \ge 1} \frac{1}{j(e^{j\alpha} - 1)} \le \frac{1}{\alpha}
\sum_{j \ge 1} \frac{1}{j^2} = \frac{\pi^2}{6\alpha}$. Setting
$\alpha = (n + 1)^{-1/2}$ gives (1).

(2) \emph{Normal-ordering expansion.} By
Proposition~\ref{prop:vosa-extension}(2), every homogeneous $a \in A$
is a linear combination of strong words
$g^1_{(-n_1)} \cdots g^\ell_{(-n_\ell)} e$ with $g^t \in S_V \subset
V_+$ (even parity, $\wt(g^t) \ge 1$), $n_t \ge 1$, and
$e \in \{\mathbf{1}\} \cup \bigcup_{k=1}^{m-1} B_k$. Using
$g_{(-n)} b = \frac{1}{(n - 1)!} (L(-1)^{n-1} g)_{(-1)} b$, normal
ordering gives
\begin{align*}
  \bigl((L(-1)^{n-1} g)_{(-1)} b\bigr)_{(q)}
  &= \sum_{s < 0} (L(-1)^{n-1} g)_{(s)} b_{(q - s - 1)} \\
  &\quad + \sum_{s \ge 0} b_{(q - s - 1)} (L(-1)^{n-1} g)_{(s)},
\end{align*}
where $(L(-1)^{n-1} g)_{(s)} = (-s)(-s + 1)\cdots(-s + n - 2)
g_{(s - n + 1)}$ has degree $\wt(g) + n - s - 2$. Suppose the initial and final levels in $\widetilde{X}$ lie in
$[0,L]$. In the first sum ($s<0$), the mode of $L(-1)^{n-1}g$
acts last and has degree at least $\wt(g)+n-1 \ge 1$.
Thus the intermediate level of a nonzero term lies in $[0,L]$.
In the second sum ($s \ge 0$), this mode acts first and has degree
at most $\wt(g)+n-2$, so the intermediate level lies in
$[0,L+\wt(g)+n-1]$. Iterating along the strong words shows that
for any finite set of homogeneous vectors in $A$ and any mode $a_{(q)}$
mapping between levels in $[0, L]$, $a_{(q)}$ expands as a linear
combination of products $Y = h^1_{(s_1)} \cdots h^k_{(s_k)}$
($h^t \in S_A$, or empty product for $\mathbf{1}$) with total shifted
degree $\widetilde{s}(Y) := \sum_{t=1}^k \delta(h^t) \le \delta(a)$
(Proposition~\ref{prop:vosa-extension}(3c)), all intermediate levels in
$[0, L + C_1]$, and coefficient $\ell^1$-norm at most
$C_1(1 + L)^{C_1}$, where $C_1$ depends only on the finite set.

\emph{Quotient norms on $\widetilde{X}(d)$.} Since $W_{\le D}$ contains
every $X_k(0)$ and $S_V \subseteq S_A$, Lemma~\ref{lem:pbw-spanning}
implies that each $\widetilde{X}(d)$ ($0 \le d \le M$) is spanned by
elements $Y_+ u_{Y_+}$, where $Y_+ = h^1_{(s_1)} \cdots h^t_{(s_t)}$ is
a product of positive-degree modes of $h^i \in S_A$ (including the empty
product) and $u_{Y_+} \in \widetilde{X}(d - \deg(Y_+))$ with
$0 \le d - \deg(Y_+) \le D$. Because $\deg(h^i_{(s_i)}) \ge 1$, one has
$t \le \deg(Y_+) \le d \le M$ and hence
$\widetilde{s}(Y_+) \le M \delta_{\max}$, where
$\delta_{\max} := \max_{h \in S_A} \delta(h)$. Fix a $G$-invariant norm
$\|\cdot\|_0$ on $W_{\le D}$ compatible with the level decomposition
$W_{\le D} = \bigoplus_{j=0}^D \widetilde{X}(j)$. Set $x := 2 + M$ and
$K := \beta x^\beta$ for a constant $\beta \ge 1$ (independent of $M$) chosen
below. Define on $\widetilde{X}(d)$ ($0 \le d \le M$) the $G$-invariant
quotient norm
\begin{multline*}
  \|w\|_d := \inf\bigl\{
    \sum_{Y_+} K^{\widetilde{s}(Y_+)} \|u_{Y_+}\|_0 :
    w = \sum_{Y_+} Y_+ u_{Y_+},\\
    u_{Y_+} \in \widetilde{X}(d - \deg(Y_+)),\;
    0 \le d - \deg(Y_+) \le D
  \bigr\}.
\end{multline*}
Only finitely many words $Y_+$ occur, since their modes have
positive degree, their total degree is at most $d$, and $S_A$ is finite.
The quotient is therefore a normed space of finite dimension.
The norm is $G$-invariant because each $Y_+$ transforms by a root
of unity and the norm on $W_{\le D}$ is $G$-invariant.

\emph{Inductive bound via $\delta$.} Take any spanning element
$Y_0 u_0 \in \widetilde{X}(d)$ ($0 \le d \le M$,
$u_0 \in \widetilde{X}(d - \deg(Y_0)) \subseteq W_{\le D}$) and
$a^1, a^2 \in \mathcal{F}$. Expanding $a^1_{(q_1)} a^2_{(q_2)}$ by the
normal-ordering step gives
\begin{gather*}
  a^1_{(q_1)} a^2_{(q_2)} Y_0 u_0 = \sum_\nu c_\nu Y_\nu u_0, \\
  \widetilde{s}(Y_\nu) \le \widetilde{s}(Y_0) + \delta(a^1) + \delta(a^2),
  \qquad
  \sum_\nu |c_\nu| \le x^{C_2},
\end{gather*}
with final level in $[0, M]$ and all intermediate levels of $Y_\nu u_0$
in $[0, M + C_2]$.

Set $S_{\max} := M \delta_{\max} + 2 \max_{\mathcal{F}} \delta$, let
$C_3$ be the largest increase in the intermediate levels caused by
expanding any nonzero $h_{(j)} h'$ ($h, h' \in S_A$, $j \ge 0$), and for
$0 \le s \le S_{\max}$ set
$M_{\max}(s) := M + C_2 + C_3(S_{\max} - s) \le C_4 x$. Induction on
$s \in \{0, 1, \dots, S_{\max}\}$ shows that for every homogeneous
$u_0 \in \widetilde{X}(j)$ ($0 \le j \le D$) and every product
$Y = h^1_{(s_1)} \cdots h^k_{(s_k)}$ ($h^i \in S_A$) with
$\widetilde{s}(Y) = s$, final level $j + \deg(Y) \in [0, M]$, and all
intermediate levels of $Y u_0$ in $[0, M_{\max}(s)]$,
\[
  \|Y u_0\| \le 2 K^s \|u_0\|_0.
\]
The base $s = 0$ ($Y$ empty) holds since $\|u_0\|_j \le \|u_0\|_0$.
For $s \ge 1$, Proposition~\ref{prop:vosa-extension}(3a) gives
$\delta(h^i) \ge 1$, so $k \le s \le C_5 x$. We move the nonpositive-degree modes in $Y$ to the right of the
positive-degree modes. To move a nonpositive-degree mode $h_{(q)}$ past
an adjacent positive-degree mode $h'_{(q')}$, we use \[ h_{(q)}
h'_{(q')} = (-1)^{\lvert h\rvert\lvert h'\rvert} h'_{(q')} h_{(q)} +
\sum_{j\ge 0}\binom{q}{j}(h_{(j)}h')_{(q+q'-j)}. \] This preserves the
final level $j+\deg(Y)\in[0,M]$. We consider the resulting terms
separately.
\begin{itemize}[leftmargin=1.6em]
  \item In the swapped term $h'_{(q')} h_{(q)}$, the intermediate level
        between the two modes strictly decreases. If it is negative,
        the swapped product annihilates $u_0$, since $\widetilde{X}$ is
        $\mathbb{Z}_{\ge 0}$-graded, and the term $\pm Y_+ Y_- u_0$
        below is absent. Otherwise all intermediate levels stay in
        $[0, M_{\max}(s)]$.
  \item In each commutator term $(h_{(j)} h')_{(q + q' - j)}$ (finitely
        many nonzero $h_{(j)} h'$ for $h, h' \in S_A$, $j \ge 0$),
        Proposition~\ref{prop:vosa-extension}(3b)--(3c) ensures that
        expanding into modes of $S_A$ yields words $Y_\mu$ with
        $\widetilde{s}(Y_\mu) \le s - 1$ and intermediate levels
        bounded by $M_{\max}(s) + C_3 \le M_{\max}(\widetilde{s}(Y_\mu))$.
  \item At most $k^2 \le s^2$ swaps occur and every mode index
        satisfies $|s_i| \le C_6 x$, so all binomial coefficients and
        expansion $\ell^1$-norms are bounded by
        $C_7 x^{C_7}$, where the constant $C_7$ depends on neither $M$
        nor $s$.
\end{itemize}
Thus
\[
  Y u_0 = \pm\, Y_+ Y_- u_0 + \sum_\mu b_\mu Y_\mu u_0,
  \qquad \widetilde{s}(Y_\mu) \le s - 1,
  \qquad \sum_\mu |b_\mu| \le C_7 x^{C_7},
\]
where $Y_+$ and $Y_-$ are the subproducts of positive-degree and
nonpositive-degree modes, respectively. Since $\widetilde{X}$ has no
negative levels and every mode in $Y_-$ has degree $\le 0$, every
intermediate vector of $Y_- u_0$ lies in $W_{\le D}$; if
$Y_- u_0 \ne 0$, then $Y_- u_0 \in \widetilde{X}(j')$ with
$0 \le j' \le j \le D$ and every factor $h_{(q)}$ of $Y_-$ has degree
in $[-D, 0]$ (finitely many operators on $W_{\le D}$). Choose $\beta \ge 1$
large enough that
\[
  K = \beta x^\beta \ge \max\bigl(1,\; 2 C_7 x^{C_7},\;
  \max_{h \in S_A,\; \deg(h_{(q)}) \in [-D, 0]}
  \|h_{(q)}\|_{W_{\le D} \to W_{\le D}}\bigr).
\]
Then $\|Y_- u_0\|_0 \le K^{\widetilde{s}(Y_-)} \|u_0\|_0$ and
$K^{\widetilde{s}(Y_\mu)} \le K^{s - 1}$, so the quotient norm and
induction hypothesis yield
\begin{align*}
  \|Y u_0\|
  &\le K^{\widetilde{s}(Y_+)} \|Y_- u_0\|_0
     + 2 C_7 x^{C_7} K^{s - 1} \|u_0\|_0 \\
  &\le (K^s + K^s) \|u_0\|_0 = 2 K^s \|u_0\|_0.
\end{align*}
Applying this bound to each $Y_\nu u_0$ gives
\[
  \bigl\|a^1_{(q_1)} a^2_{(q_2)} Y_0 u_0\bigr\|
  \le 2 x^{C_2} K^{\delta(a^1) + \delta(a^2)} \cdot
      K^{\widetilde{s}(Y_0)} \|u_0\|_0.
\]
Taking the infimum over representations of $u \in \widetilde{X}(d)$
gives $\|a^1_{(q_1)} a^2_{(q_2)} u\| \le (2 + M)^C \|u\|$.
\end{proof}

\subsection{The maximum modulus principle and the Laurent expansion}
\label{subsec:max-mod}

We first extend the change of coordinate of Section~\ref{subsec:one-point}
to $A$. On any lower-truncated $\mathbb{Z}$-graded VO(S)A extension $V
\subseteq A$, the operator $R(\phi)^{-1}$ is well defined and invertible. It
satisfies $R(\phi)^{-1}\mathbf{1} = \mathbf{1}$, $R(\phi)^{-1} L(-1) R(\phi) =
L(-1) + L(0)$ and
\begin{equation}\label{eq:coordinate-change}
  R(\phi)^{-1} Y_A(a, u) R(\phi)
  = Y_A\bigl(e^{u L(0)} R(\phi)^{-1} a,\, e^u - 1\bigr)
  \qquad (a \in A).
\end{equation}
For $A = V$ this is proved in~\cite[App.\ B.1, eq.~(B.1)]{Liu26} (see
also~\cite[Lem.\ 6.5.6]{FBZ04}), and the proof carries over to $A$, as follows.
The product defining $R(\phi)^{-1}$ is finite on each vector, and its
conjugation of $L(-1)$ uses only the Virasoro relations. Since $\omega\in V\subseteq A^{\bar 0}$ is even, the usual commutator
formula for $[L(j),Y_A(a,u)]$ holds without additional signs. For homogeneous $a$, an iterated commutator
with $L(j_1), \dots, L(j_\ell)$, where all $j_i > 0$ and
$\sigma := j_1 + \cdots + j_\ell$, is a combination of
series $u^k Y_A(b, u)$ with $k \ge 0$ and $\wt(b) = \wt(a)
+ k - \sigma$. For fixed $k$, lower truncation of $A$
bounds $\sigma$. For a fixed homogeneous vector $a' \in A$
and a fixed power $u^p$, the coefficient of $u^p$ in $u^k
Y_A(b, u) a'$ has weight $\wt(a) + \wt(a') + p - \sigma$,
which bounds $\sigma$ again. Only finitely many
commutators occur for each $\sigma$. Hence $R(\phi)^{-1}
Y_A(a, u) R(\phi) = Y_A(B(u), u)$ for some $B(u) \in
A[[u]]$. Applying both sides to $\mathbf{1}$ gives
\begin{align*}
  e^{u L(-1)} B(u) &= e^{u(L(-1) + L(0))} R(\phi)^{-1} a \\
  &= e^{(e^u - 1) L(-1)} e^{u L(0)} R(\phi)^{-1} a,
\end{align*}
so we obtain~\eqref{eq:coordinate-change} by applying the translation identity $Y_A(e^{s L(-1)} b, u) = Y_A(b, u + s)$ with
$b = e^{u L(0)} R(\phi)^{-1} a$ and $s = e^u - 1 - u \in
u^2 \mathbb{C}[[u]]$.

Fix homogeneous vectors $v_-\in\mathcal L^*$ and $v_+\in\mathcal L$ in
$A$. Here $\mathcal L^*=\mathcal L^{\boxtimes(m-1)}$ denotes the tensor
inverse of $\mathcal L$ in $A$. We distinguish it from the
contragredient module $\mathcal L'$. For
any simple $X \in \mathcal{C}$, define
\[
  X_{\widetilde{X}}(a, x)
  := Y_{\widetilde{X}}\bigl(x^{L(0)} R(\phi)^{-1} a,\, x\bigr)
  = x^{L(0)} X_{\widetilde{X}}(a, 1) x^{-L(0)}
  \qquad (a \in A),
\]
with $R(\phi)^{-1}$ as above. For $\tau \in \mathbb{H}$
($q = e^{2\pi i \tau}$) and $z \in \mathbb{C}$ ($q_z = e^{2\pi i z}$),
consider the formal two-point trace
\begin{align*}
  Z_{\mathcal{L}, X}(v_-, v_+; z, \tau)
  &:= \tr_X\!\left(X_{\widetilde{X}}(v_-, q_z)\,
      X_{\widetilde{X}}(v_+, 1)\, q^{L_X(0) - c/24}\right) \\
  &= \sum_{n \ge 0} q^{h_X + n - c/24} f_{X, n}(q_z),
\end{align*}
where
$f_{X,n}(x) := \tr_{X(n)}\bigl(X_{\widetilde{X}}(v_-, x)
X_{\widetilde{X}}(v_+, 1)\bigr)$ is expanded in descending powers of $x$.
Here $X_{\widetilde{X}}(v_+, 1) : X \to \overline{X_1}$ and
$X_{\widetilde{X}}(v_-, x) : X_1 \to \overline{X}$.
The overline denotes the algebraic completion, the product of the
graded pieces.

\begin{proposition}[Maximum Modulus continuation and Laurent expansion]
\label{prop:max-mod}
There exists $N = N(v_-, v_+) \in \mathbb{Z}_{\ge 0}$, independent of
$X$ and $n$, such that for every simple $X \in \mathcal{C}$:
\begin{enumerate}[label=\textup{(\arabic*)}, leftmargin=2.2em]
  \item For each $n \ge 0$,
        $F_{X, n}(x) := (x - 1)^N f_{X, n}(x)$ is a Laurent polynomial
        in $x \in \mathbb{C}^\times$.
  \item The series
        $\sum_{n \ge 0} q^{h_X + n - c/24} F_{X, n}(q_z)$ converges
        absolutely and locally uniformly on
        $\{(z, \tau) \in \mathbb{C} \times \mathbb{H} :
        \lvert\operatorname{Im} z\rvert < \operatorname{Im}\tau\}$ to a
        single-valued, $1$-periodic holomorphic function
        $\widetilde{Z}_{\mathcal{L}, X}(v_-, v_+; z, \tau)$.
  \item Consequently, the function
        $(q_z - 1)^{-N} \widetilde{Z}_{\mathcal{L}, X}(v_-, v_+; z, \tau)$, again
        denoted $Z_{\mathcal{L}, X}(v_-, v_+; z, \tau)$, is $1$-periodic in
        $z$, meromorphic on $\lvert\operatorname{Im} z\rvert <
        \operatorname{Im}\tau$ with poles only at $z \in \mathbb{Z}$
        of order at most $N$, agrees with the product trace series on
        $-\operatorname{Im}\tau < \operatorname{Im} z < 0$, and has the
        convergent Laurent expansion for
        $0 < |z| < \min(1, \operatorname{Im}\tau)$:
        \[
          Z_{\mathcal{L}, X}(v_-, v_+; z, \tau)
          = \sum_{k \le N - 1} (2\pi i z)^{-k - 1}
            Z_X\bigl((v_-)_{(k)} v_+,\, \tau\bigr),
        \]
        where each one-point trace series
        $Z_X((v_-)_{(k)} v_+, \tau)$ converges locally uniformly on
        $\mathbb{H}$.
\end{enumerate}
\end{proposition}

\begin{proof}
(1) Write $R(\phi)^{-1} v_- = \sum_a v_-^{(a)}$ and
$R(\phi)^{-1} v_+ = \sum_b v_+^{(b)}$ as finite sums of homogeneous
vectors in $\mathcal{L}^*$ and $\mathcal{L}$, respectively, and choose
$N \in \mathbb{Z}_{\ge 0}$ so that $(v_-^{(a)})_{(k)} v_+^{(b)} = 0$
in $A$ for all $a, b$ and all $k \ge N$. By super-locality of
$Y_{\widetilde{X}}$ in $A$,
\[
  (x - 1)^N Y_{\widetilde{X}}(v_-^{(a)}, x)
  Y_{\widetilde{X}}(v_+^{(b)}, 1)
  = \varepsilon\, (x - 1)^N Y_{\widetilde{X}}(v_+^{(b)}, 1)
  Y_{\widetilde{X}}(v_-^{(a)}, x)
\]
for all $a, b$, where $\varepsilon$ is the sign of $c_{\mathcal{L}, \mathcal{L}}$ and equals
$(-1)^{|v_-||v_+|}$: if $\varepsilon = +1$, then $A$ is even; if
$\varepsilon = -1$, then $m$ is even, so
$|v_-| \equiv m - 1 \equiv 1$ and $|v_+| \equiv 1 \pmod{2}$.
Multiply by $x^{\wt(v_-^{(a)})}$, sum over $a,b$ and take the trace
on $X(n)$. The powers of $x$ on the left are bounded above since
$X_1(n') = 0$ for $n' < 0$. Those on the right are bounded below
since $X_{m-1}(n') = 0$ for $n' < 0$.
Hence $F_{X, n}(x) \in \mathbb{C}[x, x^{-1}]$ is a Laurent polynomial
whose expansion at $x = 0$ is
$\varepsilon (x - 1)^N \tr_{X(n)}(X_{\widetilde{X}}(v_+, 1)
X_{\widetilde{X}}(v_-, x))$.

(2) Set $\mathcal{F} := \{v_-^{(a)}, v_+^{(b)}\}$ in
Lemma~\ref{lem:delta-norms}. Because the norms $\|\cdot\|_d$ are
$G$-invariant, the $G$-isotypic projections
$\pi_0 : \widetilde{X} \twoheadrightarrow X$ and
$\pi_k : \widetilde{X} \twoheadrightarrow X_k$ have operator norm at
most $1$. Applying Lemma~\ref{lem:delta-norms}(2) with
$M = \max(n,n') + D + 1$ gives the following bounds on $X(n)$
for all $n,n'\ge 0$.
\begin{align*}
  \bigl\|\pi_{X(n)} X_{\widetilde{X}}(v_-, 1) \pi_{X_1(n')}
         X_{\widetilde{X}}(v_+, 1)\bigr\|_{\mathrm{op}}
  &\le (2 + n + n')^C, \\
  \bigl\|\pi_{X(n)} X_{\widetilde{X}}(v_+, 1) \pi_{X_{m-1}(n')}
         X_{\widetilde{X}}(v_-, 1)\bigr\|_{\mathrm{op}}
  &\le (2 + n + n')^C.
\end{align*}
Here $C$ has been enlarged. For each pair $(v_-^{(a)}, v_+^{(b)})$ the
lemma gives the bound $(\max(n, n') + D + 3)^C$; with $t := 2 + n + n' \ge
2$ one has $\max(n, n') + D + 3 \le t + D + 1 \le \frac{D + 3}{2}\, t \le
t^{\log_2(D + 3)}$, and the number $P$ of pairs satisfies $P \le t^{\log_2
P}$. So $C \log_2(D + 3) + \log_2 P$, with $C$ the constant of the lemma,
serves as the enlarged constant.
The norms depend on $M$ and hence on $(n,n')$. We may nevertheless
estimate each summand $T \in \End_{\mathbb{C}}(X(n))$ separately.
Its trace is independent of the norm, and for every norm on $X(n)$
we have $\lvert\tr_{X(n)}(T)\rvert \le
(\dim_{\mathbb{C}} X(n)) \|T\|_{\mathrm{op}}$. Fix a compact set $K_\tau \subset \mathbb{H}$ and radii
$r_1, r_2$ with
$\sup_{K_\tau} |q| < r_1 < 1 < r_2 < \inf_{K_\tau} |q|^{-1}$.
\begin{itemize}[leftmargin=1.6em]
  \item On $|x| = r_2 > 1$:
        $X_{\widetilde{X}}(v_-, x) = x^{L(0)} X_{\widetilde{X}}(v_-, 1)
        x^{-L(0)}$ multiplies the $(n, n')$-summand by
        $x^{(h_X + n) - (h_{X_1} + n')} = x^{h_X - h_{X_1}}
        x^{n - n'}$. Lemma~\ref{lem:delta-norms}(1) and the operator
        bound give
        \begin{align*}
          \sup_{|x| = r_2} |F_{X, n}(x)|
          &\le (r_2 + 1)^N r_2^{h_X - h_{X_1}} e^{C\sqrt{n + 1}}
               \sum_{n' \ge 0} (2 + n + n')^C r_2^{n - n'} \\
          &\le C' e^{C\sqrt{n + 1}} (2 + n)^{C'} r_2^n.
        \end{align*}
  \item On $|x| = r_1 < 1$: the opposite-order expansion gives
        \[
          F_{X, n}(x)
          = \varepsilon (x - 1)^N
            \tr_{X(n)}\bigl(X_{\widetilde{X}}(v_+, 1)
            X_{\widetilde{X}}(v_-, x)\bigr),
        \]
        whose $(n, n')$-summand carries
        $x^{(h_{X_{m-1}} + n') - (h_X + n)} = x^{h_{X_{m-1}} - h_X}
        x^{n' - n}$, yielding
        \[
          \sup_{|x| = r_1} |F_{X, n}(x)|
          \le C' e^{C\sqrt{n + 1}} (2 + n)^{C'} r_1^{-n}.
        \]
\end{itemize}
Because $F_{X, n}(x)$ is holomorphic on $\mathbb{C}^\times$, the
Maximum Modulus Principle on the annulus $r_1 \le |x| \le r_2$ gives
\[
  \sup_{r_1 \le |x| \le r_2} |F_{X, n}(x)|
  \le C' e^{C\sqrt{n + 1}} (2 + n)^{C'}
      \max\bigl(r_2^n,\, r_1^{-n}\bigr).
\]
Because $|q| r_2 < 1$ and $|q| r_1^{-1} < 1$ uniformly on $K_\tau$,
the sum
\[
  \sum_{n \ge 0} q^{h_X + n - c/24} F_{X, n}(x)
\]
converges absolutely and uniformly on
$\{(x, \tau) \in \mathbb{C}^\times \times K_\tau :
r_1 \le |x| \le r_2\}$. Setting $x = q_z = e^{2\pi i z}$ and noting
that $|q| < |q_z| < |q|^{-1}$ holds if and only if
$\lvert\operatorname{Im} z\rvert < \operatorname{Im}\tau$ proves~(2).

(3) On $1<|x|<|q|^{-1}$, the estimate for the outer circle in~(2)
bounds the absolute value of the $(n,n')$-term of the product trace,
up to a locally bounded factor independent of $n,n'$, by
\[
 e^{C\sqrt{n+1}}(2+n+n')^C (|q|\,|x|)^n |x|^{-n'}.
\]
Both geometric ratios are less than one, so the series converges
absolutely there. Multiplication by $(x-1)^N$ gives the series in~(2).
Thus the continuation agrees with the product trace for
$-\operatorname{Im}\tau < \operatorname{Im} z < 0$.

Fix $n \ge 0$. Choose $\ell_n\ge 0$ large enough that weak associativity holds for the
$A$-module $\widetilde X$ on the finite-dimensional space $X(n)$ and
that $(v_-^{(a)})_{(k)}v=0$ for all $k\ge\ell_n$, all $v\in X(n)$ and
all $a$. Then for all
$v \in X(n)$, $v' \in X(n)^*$, and all $a, b$,
\[
  (z_0 + z_2)^{\ell_n}
  \bigl\langle v',\, Y_{\widetilde{X}}(v_-^{(a)}, z_0 + z_2)
  Y_{\widetilde{X}}(v_+^{(b)}, z_2) v \bigr\rangle
  = (z_2 + z_0)^{\ell_n}
  \bigl\langle v',\, Y_X\bigl(Y_A(v_-^{(a)}, z_0) v_+^{(b)}, z_2\bigr)
  v \bigr\rangle.
\]
Write $z_1 = z_0 + z_2$ and multiply both sides by
$z_0^N = (z_1 - z_2)^N$. This eliminates all negative powers of $z_0$ on
the right-hand side. On the left-hand side, super-locality makes
$(z_1 - z_2)^N \langle v', Y_{\widetilde{X}}(v_-^{(a)}, z_1)
Y_{\widetilde{X}}(v_+^{(b)}, z_2) v \rangle$ a Laurent polynomial, whose
$z_1$-powers are bounded below by $-\ell_n$ by the opposite-order
expression, so the left-hand side lies in
$\mathbb{C}[z_1, z_2^{\pm 1}]$. Substituting $z_1 = z_0 + z_2$ gives a
polynomial in $z_0$ whose coefficients are Laurent polynomials in $z_2$;
specializing to $z_2 = 1$
and $z_0 = x - 1$ yields an identity in $\mathbb{C}[[x - 1]]$, where
$x^{\ell_n} = (1 + (x - 1))^{\ell_n}$ cancels. Multiplying by
$x^{\wt(v_-^{(a)})}$, summing over $a, b$, substituting $x = e^u$ and
using~\eqref{eq:coordinate-change} shows first that $Y_A(v_-, u) v_+$ has
pole order at most $N$ at $u = 0$ (as $R(\phi)^{-1}$ is invertible on
$A$), so $(v_-)_{(k)} v_+ = 0$ for $k \ge N$, and second that the
Taylor expansion of $F_{X, n}(e^u)$ at $u = 0$ is
\begin{align*}
  &(e^u - 1)^N \tr_{X(n)}\!\left(
    Y_X\bigl(R(\phi)^{-1} Y_A(v_-, u) v_+,\, 1\bigr)\right) \\
  &\quad = (e^u - 1)^N \sum_{k \le N - 1} u^{-k - 1}
    \tr_{X(n)}\!\left(o_X\bigl(R(\phi)^{-1}((v_-)_{(k)} v_+)\bigr)\right),
\end{align*}
using that only the zero mode $o_X$ preserves $X(n)$. By the uniform
convergence in~(2) near $u = 0$, Taylor coefficients at $u = 0$ may be
extracted term-by-term in $n$. Write $(e^u - 1)^N = \sum_{j \ge N} \alpha_j u^j$, where $\alpha_N = 1$.
Multiply by $q^{h_X + n - c/24}$ and sum over $n$. In the coefficient
of $u^s$, the term with $j=N$ gives $Z_X((v_-)_{(N - 1 - s)} v_+, \tau)$.
The other terms form a linear combination of $Z_X((v_-)_{(k)} v_+, \tau)$
with $N - 1 - s < k \le N - 1$. So
induction on the Taylor degree $s = 0, 1, 2, \dots$ shows that each
series $Z_X((v_-)_{(k)} v_+, \tau)$ ($k \le N - 1$) converges locally
uniformly on $\mathbb{H}$, and dividing by $(e^{2\pi i z} - 1)^N$
yields the Laurent expansion.
\end{proof}

Proposition~\ref{prop:max-mod} also holds with $(\mathcal{L}, v_+)$ and $(\mathcal{L}^*, v_-)$
exchanged. For simple $X \in \mathcal{C}$ set
\[
  Z_{\mathcal{L}^*, X}(v_+, v_-; z, \tau)
  := \tr_X\!\left(X_{\widetilde{X}}(v_+, q_z)\,
     X_{\widetilde{X}}(v_-, 1)\, q^{L_X(0) - c/24}\right).
\]
Indeed $\mathcal{L}^*$ generates the same group of invertible objects as $\mathcal{L}$, so $A$
and $\widetilde{X}$ are unchanged and only the grading is relabeled, by
$k \mapsto -k$. The sign is unchanged, since $c_{\mathcal{L}^*, \mathcal{L}^*} =
\varepsilon^{(m - 1)^2} \Id = \varepsilon\, \Id$ ($m$ is even when
$\varepsilon = -1$). The same finite set of homogeneous components of $R(\phi)^{-1}v_-$
and $R(\phi)^{-1}v_+$ works in Lemma~\ref{lem:delta-norms} for
either order. The proof of Proposition~\ref{prop:max-mod} already
bounds both orders. So $Z_{\mathcal{L}^*, X}(v_+, v_-; z, \tau)$ has the properties in~(1)--(3),
with Laurent coefficients $Z_X((v_+)_{(k)} v_-, \tau)$.
 \section[Proof of the Main Theorem]{Proof of the Main Theorem and Four-Way Equivalence}
\label{sec:proof-main}

We use the two-point functions of Section~\ref{sec:analytic} to answer
the question raised in Section~\ref{subsec:vosa-extension}. Must an
invertible object with trivial twist and trivial double braiding with
every simple object be isomorphic to $V$? We then apply the answer to
the socle of the projective cover of $V$.

\begin{proposition}
\label{prop:trivial-twist-centre}
Assume~\textup{(H1)}--\textup{(H4)} of Theorem~\ref{thm:main}.
Let $\mathcal{L}$ be an invertible object of $\mathcal C_{\mathrm{gr}}(V)$
with trivial twist. If
$R^2_{\mathcal{L},X}=\Id_{\mathcal{L}\boxtimes X}$ for every simple
object $X$, then $\mathcal{L}\cong V$. In particular, $V$ is the only
invertible object with trivial twist in the M\"uger center of
$\mathcal C_{\mathrm{gr}}(V)$, up to isomorphism.
\end{proposition}

\begin{proof}
Suppose $\mathcal{L}\not\cong V$. By Section~\ref{subsec:vosa-extension},
$\mathcal{L}$ has finite order $m\ge 2$ and
$c_{\mathcal{L},\mathcal{L}}=\varepsilon\Id_{\mathcal{L}\boxtimes\mathcal{L}}$,
where $\varepsilon=\pm1$. Let
$A=\bigoplus_{k=0}^{m-1}\mathcal{L}^{\boxtimes k}$ be the simple
$\mathbb Z$-graded VO(S)A of Proposition~\ref{prop:vosa-extension}.
We will show that the one-point functions of $V$ and $\mathcal{L}$
agree up to the sign $\varepsilon$.

\emph{The modular transformation of the two-point function.}
Let $M_0=V,M_1,\ldots,M_r$ represent the isomorphism classes of simple
objects of $\mathcal C_{\mathrm{gr}}(V)$, as in
Theorem~\ref{thm:rigidity-non-selfdual}.
By \textup{(H1)}--\textup{(H3)}, Liu's theorem~\cite[Thm.\ A.1]{Liu26}
applies. Set $s_j=S_{0j}$ in the notation of
Section~\ref{subsec:one-point}. Then for every homogeneous $v\in V$ and
every $\tau\in\mathbb H$,
\[
  Z_V\!\left(v, -\frac{1}{\tau}\right)
  = \tau^{\wt(v)} \sum_{j=0}^r s_j\, Z_{M_j}(v, \tau).
\]
Fix homogeneous $v_- \in \mathcal{L}^* = \mathcal{L}^{\boxtimes(m - 1)} \subset A$ and
$v_+ \in \mathcal{L} \subset A$. By the $\mathbb Z/m\mathbb Z$-grading of $A$, each $(v_-)_{(k)}v_+$ lies
in $V$ and has weight $\wt(v_-)+\wt(v_+)-k-1$ whenever it is nonzero. We
apply the transformation law above to each such vector. Using the
Laurent expansion in Proposition~\ref{prop:max-mod}(3), we obtain, for
all sufficiently small $z\ne 0$,
\begin{align*}
  \tau^{-\wt(v_-) - \wt(v_+)}
  &Z_{\mathcal{L}, V}\!\left(v_-, v_+; \frac{z}{\tau}, -\frac{1}{\tau}\right) \\
  &= \sum_{k \le N - 1} (2\pi i z)^{-k - 1}
     \sum_{j=0}^r s_j\, Z_{M_j}\bigl((v_-)_{(k)} v_+,\, \tau\bigr) \\
  &= \sum_{j=0}^r s_j\, Z_{\mathcal{L}, M_j}(v_-, v_+; z, \tau).
\end{align*}
Fix $\tau = i y$ ($y > 0$) and set $\tau' := -1/\tau = i / y$. By
Proposition~\ref{prop:max-mod}(2)--(3), both sides are meromorphic on
the connected open punctured rectangle
\[
  \Omega_{iy} := \{a + i b \in \mathbb{C} : |a| < 1,\ |b| < y\}
  \setminus \{0\},
\]
because $|b| < y \iff \lvert\operatorname{Im} z\rvert < \operatorname{Im}(iy)$
and $|a| < 1 \iff \lvert\operatorname{Im}(z / (iy))\rvert <
\operatorname{Im}(i / y)$. By the Identity Theorem, the equality holds
throughout $\Omega_{iy}$.

\emph{Periodicity and cyclicity of the trace.}
For every $z = a + i b$ with $-1 < a < 0$ and $-y < b < y$, both $z$
and $z + 1$ lie in $\Omega_{iy}$. Since each
$Z_{\mathcal{L}, M_j}(v_-, v_+; z, iy)$ is $1$-periodic in $z$
(Proposition~\ref{prop:max-mod}(3)), the right-hand side is invariant
under $z \mapsto z + 1$. Set $z' := z / (iy) = \frac{b}{y} - i\frac{a}{y}$. Then
$0 < \operatorname{Im} z' < \frac{1}{y} = \operatorname{Im}\tau'$ and
$(z + 1) / (iy) = z' - \tau'$. Thus the invariance of the left-hand side gives
\begin{gather*}
  Z_{\mathcal{L}, V}(v_-, v_+; z' - \tau', \tau')
  = Z_{\mathcal{L}, V}(v_-, v_+; z', \tau') \\
  \text{for all } z' \in (-1, 1) + i\bigl(0, 1/y\bigr).
\end{gather*}
Set $q' := e^{2\pi i \tau'} \in (0, 1)$ and $x' := e^{2\pi i z'}$, so
$q' < |x'| < 1$ and $1 < |x' / q'| < (q')^{-1}$. In the double series
over $(n, n') \in \mathbb{Z}_{\ge 0}^2$ for
$Z_{\mathcal{L}, V}(v_-, v_+; z' - \tau', \tau')$, Lemma~\ref{lem:delta-norms}(1)--(2)
bounds the $(n, n')$-summand by
$C''\allowbreak |x'|^n (q' / |x'|)^{n'} e^{C\sqrt{n + 1}} \allowbreak (2 + n + n')^C$
with $C''$ independent of $n$ and $n'$. This bound
is absolutely summable since $|x'| < 1$ and $q' / |x'| < 1$. Using
$X_{\widetilde{V}}(a, \lambda) = \lambda^{L(0)} X_{\widetilde{V}}(a, 1)
\lambda^{-L(0)}$ and term-by-term cyclicity of finite-dimensional
traces yields
\begin{align*}
  Z_{\mathcal{L}, V}(v_-, v_+; z' - \tau', \tau')
  &= \tr_V\bigl((x'/q')^{L_V(0)} X_{\widetilde{V}}(v_-, 1)
     (x'/q')^{-L_{\mathcal{L}}(0)} \\
  &\qquad\quad \cdot X_{\widetilde{V}}(v_+, 1)
     (q')^{L_V(0) - c/24}\bigr) \\
  &= \tr_{\mathcal{L}}\bigl((x')^{-L_{\mathcal{L}}(0)} X_{\widetilde{V}}(v_+, 1)
     (x')^{L_V(0)} \\
  &\qquad\quad \cdot X_{\widetilde{V}}(v_-, 1)
     (q')^{L_{\mathcal{L}}(0) - c/24}\bigr) \\
  &= \tr_{\mathcal{L}}\bigl(X_{\widetilde{V}}\bigl(v_+, (x')^{-1}\bigr)
     X_{\widetilde{V}}(v_-, 1) (q')^{L_{\mathcal{L}}(0) - c/24}\bigr) \\
  &= Z_{\mathcal{L}^*, \mathcal{L}}(v_+, v_-; -z', \tau').
\end{align*}
Here the last equality uses the canonical $A$-module isomorphism
$\psi : \widetilde{\mathcal{L}} = A \boxtimes \mathcal{L} \xrightarrow{\Id_A \boxtimes
\iota_1} A \boxtimes A \xrightarrow{\mu} A = \widetilde{V}$, where
$\iota_1 : \mathcal{L} \hookrightarrow A$ is the inclusion and $\mu$ is the
multiplication of $A$. Its restriction to each summand is an
isomorphism by the construction in Proposition~\ref{prop:vosa-extension}(1),
and it shifts the $G$-grading by $1$. When $\varepsilon =
-1$, $\psi$ is an even isomorphism $\widetilde{\mathcal{L}} \xrightarrow{\sim} \Pi A$ in
$\mathcal{S}\mathcal{C}$, where $\Pi$ reverses parity. Parity reversal preserves the vertex operators, $Y_{\Pi
A}(a,z)=Y_A(a,z)$~\cite[Rem.\ 3.3]{CKM17}. It therefore introduces no
sign or cocycle factor in the trace.

\emph{Comparison of Laurent coefficients.}
Proposition~\ref{prop:max-mod}(3) applies to $Z_{\mathcal
L,V}(v_-,v_+)$. For $Z_{\mathcal L^*,\mathcal L}(v_+,v_-)$ we use the
reversed order of the insertions, as explained after the proof of that
proposition. Hence both
$Z_{\mathcal{L}^*, \mathcal{L}}(v_+, v_-; -z', \tau')$
and $Z_{\mathcal{L}, V}(v_-, v_+; z', \tau')$ are meromorphic on the connected
strip $\lvert\operatorname{Im} z'\rvert < \operatorname{Im}\tau'$ and agree on
$(-1, 1) + i(0, 1/y)$. By the Identity Theorem they coincide on the
entire strip. Equating Laurent coefficients at $z' = 0$ yields
\[
  (-1)^{-k - 1} Z_{\mathcal{L}}\bigl((v_+)_{(k)} v_-,\, \tau'\bigr)
  = Z_V\bigl((v_-)_{(k)} v_+,\, \tau'\bigr)
  \qquad (\forall k \in \mathbb{Z}).
\]
By super-skew-symmetry in $A$,
$Y_A(v_+, -u) v_- = \varepsilon e^{-u L(-1)} Y_A(v_-, u) v_+$. For
every $v \in V$,~\cite[eq.~(B.1)]{Liu26} gives
$R(\phi)^{-1} L(-1) v = (L(-1) + L(0)) R(\phi)^{-1} v$, whose zero mode
vanishes on $\mathcal{L}$. Hence $Z_{\mathcal{L}}(L(-1) v, \tau') = 0$. Applying
$Z_{\mathcal{L}}(-, \tau')$ to super-skew-symmetry and extracting the coefficient
of $u^{-k - 1}$ therefore gives
\begin{gather*}
  Z_V\bigl((v_-)_{(k)} v_+,\, \tau'\bigr)
  = \varepsilon\, Z_{\mathcal{L}}\bigl((v_-)_{(k)} v_+,\, \tau'\bigr) \\*
  \bigl(\forall v_- \in \mathcal{L}^*,\; v_+ \in \mathcal{L},\; k \in \mathbb{Z},\;
  \tau' \in i\mathbb{R}_{>0}\bigr).
\end{gather*}
By the Jacobi identity in $A$,
$\spanop_{\mathbb{C}}\{(v_-)_{(k)} v_+ : v_- \in \mathcal{L}^*,\, v_+ \in \mathcal{L},\,
k \in \mathbb{Z}\}$ is a $V$-submodule of $V$, and it is nonzero since
the multiplication of $A$ restricts to an isomorphism
$\mathcal{L}^*\boxtimes\mathcal{L}\xrightarrow{\sim}V$
by the construction in Proposition~\ref{prop:vosa-extension}(1). By simplicity of $V$, this
span equals $V$. Hence $Z_V(v, \tau') = \varepsilon Z_{\mathcal{L}}(v, \tau')$ for
all $v \in V$ and $\tau' \in i\mathbb{R}_{>0}$, and by analyticity for
all $\tau' \in \mathbb{H}$. Since $\mathcal{L} \not\cong V$, this contradicts the
linear independence of $Z_V$ and $Z_{\mathcal{L}}$~\cite[App.\ F, p.~49]{Liu26}.
Thus $\mathcal{L}\cong V$. The last assertion follows since an object
of the M\"uger center has trivial double braiding with every object.
\end{proof}

\begin{proof}[Proof of Theorem~\ref{thm:main}]
By Theorem~\ref{thm:rigidity-non-selfdual},
$\mathcal C=\mathcal C_{\mathrm{gr}}(V)=\mathcal C^1_{\mathrm{gr}}(V)$ is a finite
rigid braided tensor category. The same theorem gives the
invertibility of $K=V'$ and the description of duals in
part~\ref{main:duals}.

For each simple object $X$ of $\mathcal C$, let
$\mathcal P_X\twoheadrightarrow X$ be its projective cover
(Theorem~\ref{thm:proj-covers}). By Section~\ref{subsec:transparency}
and Proposition~\ref{prop:transparency}(2)--(3), the socle
$J=\soc(\mathcal P_V)$ is invertible, has trivial twist and has
trivial double braiding with every simple object. Hence
$J\cong V$ by Proposition~\ref{prop:trivial-twist-centre}.
Proposition~\ref{prop:transparency}(1) now gives
\[
  \soc(\mathcal P_X)\cong J\boxtimes X\cong X.
\]
Thus every simple object embeds in its projective cover.
Since $A(V)$ is semisimple, Theorem~\ref{thm:socle-embedding}
implies that $V$ is rational and $\mathcal C$ is semisimple.

Now that $V$ is rational, hypotheses~\textup{(H1)}, \textup{(H2)}
and~\textup{(H4)} allow us to apply Liu's Theorem~A~\cite{Liu26}. Thus
$V$ is $C_2$-cofinite. By Abe, Buhl and Dong~\cite[Thm.\ 4.5]{ABD04},
$V$ is regular. This proves part~\ref{main:rationality}. Neither theorem
assumes $V\cong V'$. By Proposition~\ref{prop:higher-zhu-finite}(3),
every object of $\mathcal C$ has finite length. Thus $\mathcal C$ is a
braided fusion category, proving part~\ref{main:category}.
If $V\cong V'$, modularity follows from~\cite[Thm.\ 4.6]{Hua08}
or~\cite[Thm.\ 4.5]{McR26}, proving part~\ref{main:modularity}.
\end{proof}

\begin{proof}[Proof of Corollary~\ref{cor:four-way}]
By Theorem~\ref{thm:main}\ref{main:rationality}, (i) implies (iv). Since
every admissible module is weak, (iv) implies (ii). Liu's
Theorem~A~\cite{Liu26} gives (ii) $\Rightarrow$ (iii), and (iii) implies
(i) by Dong, Li and Mason~\cite[Thm.\ 8.1]{DLM98t}.
\end{proof}

By Theorem~\ref{thm:main}\ref{main:category}, every object of
$\mathcal C_{\mathrm{gr}}(V)$ is a direct sum of simple objects.
Thus the condition on the double braiding in
Proposition~\ref{prop:trivial-twist-centre} is equivalent to membership
in the M\"uger center.

\begin{corollary}
\label{cor:twist-ribbon}
Assume~\textup{(H1)}--\textup{(H4)} of Theorem~\ref{thm:main}. Then:
\begin{enumerate}[label=\textup{(\arabic*)}, leftmargin=2.2em]
  \item every invertible object $\mathcal{L}$ of the M\"uger center of
        $\mathcal{C}_{\mathrm{gr}}(V)$ has $\theta_{\mathcal{L}} = \pm
        \Id_{\mathcal{L}}$, and the isomorphism classes of such objects form
        a group of order at most $2$;
  \item the pivotal braided $r$-category $(\mathcal{C}_{\mathrm{gr}}(V),
        D_0, \theta)$ of Theorem~\ref{thm:rigidity-non-selfdual}(3) is
        ribbon if and only if $V \cong V'$.
\end{enumerate}
\end{corollary}

\begin{proof}
(1) Let $\mathcal{L}$ be invertible in the M\"uger center. It is simple, so
$\theta_{\mathcal{L}}$ is a scalar, and $\mathcal{L}^{-1}$ also lies in the
M\"uger center. By Theorem~\ref{thm:rigidity-non-selfdual}(3),
$\mathcal{L}^{-1} \cong K^{-1} \boxtimes \mathcal{L}'$, so $\mathcal{L}'
\cong K \boxtimes \mathcal{L}^{-1}$. Now $\theta_{\mathcal{L}'}$ and
$\theta_{\mathcal{L}}$ are the same scalar, because contragredients preserve
conformal weights, and $\theta_K = \Id_K$, because $K = V'$ has integral
weights. The double braidings of $\mathcal{L}^{-1}$ are trivial, so the
balancing equation gives, as scalars,
\[
  \theta_{\mathcal{L}} = \theta_{K \boxtimes \mathcal{L}^{-1}}
  = \theta_{\mathcal{L}^{-1}}
  \qquad\text{and}\qquad
  1 = \theta_V = \theta_{\mathcal{L} \boxtimes \mathcal{L}^{-1}}
  = \theta_{\mathcal{L}}\, \theta_{\mathcal{L}^{-1}}.
\]
Hence $\theta_{\mathcal{L}}^2 = 1$. By the balancing equation,
$\mathcal{L} \mapsto \theta_{\mathcal{L}}$ is a homomorphism to $\{\pm 1\}$
on the group of invertible objects of the M\"uger center, and it is
injective by Proposition~\ref{prop:trivial-twist-centre}.

(2) As computed in the proof of
Theorem~\ref{thm:rigidity-non-selfdual}(3), $\theta_{D_0 X} = D_0(\theta_X)$ if
and only if
\[
  R^2_{K^{-1}, X'} \circ (\theta_{K^{-1}} \boxtimes \Id_{X'}) = \Id.
\]
If $V \cong V'$, then $K^{-1} \cong V$ and this holds for every $X$.
Conversely, suppose that it holds for every $X$. Taking $X = K$, so that $X'
\cong V$, gives $\theta_{K^{-1}} = \Id$. Therefore $R^2_{K^{-1}, X'} = \Id$
for every $X$, and every object is of the form $X'$. By
Proposition~\ref{prop:trivial-twist-centre}, $K^{-1} \cong V$, that is, $V'
\cong V$.
\end{proof}

Part~(2) is a statement about the twist $e^{2\pi i L(0)}$ defined by
$\omega$. A different conformal vector can give a ribbon twist on the same
rigid braided category, as $\omega_{\mathrm{std}}$ does in
Example~\ref{ex:shifted-lattice}. So part~(2) does not show that
non-ribbon methods are necessary when $V \not\cong V'$.
 \section{Examples, Open Questions and Nondegeneracy}
\label{sec:scope}

The examples in this section test the hypotheses of Theorem~\ref{thm:main}
and of the results leading to it.

\subsection{Testing the hypotheses}
\label{subsec:hypothesis-tests}

\begin{example}[Non-self-contragredient shifted lattice VOA $(V_{2\mathbb{Z}}, \omega_{\mathrm{shift}})$]
\label{ex:shifted-lattice}
This algebra is a case of~\cite[\S5, Example~1(ii)]{DM06}, where it is
shown to be regular and not self-contragredient.
Let $2\mathbb{Z} = \mathbb{Z} v$ be the lattice with bilinear form given by
$\langle v, v \rangle = 4$.
The standard conformal vector of the lattice VOA $V_{2\mathbb{Z}}$ is
$\omega_{\mathrm{std}} = \frac{1}{8} v_{(-1)}^2 \mathbf{1}$.
Set $h := \frac{1}{2} v \in (V_{2\mathbb{Z}})_1$, so that
$\langle h, v \rangle = 2$ and $\langle h, h \rangle = 1$.
Consider the shifted conformal vector
$\omega_{\mathrm{shift}} := \omega_{\mathrm{std}} - \frac{1}{2}
L_{\mathrm{std}}(-1) h$. Because
\[
  L_{\mathrm{shift}}(j)
  = \bigl(\omega_{\mathrm{std}} - \tfrac{1}{2}
    L_{\mathrm{std}}(-1) h\bigr)_{(j + 1)}
  = L_{\mathrm{std}}(j) + \tfrac{j + 1}{2} h_{(j)},
\]
each lattice vector $e^{n v}$ ($n \in \mathbb{Z}$) has shifted
conformal weight
$\frac{1}{2}\langle n v, n v \rangle + \frac{1}{2}\langle h, n v \rangle
= 2n^2 + n$, which equals $0$ if and only if $n = 0$ and is at least
$1$ for all $n \ne 0$. Since all Heisenberg creation modes raise weight by at least $1$,
$V := (V_{2\mathbb{Z}}, \omega_{\mathrm{shift}})$ is of CFT type
($V_0 = \mathbb{C}\mathbf{1}$, $V_{<0} = 0$).
The shift preserves simplicity and the strong generators
$v, e^{-v}, e^v \in V_+$, whose shifted weights are $1, 1, 3$,
respectively.

Weak modules and $C_2(V)$ depend only on the underlying vertex algebra.
By regularity of $(V_{2\mathbb{Z}}, \omega_{\mathrm{std}})$, every weak
$V$-module is a direct sum of copies of the four irreducible modules
$M_k := V_{2\mathbb{Z} + \frac{k}{4} v}$ ($k = 0, 1, 2, 3$).
Each $M_k$ remains lower-bounded with finite-dimensional
$L_{\mathrm{shift}}(0)$-eigenspaces. Thus $V$ is regular (hence
rational) and $C_2$-cofinite, with finite-dimensional semisimple $A(V)$
and $C_1$-cofinite irreducible admissible modules. However,
\[
  L_{\mathrm{shift}}(1) h
  = L_{\mathrm{std}}(1) h + h_{(1)} h
  = \langle h, h \rangle \mathbf{1} = \mathbf{1} \ne 0,
\]
so $V \not\cong V'$: a nondegenerate invariant form would satisfy
$(\mathbf{1}, \mathbf{1}) \ne 0$ and $(\mathbf{1}, L_{\mathrm{shift}}(1) h) =
(L_{\mathrm{shift}}(-1) \mathbf{1}, h) = 0$. Explicitly, the
dualizing object is $K = V' \cong M_2 = V_{2\mathbb{Z} + \frac{1}{2} v}$
of order $2$ (on $M_2$,
$L_{\mathrm{shift}}(0) e^{(n + 1/2) v} = (2n^2 + 3n + 1)
e^{(n + 1/2) v} = (2m^2 + m) e^{(-m - 1/2) v}$ for $m = -n - 1$).
These are also the weights $2m^2 + m$ of the lattice vectors of $V$, so
they do not by themselves separate $M_2$ from $V$. The weights of $V'$ are integral, whereas those of $M_1$ and $M_3$
lie in $\frac{3}{8} + \mathbb{Z}$ and $-\frac{1}{8} + \mathbb{Z}$,
respectively. Thus the only possibilities for the irreducible module
$V'$ are $V$ and $M_2$. Since $V' \not\cong V$, we obtain $V' \cong M_2$. The
four lowest conformal weights are
$h_0 = 0$, $h_1 = \frac{3}{8}$, $h_2 = 0$, and $h_3 = -\frac{1}{8}$,
and the categorical dual is $M_1^* \cong M_3 \cong M_1^\#$, since $M_k
\boxtimes M_l \cong M_{k + l}$ with indices modulo $4$. In particular,
\[
  \theta_{M_1} = e^{3\pi i / 4} \Id_{M_1},
  \qquad
  \theta_{M_1^*} = \theta_{M_3} = e^{-\pi i / 4} \Id_{M_3}
  = -e^{3\pi i / 4} \Id_{M_3},
\]
so the normalized $r$-category
$(\mathcal{C}, D_0, \theta)$ of
Theorem~\ref{thm:rigidity-non-selfdual}(3) is \emph{pivotal but not
ribbon}. Theorem~\ref{thm:main} applies to $V$, whereas
the self-contragredient theorems of~\cite{McR21, McR26} do not apply
directly to $(V_{2\mathbb{Z}}, \omega_{\mathrm{shift}})$. They do apply to
$(V_{2\mathbb{Z}}, \omega_{\mathrm{std}})$, which has the same modules.
\end{example}

\begin{example}[Non-semisimple $A(V)$: triplet VOAs $\mathcal{W}(p)$]
The triplet VOA $\mathcal{W}(p)$ ($p \ge 2$) is simple, CFT-type,
self-contragredient, finitely strongly generated, and $C_2$-cofinite, but
not rational~\cite{AM08}. Hence $A(\mathcal{W}(p))$ is not semisimple,
by~\cite{McR21}. The results of Section~\ref{sec:projective-covers} through
Theorem~\ref{thm:proj-covers}(3) hold for $\mathcal{W}(p)$.
Theorem~\ref{thm:socle-embedding} assumes that $A(V)$ is semisimple.
Without this assumption, the embedding condition need not imply
rationality. The
category $\mathcal{C} := \mathcal{C}_{\mathrm{gr}}(\mathcal{W}(p))$ is a
non-semisimple modular tensor category~\cite{TW13},
\cite[Example~5.4]{McR21}. It is therefore
unimodular~\cite[Prop.\ 8.10.10]{EGNO15}, and $\soc(\mathcal{P}_i) \cong
M_i$ for every $i$, as in the proof of
Proposition~\ref{prop:transparency}(1) with $J \cong V$. So condition~(3) of
Theorem~\ref{thm:socle-embedding} holds, while~(1) and~(2) fail, and
semisimplicity of $A(V)$ cannot be dropped there.
\end{example}

\begin{example}[Infinite-dimensional $A(V)$: Heisenberg and generic Virasoro]
The rank-one Heisenberg VOA $M(1)$ and the universal Virasoro VOA
$V^c(\mathrm{Vir})$ are finitely strongly generated and of CFT type. In
each case Lemma~\ref{lem:pbw-spanning} still applies to any graded
module generated by a finite-dimensional bottom level. Since the Zhu
algebra is isomorphic to $\mathbb C[x]$, neither
Proposition~\ref{prop:higher-zhu-finite} nor
Theorem~\ref{thm:proj-covers} applies.
\end{example}

\begin{remark}[Why more than abelian structure is needed to rule out $J \not\cong V$]
\label{rem:two-cycle}
The existence of projective covers and an exact duality fixing
the simple objects does not ensure that each simple object embeds
in its projective cover. Let $B$ be the
path algebra of the quiver with vertices $0, 1$ and arrows $a : 0 \to 1$, $b
: 1 \to 0$, modulo all paths of length $2$; thus $\dim_{\mathbb{C}} B = 4$.
Its simple modules $M_0, M_1$ have uniserial projective covers
$\mathcal{P}_0 = [M_0 / M_1]$ and $\mathcal{P}_1 = [M_1 / M_0]$, listed from
top to socle. The anti-automorphism of $B$ fixing the vertices and exchanging $a$ and
$b$ makes linear duality an exact contravariant autoequivalence of the
category of finite-dimensional $B$-modules. This duality fixes both
$M_0$ and $M_1$. Neither simple object embeds in its own projective cover.

A braided tensor structure alone does not exclude this category either. It
is the category of finite-dimensional modules over Sweedler's Hopf algebra
$\langle g, x : g^2 = 1,\ x^2 = 0,\ gx = -xg \rangle$, with $g$ grouplike and
$\Delta(x) = x \otimes 1 + g \otimes x$, which is quasitriangular with
universal $R$-matrix $\frac{1}{2}(1 \otimes 1 + 1 \otimes g + g \otimes 1 -
g \otimes g)$. In the proof of Theorem~\ref{thm:main}, it is
Proposition~\ref{prop:trivial-twist-centre}, using one-point modular
invariance, that forces $J\cong V$.
\end{remark}

\subsection{Finiteness questions and nondegeneracy}
\label{subsec:open-frontiers}

We ask whether the module cofiniteness and finite strong generation
hypotheses of Theorem~\ref{thm:main} can be dropped. We then prove a
further property of the braiding.

\begin{question}[Dropping $C_1$-cofiniteness of irreducible admissible modules]
\label{q:drop-c1}
If $V$ is simple, CFT-type, and finitely strongly generated with
finite-dimensional semisimple $A(V)$, must every irreducible admissible
$V$-module be $C_1$-cofinite---or equivalently, must $V$ be
$C_2$-cofinite and rational?
\end{question}

Under the hypotheses of the question, $C_1$-cofiniteness of the
irreducible admissible modules implies rationality and
$C_2$-cofiniteness by Theorem~\ref{thm:main}. Conversely, the
irreducible modules of a $C_2$-cofinite VOA of CFT type are
$C_1$-cofinite~\cite[Prop.\ 4.1]{Hua09}. Rationality of $V$ under the hypotheses of the question is considered
in~\cite[Cor.\ 5.4]{DJ06}.

We use~\textup{(H4)} at four points in the proof of
Theorem~\ref{thm:main}. In Step~3 of the proof of
Proposition~\ref{prop:shifted-dual}, it gives a bound on the
$h_{(0)}$-eigenvalues on $M$. In
Theorem~\ref{thm:rigidity-non-selfdual}(1), it lets us identify
$\mathcal C_{\mathrm{gr}}(V)$ with $\mathcal C^1_{\mathrm{gr}}(V)$ and
apply Huang's theorem~\cite{Hua25}. In
Proposition~\ref{prop:vosa-extension}(2), it gives finite bases $B_k$ of
complements to $C_1(\mathcal L^{\boxtimes k})$ in $\mathcal L^{\boxtimes
k}$. Finally, it is a hypothesis of Liu's Theorem~A~\cite{Liu26}. One possible approach to removing~\textup{(H4)} is to seek
Liu's uniform character-level bound~\cite[\S4--\S5]{Liu26} under
\textup{(H1)}--\textup{(H3)} alone. Another is to look for a direct
criterion for $C_2$-cofiniteness using one-point modular invariance.

\begin{question}[Dropping finite strong generation]
\label{q:drop-fsg}
Let $V$ be a simple VOA of CFT type with finite-dimensional semisimple
$A(V)$. For each irreducible admissible module $M=\bigoplus_{d\ge 0} M(d)$
with $M(0)\ne 0$, is $M(d)$ finite-dimensional for every $d\ge 0$?
Must $V$ be finitely strongly generated?
\end{question}

Theorem~\ref{thm:main}\ref{main:category} gives a braided fusion
category. Is its braiding nondegenerate even when $V\not\cong V'$?

\begin{proposition}[Nondegeneracy]
\label{prop:nondegenerate}
Under the hypotheses of Theorem~\ref{thm:main}, the semisimple rigid braided fusion category
$\mathcal{C}_{\mathrm{gr}}(V)$ is nondegenerate, that is, its M\"uger center
is trivial.
\end{proposition}

\begin{proof}
Besides the results used in the proof of Theorem~\ref{thm:main}, we use
those of~\cite{McR21, DMNO13}. Let $h$ and $\omega'$ be as in Proposition~\ref{prop:shifted-dual}(1). Since
$h_{(1)} h \in \mathbb{C}\mathbf{1}$, skew-symmetry gives $2 h_{(0)} h = T
(h_{(1)} h) = 0$ and, as $L(1) h \in \mathbb{C}\mathbf{1}$, also $h_{(0)}
\omega = -T h + T h = 0$. So $\sigma :=
e^{\pi i h_{(0)}}$ is an automorphism of $V$ with $\sigma^2 = 1$ that fixes
$\omega$ and $h$. Let $U := V^\sigma$ be the sum of the eigenspaces of
$h_{(0)}$ with even eigenvalue. It contains $\omega$ and $\omega'$.

By the bound $\gamma \le d - 1$, $L'(0) = L(0) - \frac{1}{2} h_{(0)}$ has
integral eigenvalues on $U$ that are positive on $U \cap V_d$ for $d > 0$, so
$(U, \omega')$ is of CFT type. Indeed, a positive shifted weight $n$
can occur only in the finitely many original degrees $1 \le d \le 2n-1$.
It is also self-contragredient. Indeed, since
$L'(0)$ has integral eigenvalues on $U$, the $\sigma$-invariant part of
$V^\#$ is, as a $U$-module, the contragredient of $U$ with respect to
$\omega'$. The isomorphism $V \cong V^\#$ of Step~5 of the proof of
Proposition~\ref{prop:shifted-dual} pairs the $h_{(0)}$-eigenspaces for
$\gamma$ and $-\gamma$, so it restricts to an isomorphism from $U$ to this
contragredient.

Theorem~\ref{thm:main} gives $C_2$-cofiniteness of $V$. To apply Liu's
theorem, recall the comparison in Section~\ref{subsec:one-point}.
McRae's operator $\mathcal U(1)$~\cite[(4.1)]{McR21} also equals
$R(\phi)^{-1}(2\pi i)^{L(0)}$. By~\cite[Thm.\ A.1]{Liu26}, the
$S$-transform of the one-point function of $V$ is a linear combination
of one-point functions of $V$-modules. Thus McRae's
Assumption~5.5~\cite{McR21} holds for $U=V^\sigma\subseteq V$ and the
conformal vectors $\omega$ and $\omega'$. Hence $U$ is $C_2$-cofinite, and
$\mathcal{C}_{\mathrm{gr}}(U)$ is rigid with trivial M\"uger
center~\cite[Thms.\ 5.3 and~5.8]{McR21}. As $A(V)$ is semisimple,
$\mathcal{C}_{\mathrm{gr}}(U)$ is also semisimple~\cite[Thm.\ 5.18]{McR21}.
These statements hold for the braiding defined with $\omega$ as
well~\cite[Prop.\ 2.17]{McR21}.

If $\sigma = 1$, then $U = V$. Otherwise $V = U \oplus V^-$ with $V^-$ a
simple $U$-module not isomorphic to $U$ and $V^- \boxtimes V^- \cong
U$~\cite[(5.11)]{McR21}. The product $V^-\boxtimes V^-\to U$ is nonzero, since otherwise $V^-$
would be an ideal of the simple algebra $V$. As a nonzero morphism
between simple objects, it is an isomorphism. Hence $V$ is a commutative twisted group algebra of $\mathbb Z/2$ in
$\mathcal C_{\mathrm{gr}}(U)$. In particular, $V$ is a connected \'etale
algebra in this category. By~\cite[Thm.\ 3.65]{CKM17}, $\mathcal
C_{\mathrm{gr}}(V)$ is braided equivalent to the category of local
modules over this algebra. The latter category is nondegenerate
by~\cite[Cor.\ 3.30]{DMNO13}.
\end{proof}

For regular $V$, Sun and Yang~\cite[Cor.\ 3.10]{SY26} also pass to $U$
with a shifted conformal vector. Proposition~\ref{prop:nondegenerate}
shows that the group in Corollary~\ref{cor:twist-ribbon}(1) is trivial.
The proof of Corollary~\ref{cor:twist-ribbon} is independent of the
results of~\cite[\S5]{McR21}.
 \section*{Acknowledgements}

The authors used AI agents in the mathematical research and in writing this paper. They also used tools and frameworks from torsorlab. They used OpenAI's GPT-6.3 Astra and
GPT-6.1 Sol, Anthropic's Claude Fable 5.2 and Claude Opus 5.6, and
Google's Gemini Neon through agy. The authors take full responsibility
for the contents of the paper.

Further information about torsorlab and its approach to mathematical
research is available at \href{https://lab.torsor.org}{lab.torsor.org}.


\begin{thebibliography}{DLM98b}
\setlength{\itemsep}{2pt plus 1pt}

\bibitem[ABD04]{ABD04}
T.~Abe, G.~Buhl, and C.~Dong,
\emph{Rationality, regularity, and $C_2$-cofiniteness},
Trans.\ Amer.\ Math.\ Soc.\ \textbf{356} (2004), no.~8, 3391--3402.

\bibitem[ALSW25]{ALSW25}
R.~Allen, S.~Lentner, C.~Schweigert, and S.~Wood,
\emph{Duality structures for representation categories of vertex
operator algebras and the Feigin--Fuchs boson},
Selecta Math.\ (N.S.) \textbf{31} (2025), no.~2, Paper No.~36, 57~pp.\
(\texttt{arXiv:2107.05718v2}).

\bibitem[AM08]{AM08}
D.~Adamovi\'c and A.~Milas,
\emph{On the triplet vertex algebra $\mathcal{W}(p)$},
Adv.\ Math.\ \textbf{217} (2008), no.~6, 2664--2699
(\texttt{arXiv:0707.1857}).

\bibitem[BD13]{BD13}
M.~Boyarchenko and V.~Drinfeld,
\emph{A duality formalism in the spirit of Grothendieck and Verdier},
Quantum Topol.\ \textbf{4} (2013), no.~4, 447--489
(\texttt{arXiv:1108.6020v2}).

\bibitem[CKM17]{CKM17}
T.~Creutzig, S.~Kanade, and R.~McRae,
\emph{Tensor categories for vertex operator superalgebra extensions},
Mem.\ Amer.\ Math.\ Soc.\ \textbf{295} (2024), no.~1472
(\texttt{arXiv:1705.05017v2}).

\bibitem[DGK24]{DGK24}
C.~Damiolini, A.~Gibney, and D.~Krashen,
\emph{Morita equivalences for Zhu's algebra},
preprint (2024), \texttt{arXiv:2403.11855v3}.

\bibitem[DJ06]{DJ06}
C.~Dong and C.~Jiang,
\emph{Rationality of vertex operator algebras},
preprint (2006), \texttt{arXiv:math/0607679v1}.

\bibitem[DJ07]{DJ07}
C.~Dong and C.~Jiang,
\emph{Representations of vertex operator algebras},
in \emph{Lie Algebras, Vertex Operator Algebras and Their Applications},
Contemp.\ Math., vol.~442, American Mathematical Society, Providence, RI,
2007, pp.~303--313
(\texttt{arXiv:math/0603588v2}).

\bibitem[DJ08]{DJ08}
C.~Dong and C.~Jiang,
\emph{Bimodules associated to vertex operator algebras},
Math.\ Z.\ \textbf{259} (2008), no.~4, 799--826
(\texttt{arXiv:math/0601626}).

\bibitem[DLM97]{DLM97}
C.~Dong, H.~Li, and G.~Mason,
\emph{Regularity of rational vertex operator algebras},
Adv.\ Math.\ \textbf{132} (1997), no.~1, 148--166
(\texttt{arXiv:q-alg/9508018}).

\bibitem[DLM98a]{DLM98t}
C.~Dong, H.~Li, and G.~Mason,
\emph{Twisted representations of vertex operator algebras},
Math.\ Ann.\ \textbf{310} (1998), no.~3, 571--600
(\texttt{arXiv:q-alg/9509005}).

\bibitem[DLM98b]{DLM98}
C.~Dong, H.~Li, and G.~Mason,
\emph{Vertex operator algebras and associative algebras},
J.\ Algebra \textbf{206} (1998), no.~1, 67--96
(\texttt{arXiv:q-alg/9612010v2}).

\bibitem[DM06]{DM06}
C.~Dong and G.~Mason,
\emph{Shifted vertex operator algebras},
Math.\ Proc.\ Cambridge Philos.\ Soc.\ \textbf{141} (2006), no.~1, 67--80
(\texttt{arXiv:math/0411526}).

\bibitem[DMNO13]{DMNO13}
A.~Davydov, M.~M\"uger, D.~Nikshych, and V.~Ostrik,
\emph{The Witt group of non-degenerate braided fusion categories},
J.\ Reine Angew.\ Math.\ \textbf{677} (2013), 135--177
(\texttt{arXiv:1009.2117}).

\bibitem[DRXZ26]{DRXZ26}
C.~Dong, L.~Ren, F.~Xu, and Y.~Zhu,
\emph{The equivalence of rationality and $C_2$-cofiniteness for unitary
vertex operator algebras},
preprint (2026), \texttt{arXiv:2612.44915v1}.

\bibitem[EGNO15]{EGNO15}
P.~Etingof, S.~Gelaki, D.~Nikshych, and V.~Ostrik,
\emph{Tensor Categories},
Mathematical Surveys and Monographs, vol.~205,
American Mathematical Society, Providence, RI, 2015.

\bibitem[FBZ04]{FBZ04}
E.~Frenkel and D.~Ben-Zvi,
\emph{Vertex Algebras and Algebraic Curves}, 2nd ed.,
Mathematical Surveys and Monographs, vol.~88,
American Mathematical Society, Providence, RI, 2004.

\bibitem[FHL93]{FHL93}
I.~B.~Frenkel, Y.-Z.~Huang, and J.~Lepowsky,
\emph{On Axiomatic Approaches to Vertex Operator Algebras and Modules},
Mem.\ Amer.\ Math.\ Soc.\ \textbf{104} (1993), no.~494.

\bibitem[Hua08]{Hua08}
Y.-Z.~Huang,
\emph{Rigidity and modularity of vertex tensor categories},
Commun.\ Contemp.\ Math.\ \textbf{10} (2008), suppl.~1, 871--911.

\bibitem[Hua09]{Hua09}
Y.-Z.~Huang,
\emph{Cofiniteness conditions, projective covers and the logarithmic
tensor product theory},
J.\ Pure Appl.\ Algebra \textbf{213} (2009), no.~4, 458--475
(\texttt{arXiv:0712.4109}).

\bibitem[Hua25]{Hua25}
Y.-Z.~Huang,
\emph{$C_1$-cofiniteness and vertex tensor categories},
preprint (2025), \texttt{arXiv:2509.20737v1}.

\bibitem[HLZ1]{HLZ1}
Y.-Z.~Huang, J.~Lepowsky, and L.~Zhang,
\emph{Logarithmic tensor category theory for generalized modules for a
conformal vertex algebra, I: Introduction and strongly graded algebras
and their generalized modules},
in \emph{Conformal Field Theories and Tensor Categories},
Math.\ Lect.\ Peking Univ., Springer, Heidelberg, 2014, pp.~169--248
(\texttt{arXiv:1012.4193v7}).

\bibitem[HLZ2]{HLZ2}
Y.-Z.~Huang, J.~Lepowsky, and L.~Zhang,
\emph{Logarithmic tensor category theory, II: Logarithmic formal
calculus and properties of logarithmic intertwining operators},
preprint (2010), \texttt{arXiv:1012.4196v2}.

\bibitem[KL99]{KL99}
M.~Karel and H.~Li,
\emph{Certain generating subspaces for vertex operator algebras},
J.\ Algebra \textbf{217} (1999), no.~2, 393--421
(\texttt{arXiv:math/9807111v1}).

\bibitem[LL04]{LL04}
J.~Lepowsky and H.~Li,
\emph{Introduction to Vertex Operator Algebras and Their Representations},
Progress in Mathematics, vol.~227, Birkh\"auser, Boston, MA, 2004.

\bibitem[Liu26]{Liu26}
J.~Liu,
\emph{Rational vertex operator algebras with $C_1$-cofinite modules},
preprint (2026), \texttt{arXiv:2612.33254v1}.

\bibitem[McR21]{McR21}
R.~McRae,
\emph{On rationality for $C_2$-cofinite vertex operator algebras},
Cambridge J.\ Math.\ \textbf{14} (2026), no.~1, 1--115
(\texttt{arXiv:2108.01898v3}).

\bibitem[McR26]{McR26}
R.~McRae,
\emph{Rigidity for pivotal braided $r$-categories of moderate growth
and applications to vertex operator algebras},
preprint (2026), \texttt{arXiv:2611.17732v1}.

\bibitem[SY26]{SY26}
J.~Sun and R.~Yang,
\emph{Regularity of vertex operator algebras and their fixed-point
subalgebras},
preprint (2026), \texttt{arXiv:2612.16197v1}.

\bibitem[TW13]{TW13}
A.~Tsuchiya and S.~Wood,
\emph{The tensor structure on the representation category of the
$\mathcal{W}_p$ triplet algebra},
J.\ Phys.\ A \textbf{46} (2013), no.~44, 445203, 40~pp.\
(\texttt{arXiv:1201.0419}).

\bibitem[WY26]{WY26}
H.~Wang and J.~Yang,
\emph{Equivalence between rationality and modular invariance under
$C_2$-cofiniteness},
preprint (2026), \texttt{arXiv:2610.36565v1}.

\bibitem[Zhu96]{Zhu96}
Y.~Zhu,
\emph{Modular invariance of characters of vertex operator algebras},
J.\ Amer.\ Math.\ Soc.\ \textbf{9} (1996), no.~1, 237--302.

\end{thebibliography}
\end{document}